\documentclass[oneside,a4paper,12pt]{article}
\usepackage{geometry}
\usepackage{amsmath}
\usepackage{amsthm}
\usepackage{amsfonts,amssymb}
\usepackage{fancyhdr}
\usepackage{mathrsfs}
\usepackage{graphicx}
\usepackage[all]{xy}
\usepackage{times}
\usepackage{cases}
\usepackage{color}
\usepackage[colorlinks,linkcolor=blue,anchorcolor=blue,citecolor=blue]{hyperref}
\usepackage{float}
\usepackage{subfig}

\newcommand{\R}{\mathbb R}
\newcommand{\T}{\mathcal T}

\newtheorem{theorem}{Theorem}[section]
\newtheorem{lemma}[theorem]{Lemma}
\newtheorem{proposition}[theorem]{Proposition}
\newtheorem*{mainapprox}{Main approximation theorem}
\newtheorem{definition}[theorem]{Definition}
\newtheorem{corollary}[theorem]{Corollary}

\theoremstyle{remark}
\newtheorem{remark}[theorem]{Remark}
\theoremstyle{remark}
\newtheorem{example}[theorem]{Example}
\numberwithin{equation}{section}

\newcommand{\dd}{\,\mathrm d}
\newcommand{\one}{\mathbf 1}
\newcommand{\D}{\mathcal D}
\newcommand{\HH}{\mathbb H}
\newcommand{\osc}{\operatorname{osc}}
\newcommand{\area}{\operatorname{Area}}
\newcommand{\dist}{\operatorname{dist}}

\newcommand{\eps}{\varepsilon}
\newcommand{\RR}{\mathcal R}
\newcommand{\E}{\mathcal E}

\begin{document}
\title{\vspace{0.5em}\textbf{Circle-packing Ricci flows and the discrete approximation of surface Ricci flow}}
\author{Huabin Ge\qquad Longsong Jia \qquad Chang Li}
\hypersetup{pdfauthor={Huabin Ge, Longsong Jia, Chang Li},
 pdftitle={Circle-packing Ricci flows and the discrete approximation of surface Ricci flow}}
\date{}
\maketitle
\vspace{0.2em}

\begin{abstract}
\normalsize
We modify the Chow-Luo combinatorial Ricci flow by dividing the angle defect at each vertex by an area determined by the packing. We call the resulting flow the \emph{circle-packing Ricci flow} (CPRF). For any smooth metric $G_0$ on a closed oriented surface, we construct a sequence of weighted triangulations and prescribe initial radii on each triangulation. Let $h$ denote the maximal edge length of the reference triangulation. We prove that, after a constant rescaling of length and time, the CPRF converges as $h\to0$ to Hamilton's smooth normalized Ricci flow with initial metric $G_0$. The relative error in intrinsic distance is $O(h)$ uniformly over all pairs of distinct points and all $t\ge0$. This answers a question suggested by Tian.

To obtain this rate we construct reference packings on a fixed uniformizing metric with positive intersection angles tending uniformly to zero. We also construct tangency packings on surfaces converging smoothly to the prescribed surface. Our general estimates allow angles in $[0,\pi/2]$ and require only adjacent reference radii to be comparable. If the initial discrete conformal factors converge uniformly to the smooth one, the interpolated factors converge uniformly for all time and in $H^1$ from any positive time. On the sphere we prescribe both initial areas to be $4\pi$. The approximation holds in the original marking, and each sufficiently fine discrete flow converges to a M\"obius image of the reference packing.

The discrete curvature density need not converge pointwise. Cancellation across the common sides of dual cells gives the integral estimate needed for approximation on fixed time intervals. The discrete flows also satisfy exponential decay estimates uniform in $h$. Following a second suggestion of Tian, we use these two estimates and uniformization to give a new proof of the Hamilton-Chow convergence theorem.
\end{abstract}

\clearpage
\pdfbookmark[1]{Contents}{contents}
\begingroup
\hypersetup{linktoc=all,linkcolor=black}
\makeatletter
\renewcommand*{\l@section}[2]{%
  \addvspace{2.7pt}%
  \@dottedtocline{1}{0em}{1.65em}{\bfseries #1}{\bfseries #2}}
\renewcommand*{\l@subsection}{\@dottedtocline{2}{1.65em}{2.6em}}
\makeatother
\fontsize{10}{10.8}\selectfont
\tableofcontents
\endgroup
\clearpage

\section{Introduction}\label{intro}
Around 2007, Professor Tian suggested to the first author two closely related problems: to recover the smooth Ricci flow on a closed surface as a limit of combinatorial Ricci flows on increasingly fine triangulations, and to use the convergence of suitable combinatorial flows to obtain a new proof of the Hamilton-Chow convergence theorem. These suggestions were made in personal discussions and motivated the present work.

\medskip
\noindent\textbf{Tian's approximation problem.}\quad
\emph{Given a closed oriented surface $M$ and a smooth Riemannian metric $G_0$ on $M$, construct suitable families of weighted triangulations and circle-packing evolutions, with initial radii determined by $G_0$, such that the intrinsic metrics of the evolving packings converge to those of the smooth Ricci flow starting from $G_0$. Can this convergence be made uniform on $[0,\infty)$? If so, can one use the long-time convergence of the discrete flows to give a new proof of the Hamilton-Chow theorem?}

\medskip
Fix a metric $g_*$ conformal to $G_0$ with constant Gauss curvature $-1$, $0$ or $1$. A circle packing on $(M,g_*)$ with a geodesic triangulation joining its centers will serve as a \emph{reference packing}. Its radii need not be the initial radii. Dividing each angle defect in the Chow-Luo flow by a suitable vertex area gives the \emph{circle-packing Ricci flow} (CPRF).

\begin{mainapprox}\emergencystretch=2em
Let $G(t)$ be Hamilton's normalized Ricci flow with \mbox{$G(0)=G_0$}. There is a sequence of reference packings on $(M,g_*)$ with maximal edge length $h\to0$.
For each packing, the initial radii can be chosen using only $G_0$ and the packing. The resulting CPRF \eqref{cp} exists for all time. After rescaling length and time by constants depending only on $G_0$, the CPRF converges to the smooth Ricci flow $G(t)$ as $h\to0$, uniformly for $t\ge0$. More precisely, the rescaled intrinsic distances $\widetilde d_h(t)$ satisfy
\[
 \sup_{t\ge0}\ \sup_{\substack{x,y\in M\\ x\ne y}}
 \left|\frac{\widetilde d_h(t)(x,y)}{d_{G(t)}(x,y)}-1\right|\le Ch,
\]
where $d_{G(t)}$ is the distance of $G(t)$ and $C$ is independent of $h$.
\end{mainapprox}

For the convergence of the conformal factors, see Theorems~\ref{A} and~\ref{B}. The tangency packings on $(M,g_h)$ in Theorem~\ref{existfamily} give the bound $C(h+\|g_h-g_*\|_{C^2(g_*)})$. By choosing small positive intersection angles we can take $g_h=g_*$ (Corollary~\ref{fixedweighted} and Section~\ref{initialmetric}). In Theorem~\ref{C} we reprove the convergence theorem of Hamilton \cite{Ham} and Chow \cite{Chow}. Since the discrete decay estimates are uniform in $h$, we can pass them to the smooth limit using only approximation on fixed time intervals.

Jin-Kim-Gu \cite{JKG} raised the question of the accuracy of the discrete Ricci flow in connection with the approximation of conformal structures. See also Jin-Kim-Luo-Gu \cite{JKLG}. Zhang-Guo-Zeng-Luo-Yau-Gu~\cite[p.~21 of the first preprint]{ZGRLYG} proposed proving convergence to the smooth flow. Section~\ref{earlier} discusses the formulation of Ge-Xu~\cite[Conjecture~1]{GXalpha} in terms of Gromov-Hausdorff distance. 

\subsection{Combinatorial and smooth Ricci flows}\label{flows}
Let $M$ be a closed connected oriented surface of genus $g$. Let $\T=(V,E,F)$ be a finite simplicial triangulation of $M$ with vertices $i\in V$, edges $ij\in E$ and faces $ijk\in F$. Write $\mathbb M_\kappa$ for the hyperbolic plane, the Euclidean plane or the unit sphere according as $\kappa=-1,0$ or $1$.

\medskip
\noindent\textbf{Chow-Luo's combinatorial Ricci flow.}
Fix a weight function $\Phi:E\to[0,\pi/2]$ and write $\Phi_{ij}=\Phi(ij)$. A circle-packing metric assigns a radius $r_i>0$ to each vertex $i$. For each edge $ij$, consider two circles in $\mathbb M_\kappa$ of radii $r_i,r_j$ meeting at exterior angle $\Phi_{ij}$. The case $\Phi_{ij}=0$ corresponds to external tangency. The distance between their centers determines the edge length $\ell_{ij}$. For instance, in the Euclidean plane the cosine law gives
$$\ell_{ij}^2=r_i^2+r_j^2+2r_ir_j\cos\Phi_{ij}.$$

The three lengths on each face must determine a nondegenerate geodesic triangle in $\mathbb M_\kappa$. On the sphere we use the restrictions in Definition~\ref{metric}. Gluing these triangles along corresponding edges gives an intrinsic metric on $M$. If $\theta_i^f$ is the angle at $i$ in a face $f$, the angle defect at $i$ is
\[
 K_i=2\pi-\sum_{f\ni i}\theta_i^f .
\]

With $\T$ and $\Phi$ fixed, Chow-Luo~\cite{CL} let the radii evolve by
\begin{equation}\label{CLflow}
 \frac{dr_i}{dt}=-K_i S_\kappa(r_i),\qquad
 S_\kappa(r)=
 \begin{cases}
 r &(\kappa=0),\\
 \sinh r &(\kappa=-1),\\
 \sin r &(\kappa=1).
 \end{cases}
\end{equation}
In the spherical case they considered tangencies. The Chow-Luo $u$-coordinates are
\begin{equation}\label{u-coordinate}
 u_i=
 \begin{cases}
 \log r_i &(\kappa=0),\\
 \log\tanh(r_i/2) &(\kappa=-1),\\
 \log\tan(r_i/2) &(\kappa=1).
 \end{cases}
\end{equation}
Since $du_i/dr_i=1/S_\kappa(r_i)$, equation~\eqref{CLflow} takes the same form in all three geometries,
\begin{equation}
\frac{du_i}{dt}=-K_i . \label{CLz}
\end{equation}
Their convergence theorems concern the normalized Euclidean flow and the hyperbolic flow. We return to their spherical equation in Section~\ref{sphereCL}.

\medskip
\noindent\textbf{The smooth flow.}
Let $G_0$ be a smooth Riemannian metric on $M$ and let $G(t)$ be a smooth family of metrics with $G(0)=G_0$. Denote the Gauss curvature and total area of $G$ by $K_G$ and $\area(G)$, respectively. By Gauss-Bonnet, the average curvature of $G_0$ is
\[
 \overline K=2\pi\chi(M)/\area(G_0),\qquad \chi(M)=2-2g.
\]
The normalized Ricci flow is
\begin{equation}\label{HCflow}
 \partial_t G=2(\overline K-K_G)G.
\end{equation}
It preserves the initial area. By the Hamilton-Chow theorem~\cite{Chow,Ham}, the flow exists for all time and converges to a metric of constant curvature $\overline K$.

By uniformization, we can choose a metric $g_*$ conformal to $G_0$ with constant Gauss curvature $\kappa$, where $\kappa=-1,0$ or $1$ according as $g\ge2$, $g=1$ or $g=0$. Denote its area element by $dA_*$ and its Laplacian by $\Delta_*=\operatorname{div}_{g_*}\nabla_{g_*}$. Write
\[
     G(t)=e^{2\varphi(t)}g_*,\qquad G_0=e^{2\varphi_0}g_* .
\]
For the comparison with circle packings we fix the target curvature at $\kappa$. The equation $\partial_tG=2(\kappa-K_G)G$ then reads $\partial_t\varphi=\kappa-K_G$. Substituting $K_G=e^{-2\varphi}(\kappa-\Delta_*\varphi)$ gives
\begin{equation}\label{smooth}
 e^{2\varphi}\partial_t\varphi=\Delta_*\varphi+\kappa(e^{2\varphi}-1),
 \qquad \varphi(0)=\varphi_0 .
\end{equation}
Equations~\eqref{HCflow} and \eqref{smooth} agree when $\overline K=\kappa$. This always holds on a torus. On the sphere we take initial area $4\pi$. In negative curvature we also study \eqref{smooth} for arbitrary initial area. Section~\ref{initialmetric} gives the rescaling of the metric and time for general $G_0$.

\medskip
\noindent\textbf{The area-normalized circle-packing flow.}
In a triangle the background curvature is $\kappa$. At vertex $i$ the metric has an additional curvature mass $K_i$. If $\mu_i$ is the area assigned to that vertex, the corresponding curvature per unit area is $\kappa+K_i/\mu_i$. Substitution in the smooth law $\partial_t\varphi=\kappa-K_G$ leads to the \emph{circle-packing Ricci flow} (CPRF)
\begin{equation}\label{cp}
 \frac{du_i}{dt}=-\frac{K_i}{\mu_i}.
\end{equation}
The factors $1/\mu_i$ may vary with the vertex and with time. Even on equilateral flat tori with equal reference radii and a common weight, no spatially uniform change of time in \eqref{CLz} recovers the smooth Ricci flow for nonconstant smooth data sampled at the vertices. Accelerating \eqref{CLz} by the reciprocal of the reference vertex area gives the linear heat equation in the limit (Corollary~\ref{heat}).

Here is the precise choice of area. Write $A$ for the sum of the areas of all the triangles at the current radii. In the curved cases put
\[
                \mu_i=\frac12\,\frac{\partial A}{\partial u_i}
                       \qquad(\kappa=\pm1),
\]
where all other $u_j$ are held fixed. In the flat case fix reference radii $\rho_i$ for which all angle defects vanish. Assign one third of the area of each reference triangle to each of its vertices and denote the total assigned to $i$ by $m_i$. Put
\[
                \mu_i=m_i(r_i/\rho_i)^2\qquad(\kappa=0).
\]
In the flat case $\sum_i\mu_i$ approximates the total area of the evolving triangles. In the curved cases $\mu_i$ gives the exact area evolution \eqref{area}. Positivity of $\mu_i$ in the range considered below follows from Lemma~\ref{uniform}.

\subsection{Main results}

\noindent\textbf{Reference packings.}
To compare the flows \eqref{smooth} and \eqref{cp}, we need a point $p_i\in M$ and a reference radius $\rho_i$ for each vertex $i$. Fix $(M,g_*)$ as in Section~\ref{flows} and let $\kappa (\kappa=-1,0,1)$ be the curvature of $g_*$.

On $(M,g_*)$ we consider the smooth flow \eqref{smooth}. On the abstract weighted triangulation $(\T,\Phi)$ we consider a circle-packing metric $\rho=(\rho_i)_{i\in V}$ with background curvature $\kappa$. The radii $\rho_i$ and weights $\Phi_{ij}$ determine the edge lengths $\ell_{ij}(\rho)$. This construction is intrinsic. It requires no configuration of circles on $(M,g_*)$. For each face $ijk\in F$, take a geodesic triangle in $\mathbb{M}_{\kappa}$ with side lengths $\ell_{ij}(\rho)$, $\ell_{jk}(\rho)$ and $\ell_{ki}(\rho)$. Glue these triangles along corresponding sides according to $\T$. Denote the resulting surface by $\widehat M$ and its intrinsic metric by $\widehat g$. Write $\widehat p_i$ for the point of $\widehat M$ corresponding to $i$. The metric $\widehat g$ is smooth away from the vertices. We impose the additional condition that the angle defect vanish at every vertex,
\[
 K_i(\rho)=2\pi-\sum_{f\ni i}\theta_i^f(\rho)=0
 \qquad\text{for every }i\in V.
\]
Thus the angles around each $\widehat p_i$ add up to $2\pi$. The metric $\widehat g$ extends smoothly across the vertices and has constant curvature $\kappa$. The geodesic triangulation of $(\widehat M,\widehat g)$, together with the disks of radii $\rho_i$ centered at $\widehat p_i$, gives a \textbf{\emph{reference packing}} of $(\T,\Phi)$ in the sense of Definition~\ref{refpacking}. For a prescribed $(\T,\Phi)$ such a packing need not exist. We discuss this question in Section~\ref{static}.

Let $h=\max_{ij\in E}\ell_{ij}(\rho)$ be the length of the longest edge. To compare $\widehat g$ with $g_*$, choose an orientation-preserving diffeomorphism $\iota:M\to\widehat M$. Pull back the metric and the triangulation to $M$ and put
\[
 g_h=\iota^*\widehat g,\qquad p_i=\iota^{-1}(\widehat p_i).
\]
The metrics $g_h$ and $g_*$ have the same constant curvature, but their conformal structures may differ. On $S^2$ we always choose $\iota$ so that $g_h=g_*$.

We now consider a sequence of reference packings. For each packing we use its maximal edge length $h$ as a subscript and write $\T_h$ and $\Phi_h$ for its triangulation and weight function. We suppress the index $h$ in $V,E,F$, $\rho_i$, $p_i$ and $\Phi_{ij}$. Put
\[
                  \delta_h=\|g_h-g_*\|_{C^2(g_*)}.
\]
We call the sequence a \textbf{\emph{regular family of reference packings}} if there is a constant $R\ge1$, independent of $h$, such that
\begin{equation}\label{family}
 \begin{gathered}
 h+\delta_h\longrightarrow 0,\\
 R^{-1}\le \rho_i/\rho_j\le R\quad\text{for every }ij\in E.
 \end{gathered}
\end{equation}
The first condition requires the maximal edge length to tend to zero and $g_h$ to converge to $g_*$ in $C^2$. The second compares radii only at adjacent vertices. The weights may vary from edge to edge and from one triangulation to another. By Theorem~\ref{existfamily}, every such $(M,g_*)$ admits a regular family with all weights zero.

We can now describe the reference circles on $(M,g_h)$. Write $B_i=B_{g_h}(p_i,\rho_i)$ for the geodesic disk with center $p_i$ and radius $\rho_i$. The edge length formulas give $\rho_i\le h$. Since $g_h\to g_*$ in $C^2$, the injectivity radii of $(M,g_h)$ have a uniform positive lower bound. Thus for small $h$ each $B_i$ is embedded and each edge $ij$ is minimizing. Moreover, $B_i\cup B_j$ lies in $B_{g_h}(p_i,2h)$, which is isometric to a ball in $\mathbb M_\kappa$. Since the centers are at distance $\ell_{ij}(\rho)$, the cosine law gives the prescribed exterior angle $\Phi_{ij}$ between $\partial B_i$ and $\partial B_j$. In particular, they are externally tangent when $\Phi_{ij}=0$.

The points $p_i$ and radii $\rho_i$ remain fixed throughout the flow. We do not require the evolving radii $r_i(t)$ to be realized by circles on $(M,g_h)$ with the prescribed intersection angles.

\medskip
\noindent\textbf{Discrete conformal factors.}
Let $r(t)$ solve the CPRF \eqref{cp}. Write $u_i(t)$ and $\bar u_i$ for the Chow-Luo coordinates \eqref{u-coordinate} of $r_i(t)$ and $\rho_i$, respectively. We define the discrete conformal factor at $i$ relative to the reference packing by
\[
z_i(t)=u_i(t)-\bar u_i.
\]
In particular, \(z_i(t)=0\) if and only if \(r_i(t)=\rho_i\).

To see the geometric meaning of \(z_i(t)\), consider first the Euclidean case. By definition,
\[
z_i(t)=\log\frac{r_i(t)}{\rho_i},
\qquad\text{or equivalently,}\qquad
r_i(t)=\rho_i e^{z_i(t)}.
\]
Thus \(e^{z_i(t)}\) is precisely the factor by which the reference radius \(\rho_i\) is scaled at time \(t\). On the smooth side, the identity \(G(t)=e^{2\varphi(t)}g_*\) implies that
\[
|v|_{G(t)}=e^{\varphi(t,p)}|v|_{g_*},
\qquad v\in T_pM.
\]
Thus \(e^{\varphi(t,p)}\) is the corresponding scaling factor for lengths at \(p\).

In the hyperbolic and spherical cases, \eqref{u-coordinate} gives
\[
\tanh\frac{r_i(t)}2
=e^{z_i(t)}\tanh\frac{\rho_i}2,
\qquad
\tan\frac{r_i(t)}2
=e^{z_i(t)}\tan\frac{\rho_i}2,
\]
respectively. Since \(\rho_i\le h\), Taylor expansion at zero gives, in both cases,
\[
r_i(t)=\rho_i e^{z_i(t)}
\bigl(1+O(\rho_i^2)\bigr),
\]
provided that \(|z_i(t)|\) is uniformly bounded. Thus, in both cases, \(e^{z_i(t)}\) gives the scaling factor of the radius up to a relative error of \(O(h^2)\). It is therefore natural to compare the discrete conformal factor \(z_i(t)\) with the smooth conformal factor \(\varphi(t,p_i)\).

The reference radii $\rho_i$ and the initial radii $r_i(0)$ play different roles. The former are fixed and define $z_i(t)$. The latter prescribe the initial value of the flow. Given $G_0=e^{2\varphi_0}g_*$, a natural choice is $z_i(0)=\varphi_0(p_i)$. In the Euclidean case this amounts to taking $r_i(0)=\rho_i e^{\varphi_0(p_i)}$. On the sphere a further normalization may be needed to give initial discrete area $4\pi$. Our theorems allow more general initial radii.

\medskip
\noindent\textbf{Sampling and interpolation.}
We can compare the two conformal factors either at the vertices of $\T_h$ or on the whole surface $M$. For the first comparison, we evaluate $\varphi(t)$ at the points $p_i$. More generally, for any $w\in C^0(M)$, we define the \emph{sampling operator} $P_h:C^0(M)\to\R^V$ by
\[
              (P_hw)_i=w(p_i),\qquad i\in V.
\]
Thus the difference between the two conformal factors at the vertices is $z(t)-P_h\varphi(t)$.

For the second comparison, we extend the vertex values $z_i(t)$ to a continuous function on $M$ by interpolation. Let $y=(y_i)_{i\in V}\in\R^V$. We define $I_hy$ on each face of the reference triangulation of $(M,g_h)$ as follows. On a Euclidean face $ijk$, let $\lambda_i,\lambda_j,\lambda_k$ be the barycentric coordinates of a point $p$ with respect to $p_i,p_j,p_k$. We put
\[
             (I_hy)(p)=\lambda_i y_i+\lambda_j y_j+\lambda_k y_k.
\]
For a hyperbolic or spherical face, we use the same formula. In this case we first represent the face on the unit hyperboloid or the unit sphere, respectively. The three vertices span a flat triangle in the ambient space. We take $\lambda_i,\lambda_j,\lambda_k$ to be the barycentric coordinates of the point in this flat triangle whose radial projection is $p$. The interpolations on adjacent faces agree along their common edge. This defines the \emph{interpolation operator} $I_h:\R^V\to C^0(M)$. We give the details in Section~\ref{interp}.

By construction, $(I_hy)(p_i)=y_i$ for every $i\in V$. Thus $P_hI_hy=y$, whereas $I_hP_hw$ is in general only an approximation to $w$. Both operators are defined using the fixed reference packing and are independent of time.

\medskip
\noindent\textbf{Errors in the initial data.}
We first measure the difference between $z(0)$ and $P_h\varphi_0$ in the maximum norm. Including the maximal edge length $h$ and the difference $\delta_h$ between the two reference metrics, we put
\begin{equation}\label{initialsup}
 b_h^\infty=h+\delta_h+\max_{i\in V}|z_i(0)-\varphi_0(p_i)|.
\end{equation}
For a regular family of reference packings, $h+\delta_h\to0$. Thus $b_h^\infty\to0$ if and only if the initial discrete conformal factors approximate $\varphi_0$ uniformly at the vertices.

Uniform convergence at the vertices alone does not control the gradients of the interpolated functions. To obtain $H^1$ estimates starting at $t=0$, we consider the space
\[
 X=C^0(M)\cap H^1(M,g_*),\qquad
 \|w\|_X=\|w\|_\infty+\|w\|_{H^1(g_*)}.
\]
We decompose the initial error on $M$ as
\[
 I_hz(0)-\varphi_0
 =I_h(z(0)-P_h\varphi_0)+(I_hP_h\varphi_0-\varphi_0).
\]
The first term interpolates the errors at the vertices. It vanishes when $z(0)=P_h\varphi_0$. The second term is the interpolation error of the smooth function $\varphi_0$. By Lemma~\ref{shape}, its $X$-norm is bounded by $Ch$. We therefore put
\begin{equation}\label{initial}
 \eps_h=\|I_h(z(0)-P_h\varphi_0)\|_X,\qquad
 b_h=h+\delta_h+\eps_h.
\end{equation}

\medskip
\noindent\textbf{Errors along the flow.}
Let $J\subset[0,\infty)$ be a time interval on which both flows are defined. We compare $I_hz(t)$ with $\varphi(t)$ in the $X$-norm, uniformly for $t\in J$. We also compare their time derivatives in $L^2(J\times M)$. Since $I_h$ is linear and independent of time, we have $\partial_t(I_hz)=I_h\dot z$, where a dot denotes differentiation with respect to $t$. We put
\begin{equation}\label{error}
 \begin{aligned}
 \E_h(J)={}&\sup_{t\in J}\|I_hz(t)-\varphi(t)\|_X\\
           &+\|I_h\dot z-\partial_t\varphi\|_{L^2(J\times M,\,dt\,dA_*)}.
 \end{aligned}
\end{equation}

In the next two theorems, $C$ depends only on $g_*$, $\varphi_0$ and $R$, and $C_\tau$ may also depend on $\tau$. We shall establish long-time existence for the smooth equation \eqref{smooth} in the course of the proof, independently of Hamilton's existence theorem~\cite{Ham}. We first consider surfaces of positive genus.

\begin{theorem}\label{A}
Let $(M,g_*)$ be a closed oriented surface of genus $g\ge1$. Assume that $g_*$ has constant Gauss curvature $0$ if $g=1$ and $-1$ if $g\ge2$. Let $(\T_h,\Phi_h,\rho,g_h)$ be a regular family of reference packings as in \eqref{family}, with $0\le\Phi_{ij}\le\pi/2$.

Let $\varphi_0\in C^\infty(M)$ and let $\varphi(t)$ be the solution of \eqref{smooth} with initial value $\varphi_0$. Suppose that the initial radii $r(0)$ are chosen so that $b_h^\infty\to0$ as $h\to0$. Then, for all sufficiently small $h$, the solution $r(t)$ of the CPRF \eqref{cp} with these initial radii exists for all $t\ge0$.

As $h\to0$, $I_hz$ converges uniformly to $\varphi$ on $M\times[0,\infty)$. More precisely,
\[
 \sup_{t\ge0}\|I_hz(t)-\varphi(t)\|_\infty\le Cb_h^\infty.
\]
For every fixed $\tau>0$, we also have
\[
 \E_h([\tau,\infty))\le C_\tau b_h^\infty.
\]
If, in addition, $\eps_h\to0$ as $h\to0$, then
\[
 \E_h([0,\infty))\le Cb_h.
\]

Fix a sufficiently small $h$. As $t\to\infty$, $r(t)$ converges to $\rho$ if $g\ge2$ and to a positive constant multiple of $\rho$ if $g=1$.
\end{theorem}

We now consider the sphere. We normalize the initial smooth metric to have area $4\pi$, so that $\overline K=1$ and \eqref{smooth} is the conformal form of the normalized Ricci flow \eqref{HCflow}.
For the CPRF, let $A(t)=\sum_{f\in F}A_f(r(t))$ be the total area of the spherical triangles at time $t$. By \eqref{area},
\[
 \frac{dA}{dt}=2(A-4\pi),\qquad
 A(t)-4\pi=e^{2t}\bigl(A(0)-4\pi\bigr).
\]
Thus any nonzero error in the initial discrete area grows exponentially in time. We therefore require $A(0)=4\pi$ for each $h$.

\begin{theorem}\label{B}
Let $(S^2,g_*)$ be the unit round sphere. Let $(\T_h,\Phi_h,\rho,g_*)$ be a regular family of reference packings as in \eqref{family}, with $0\le\Phi_{ij}\le\pi/2$.

Let $\varphi_0\in C^\infty(S^2)$ satisfy
\[
 \int_{S^2}e^{2\varphi_0}\dd A_*=4\pi.
\]
Let $\varphi(t)$ be the solution of \eqref{smooth} with initial value $\varphi_0$. Suppose that the initial radii $r(0)$ are chosen so that
\[
 \sum_{f\in F}A_f(r(0))=4\pi\quad\text{for each }h,
 \qquad b_h^\infty\longrightarrow0\quad\text{as }h\to0.
\]
Then, for all sufficiently small $h$, the solution $r(t)$ of the CPRF \eqref{cp} with these initial radii exists for all $t\ge0$.

As $h\to0$, $I_hz$ converges uniformly to $\varphi$ on $S^2\times[0,\infty)$ in the original marking. More precisely,
\[
 \sup_{t\ge0}\|I_hz(t)-\varphi(t)\|_\infty\le Cb_h^\infty.
\]
For every fixed $\tau>0$, we also have
\[
 \E_h([\tau,\infty))\le C_\tau b_h^\infty.
\]
If, in addition, $\eps_h\to0$ as $h\to0$, then
\[
 \E_h([0,\infty))\le C(h+\eps_h).
\]

For each sufficiently small $h$, there is a M\"obius transformation $F_h$ of $S^2$ such that $r_i(t)$ converges as $t\to\infty$ to the spherical radius of $F_h(B_i)$ for every $i\in V$, where $B_i$ is the reference disk of radius $\rho_i$ centered at $p_i$.
\end{theorem}

Neither theorem requires $\varphi_0$ to be small. For each sufficiently small $h$, we can prescribe the initial radii by specifying $z(0)$. In positive genus we simply take $z(0)=P_h\varphi_0$. On the sphere this choice need not give the discrete area $4\pi$. By Corollary~\ref{correct}, we can achieve this area by taking
\[
              z_i(0)=\varphi_0(p_i)+s_h,\qquad i\in V,
\]
where $s_h=O(h)$ is independent of $i$. Since interpolation preserves constants, $I_h(z(0)-P_h\varphi_0)\equiv s_h$ on $S^2$. Thus $\eps_h=0$ in positive genus and $\eps_h=O(h)$ on the sphere. In either case, the estimate starting at $t=0$ gives
\[
                    \E_h([0,\infty))\le C(h+\delta_h).
\]

For general initial radii as in Theorem~\ref{A} or~\ref{B}, the intrinsic distances also converge uniformly. Identify each evolving triangle with its reference face by keeping the barycentric coordinates fixed. Let $d_h(t)$ be the resulting intrinsic distance on $M$ and $d_{G(t)}$ the distance of $G(t)=e^{2\varphi(t)}g_*$. Proposition~\ref{roughprop} gives
\[
 \sup_{t\ge0}\ \sup_{\substack{x,y\in M\\x\ne y}}
 \left|\frac{d_h(t)(x,y)}{d_{G(t)}(x,y)}-1\right|
 \le Cb_h^\infty.
\]
If, in addition, $\eps_h\to0$, Corollary~\ref{geometric} bounds the difference of the two curvature measures tested against any $\psi\in C^1(M)$ by $Cb_h\|\psi\|_{C^1(g_*)}$, uniformly for $t\ge0$.

\medskip
\noindent\textbf{Existence of reference packings.}
It remains to construct a regular family of reference packings for a given surface $(M,g_*)$. For a prescribed weighted triangulation $(\T,\Phi)$, the equations $K_i(\rho)=0$, $i\in V$, need not have a solution (Example~\ref{obstruct}). Even for tangency packings, the maximal edge length may tend to zero while the conformal structures of the packing surfaces fail to converge to that of $(M,g_*)$ (Example~\ref{wrongclass}).

We shall choose the triangulations so that the circles at the endpoints of each edge are tangent and the resulting metrics $g_h$ converge smoothly to $g_*$.

\begin{theorem}\label{existfamily}
Let $(M,g_*)$ be a closed connected oriented surface of genus $g$ with constant Gauss curvature $\kappa$, normalized as in Section~\ref{flows}.

There exists a regular family of reference packings $(\T_h,\Phi_h,\rho,g_h)$ satisfying \eqref{family} such that $\Phi_{ij}=0$ for every edge $ij$ of every $\T_h$. Each $g_h$ has constant Gauss curvature $\kappa$, and
\[
                        g_h\longrightarrow g_*
                 \qquad\text{in }C^\infty(M).
\]
Moreover, the family can be chosen to have the following properties.
\begin{enumerate}
\item If $g=0$, then $g_h=g_*$. Exactly twelve vertices of each $\T_h$ have degree five and all the others have degree six.
\item If $g=1$, then every triangle of $\T_h$ is equilateral in $(M,g_h)$ and $\delta_h=O(h^2)$.
\item If $g\ge2$, then exactly $12(g-1)$ vertices of each $\T_h$ have degree seven and all the others have degree six.
\end{enumerate}
\end{theorem}

For a triangulated surface $M$ as above, Euler's formula gives
\[
 \sum_{i\in V}(\deg i-6)=-6\chi(M)=12(g-1).
\]
For $g\ge2$, the right hand side is positive, so some vertex has degree at least seven. Thus the upper bound seven in Theorem~\ref{existfamily} is optimal. To construct these triangulations, we first glue equilateral Euclidean triangles to form a flat surface with conical singularities. At each vertex of degree seven the total angle is $7\pi/3$. We then construct a hyperbolic tangency packing with the same combinatorics. In the resulting hyperbolic metric the total angle is $2\pi$ at every vertex, including those of degree seven.

For the spherical and hyperbolic packings constructed in Theorem~\ref{existfamily}, Corollary~\ref{generations} gives a more precise description of the geometry near vertices of degree six. We can cover all vertices of degree different from six by a union $D_h$ of faces such that both the area and the $H^1$ capacity of $D_h$ tend to zero. There are integers $k_h\to\infty$ with the following property. For every vertex outside $D_h$, the combinatorial ball of radius $k_h$ centered there is isomorphic to the corresponding ball in the planar triangular lattice. Moreover, $\rho_i/\rho_j\to1$ uniformly over all edges $ij$ with at least one endpoint outside $D_h$.

In Theorem~\ref{existfamily} we prescribe tangencies and allow the metric $g_h$ to vary. If we allow the intersection angles to vary, we can keep the prescribed metric $g_*$ fixed. We retain the centers $p_i$ and join adjacent centers by shortest $g_*$-geodesics. We then multiply all the radii by a common factor $1+\sigma_h$, where $\sigma_h>0$ and $\sigma_h\to0$. By Corollary~\ref{fixedweighted}, we can choose $\sigma_h$ so that the resulting circles form a regular family of reference packings on $(M,g_*)$ with
\[
             0<\Phi_{ij}<\pi/2,\qquad
             \max_{ij\in E}\Phi_{ij}\longrightarrow0.
\]

\medskip
\noindent\textbf{The Hamilton-Chow theorem.}
We return to Tian's second problem. Using uniformization and the reference packings of Theorem~\ref{existfamily}, we give another proof of the convergence theorem of Hamilton~\cite{Ham} and Chow~\cite{Chow}.

In positive genus the discrete bounds and approximation on finite time intervals give long-time existence of the smooth flow. On the sphere we first prove long-time existence directly for the smooth flow (Lemma~\ref{one}). In all three geometries we then pass the uniform decay estimates for the discrete flows to the smooth limit.

\begin{theorem}\label{C}
Let $G_0$ be a smooth Riemannian metric on a closed connected oriented surface $M$. The normalized Ricci flow \eqref{HCflow} with $G(0)=G_0$ exists for all $t\ge0$. As $t\to\infty$, $G(t)$ converges exponentially in every $C^j$ norm to a smooth metric $G_\infty$ conformal to $G_0$ with constant Gauss curvature $\overline K=2\pi\chi(M)/\area(G_0)$.
\end{theorem}

\subsection{Outline of the proof}
We first assume $\eps_h\to0$. Let $[0,T_*)$ be the maximal interval of existence of the smooth solution. For each $T<T_*$, Theorem~\ref{FT} gives
\[
                     \E_h([0,T])\le C_T b_h .
\]
Even for smooth initial data, $K_i/\mu_i$ need not approximate $K_G-\kappa$ pointwise (Example~\ref{pointwise}). We use the variational formula for the angle defects and integrate the smooth equation over the dual cells. The errors on each common side enter the two adjacent cells with opposite signs. This cancellation gives an integral estimate for the error in the equation (Lemma~\ref{res}), which we use in both the energy estimate and the Moser iteration.

We next prove in Sections~\ref{positive}-\ref{entry} that the discrete flows converge to stationary packings. Let $q_h$ be their limiting conformal factors. For some $\beta_h\to\beta>0$ and a constant $C$ independent of $h$ and $t$, we have
\begin{equation}\label{tailintro}
 \|I_h(z(t)-q_h)\|_X+
 \|I_h\dot z\|_{L^2((t,\infty)\times M)}
       \le C e^{-\beta_h t}.
\end{equation}
In positive genus, applying \eqref{tailintro} at $0$ and $t$ gives $\|I_hz(t)\|_X\le\|I_hz(0)\|_X+2C$. For fixed $t<T_*$ we let $h\to0$ to get $\|\varphi(t)\|_X\le\|\varphi_0\|_X+2C$. Hence $T_*=\infty$ by Lemma~\ref{extend}.

On the sphere we first prove $T_*=\infty$ directly for the smooth flow (Lemma~\ref{one}). The same lemma gives a finite time $T$ and a M\"obius transformation $F$ such that the conformal factor of $F_*G(T)$ is sufficiently small in $X$. Taking the disks $F(B_i)$ as reference, we use the approximation on $[0,T]$ to apply the stability theorem (Theorem~\ref{local}) at time $T$. This gives \eqref{tailintro}. In the stability argument we choose a time-dependent M\"obius transformation so that the difference from the corresponding round packing is orthogonal to the three-dimensional kernel of the linearized equation on $A=4\pi$. The transformation parameters then converge.

In all three geometries, we fix $s\ge t$, compare $I_hz(s)$ and $I_hz(t)$ with the same $I_hq_h$ in \eqref{tailintro}, and let $h\to0$. This gives
\[
 \|\varphi(s)-\varphi(t)\|_X
 \le C(e^{-\beta s}+e^{-\beta t}).
\]
Thus $\varphi(t)$ is Cauchy in $X$ as $t\to\infty$. This argument requires no bound on the growth of $C_T$. We identify the limit and prove exponential convergence in every $C^j$ norm in Theorem~\ref{pass}.

To retain the order $b_h$ for all time, we need a further estimate. In Section~\ref{passage} we control the error up to a time of order $\log(1/b_h)$ (Lemma~\ref{logtime}). By then both conformal factors are within $O(b_h)$ of the smooth limit in the chosen coordinates. Stability gives the bound for all later times. In Section~\ref{rough} we remove the assumption on the initial gradients. We construct the reference packings and complete the proof of Theorem~\ref{C} in Section~\ref{HC}.

\subsection{Related work}\label{earlier}

\noindent\textbf{Combinatorial curvature flows.}
Chow-Luo~\cite{CL} studied the evolution of circle-packing metrics on a fixed weighted triangulation. Their convergence theorems for the normalized Euclidean flow and the hyperbolic flow concern the limit as $t\to\infty$. We also keep the triangulation fixed during each evolution. We then let the mesh size tend to zero and compare the discrete flow with the smooth Ricci flow. The error must be controlled uniformly for all $t\ge0$.

Colin de Verdi\`ere~\cite{CdV} and Bobenko-Springborn~\cite{BoSp} developed variational principles for circle packings and circle patterns, respectively. Other curvature flows on triangulated surfaces include the combinatorial Yamabe flow of Luo~\cite{Luo} and the combinatorial Calabi flow of Ge~\cite{Ge}. In spherical geometry, Ge-Hua-Zhou~\cite{GHZ} introduced a flow to prescribe the total geodesic curvature of each circle. In \eqref{cp}, $K_i$ is the angle defect at $i$ in the metric obtained by gluing the triangles.

\medskip
\noindent\textbf{The choice of vertex area.}
Ge-Xu~\cite{GXalpha,GXInv,GXYamabe} studied discrete curvatures obtained by dividing the angle defect by a vertex area. In Euclidean geometry, for instance, $K_i/r_i^2$ scales in the same way as smooth Gauss curvature. Let $A_i=A_i(r)>0$ and put $\overline R_A=2\pi\chi(M)/\sum_j A_j$. In the coordinates $u_i=\log r_i$, equations~(21) and~(22) in the published version of \cite{GXalpha} read, respectively,
\[
   \dot u_i=\overline R_A A_i-K_i,\qquad
   \dot u_i=\overline R_A-\frac{K_i}{A_i}.
\]
Multiplying the right-hand side of the second equation by $A_i$ gives the first. The two flows therefore have the same stationary points. Since $A_i$ may vary with $i$, a single change of time need not relate the two flows.

Conjecture~1 of \cite{GXalpha} concerns the first equation. It asks whether Gromov-Hausdorff convergence of the initial metrics implies convergence at each fixed positive time. On a torus the first equation reduces to the Chow-Luo flow \eqref{CLz} for every choice of $A_i$. In the example following Corollary~\ref{heat} in Section~\ref{flatCL}, we sample a nonconstant smooth conformal factor on equilateral triangulations of a flat torus. At every fixed $t\ge0$ the discrete distances converge uniformly to those of the initial metric $G_0$. Since $G(t)$ is not isometric to $G_0$ for $t>0$, this gives a counterexample to the conjecture in the original time variable.

The second equation, proposed in \cite[Remark~6]{GXalpha}, gives precisely \eqref{cp} on a torus when $A_i=\mu_i$. In hyperbolic geometry Ge-Xu~\cite{GX} studied $\dot u_i=-K_i/A_i$ for general positive vertex areas. On a fixed triangulation they proved that the flow converges if and only if a metric with zero angle defects exists.

For approximation we need a choice of area that gives estimates uniform under refinement. In flat geometry we scale the reference area $m_i$ by $e^{2z_i}$. In both curved geometries we take $\mu_i=\tfrac12\partial A/\partial u_i$. This gives the exact area evolution \eqref{area}. Taking row sums in \eqref{linear} gives $\sum_j\partial K_i/\partial u_j=-2\kappa\mu_i$.

\medskip
\noindent\textbf{Discrete uniformization.}
Rodin-Sullivan~\cite{RS} proved convergence to the Riemann map for hexagonal circle packings. He-Schramm~\cite{HS} extended the convergence theory to more general packings. For intersecting circles, see B\"ucking~\cite{Bucking}.

For polyhedral surfaces, Gu-Luo-Sun-Wu~\cite{GLSW} and Gu-Guo-Luo-Sun-Wu~\cite{GGLSW} proved discrete uniformization theorems in Euclidean and hyperbolic geometry, respectively. They allow vertex scaling and changes of triangulation. For the computation and convergence of discrete conformal maps see Gu-Luo-Wu~\cite{GLW} and Luo-Sun-Wu~\cite{LSW}.

On closed surfaces, Wu-Zhu~\cite{WZ} in positive genus and Luo-Wu-Zhu~\cite{LWZ} in genus zero proved convergence of discrete uniformizing factors under suitable mesh conditions. Here we compare the conformal factors along the entire flow. For $\eps_h\to0$, Corollary~\ref{endpoints} also estimates the error between their limits.

In genus $g\ge2$, Brooks~\cite{BrooksA,Brooks} proved the density of conformal structures admitting tangency packings. For \eqref{family} we also need the maximal edge length to tend to zero and adjacent radii to remain uniformly comparable. In Section~\ref{hypconstruction} we combine the construction of Colin de Verdi\`ere-Marin~\cite{CVM} using holomorphic differentials of order six with the refinement theorem of Bowers-Stephenson~\cite{BS} and the Ring Lemma.

\medskip
\noindent\textbf{Approximation of curvature and Ricci flow.}
Dubejko~\cite{Dub,DubFV} used ratios of dual edge lengths to edge lengths in a finite volume method for tangency packings. For the relation between dual lengths and variations of angles, see Glickenstein~\cite{Glick} and Glickenstein-Thomas~\cite{GT}. With our range of intersection angles, one of the three coefficients on a face may vanish. The other two still control all three edge differences (Lemma~\ref{uniform}). The flux estimate in Lemma~\ref{flux} remains valid in this case.

Saucan~\cite{Saucan} studied a metric Ricci flow on polyhedral surfaces. Vulcanov~\cite{Vulcanov} used finite differences. Fritz~\cite{Fritz} studied a finite element method for Ricci-DeTurck flow on hypersurfaces. Gawlik~\cite{GawlikFlow,Gawlik} studied Regge elements for geometric flows and the approximation of Gauss curvature. In dimension three, see \cite{AMCGLRY,MMAGY,MACR} for simplicial Ricci flows and \cite{CM,Conboye,ConboyeStab} for piecewise flat Ricci flows.

Gao-Gawlik-Li~\cite{GGL} proved convergence of two finite element schemes for the normalized Ricci flow on surfaces. They evolve the metric and its Gauss curvature simultaneously. On a fixed interval $[0,T]$ they assume a smooth solution with uniformly positive definite metric and use quasi-uniform triangulations. For Regge elements of degree $r\ge1$ and Lagrange elements of degree $q\ge1$, both schemes give an $L^2$ error of order $h^{r+1}+h^{q+1}$ for the metric and curvature \cite[Theorem~3.2]{GGL}. For one scheme they also treat $r=0$, with logarithmic factors in the estimate \cite[Theorem~3.1]{GGL}.

In \eqref{cp} only the radii evolve. They determine the face angles and hence the angle defects. Theorems~\ref{A} and~\ref{B} give bounds uniform on $[0,\infty)$ even when the ratio of the shortest to the longest reference edge tends to zero. For $\eps_h\to0$, Corollary~\ref{geometric} bounds the error in the curvature measures tested against $\psi\in C^1(M)$ by $Cb_h\|\psi\|_{C^1(g_*)}$ uniformly in time. For smooth sampled data, pointwise consistency can fail (Example~\ref{pointwise}). It holds on equilateral tori with a common weight (Proposition~\ref{second}).

\section{Preliminaries}\label{definitions}

\subsection{The normalized Ricci flow on a surface}

We record the area evolution for the two choices of target curvature in Section~\ref{flows}. For $G=e^{2\varphi}g_*$ we have $dA_G=e^{2\varphi}dA_*$ and
\[
            K_G\,dA_G=(\kappa-\Delta_*\varphi)\,dA_* .
\]
Along $\partial_tG=2(k-K_G)G$ with $k$ constant, integration and Gauss-Bonnet give
\begin{equation}\label{areaG}
 \frac{d}{dt}\area(G)=2k\area(G)-4\pi\chi(M).
\end{equation}
Taking $k=\overline K$ in \eqref{areaG} gives area preservation for \eqref{HCflow}. We shall compare \eqref{areaG} for $k=\kappa$ with the discrete area evolution in Section~\ref{clsec}.

\subsection{Weighted packings and their metrics}\label{weighted}

We use the notation of Section~\ref{flows}. Put $C_\kappa=S_\kappa^{\prime}$, with $S_\kappa$ as in \eqref{CLflow}. We omit the subscript in trigonometric formulas, so that $C^2+\kappa S^2=1$.

\begin{definition}\label{metric}
Let $(\T,\Phi)$ be a finite simplicial triangulation of $M$ with weights $\Phi_{ij}\in[0,\pi/2]$. A \emph{circle-packing metric} of background curvature $\kappa$ assigns a radius $r_i>0$ to each vertex $i$. The edge lengths are given by
\begin{align}
 \ell_{ij}^2&=r_i^2+r_j^2+2r_ir_j\cos\Phi_{ij}
       &&(\kappa=0),\label{euc}\\
 C(\ell_{ij})&=C(r_i)C(r_j)-\kappa S(r_i)S(r_j)\cos\Phi_{ij}
       &&(\kappa=\pm1).\label{curv}
\end{align}
Each triple of lengths must give a nondegenerate geodesic triangle in $\mathbb M_\kappa$. On the sphere we take $0<r_i<\pi/2$, shortest sides and face perimeters less than $2\pi$. We use the small triangles bounded by these sides. Write $A_f$ for the area of the face at the given radii and $\theta_i^f$ for the angle at $i\in f$. The metric is obtained by gluing the faces isometrically along corresponding edges.
\end{definition}

The angle between the two radii at an intersection point is $\pi-\Phi_{ij}$, which explains the sign in \eqref{curv}. For $\kappa\le0$ the edge length lies in $(\max(r_i,r_j),r_i+r_j]$, so the triangle inequalities hold automatically. On the sphere this bound holds for small radii, which suffice below. We allow a different function $\Phi$ on every triangulation and keep it fixed during each evolution.

\begin{definition}\label{refpacking}
Let $(\widehat M,\widehat g)$ be a closed oriented surface of constant Gauss curvature $\kappa$. A \emph{reference packing} of $(\T,\Phi)$ on $(\widehat M,\widehat g)$ consists of a geodesic triangulation with distinct vertices $\widehat p_i$ and geodesic disks $B_{\widehat g}(\widehat p_i,\rho_i)$ of radii $\rho_i>0$ satisfying the following conditions.
\begin{enumerate}
\item Each edge $ij$ has length $\ell_{ij}(\rho)$ given by \eqref{euc} or \eqref{curv} with weight $\Phi_{ij}$.
\item The oriented triangles $\widehat p_i\widehat p_j\widehat p_k$ for $ijk\in F$ satisfy the triangle conditions in Definition~\ref{metric} and tile $\widehat M$ with the incidences and orientations prescribed by $\T$.
\end{enumerate}
A \emph{marking} is an orientation-preserving diffeomorphism $\iota:M\to\widehat M$. We pull back the metric, the triangulation and the disks by $\iota$ and write $g_h=\iota^*\widehat g$, $p_i=\iota^{-1}(\widehat p_i)$ and $B_i=B_{g_h}(p_i,\rho_i)$. Here $h=\max_{ij\in E}\ell_{ij}(\rho)$.
For a regular family \eqref{family} and small $h$, the $B_i$ are embedded. We prescribe intersection angles only for pairs joined by an edge.
\end{definition}

\subsection{Existence of reference packings and combinatorial obstructions}\label{static}

Consider first a fixed weighted triangulation. Given radii $\rho$ as in Definition~\ref{metric}, the metric obtained by gluing the triangles is smooth in the interior of each edge by reflection. In polar coordinates about a vertex $i$ it has the form
\[
                 ds^2=dr^2+S_\kappa(r)^2\,d\theta^2,
\]
where the period of $\theta$ is the sum of the angles at $i$. Hence the metric is smooth at $i$ if and only if
\begin{equation}\label{staticzero}
                      \sum_{f\ni i}\theta_i^f=2\pi .
\end{equation}
Thus any solution $\rho$ of \eqref{staticzero} at all vertices gives a reference packing on the glued surface. Conversely, the second condition of Definition~\ref{refpacking} implies \eqref{staticzero}. The resulting conformal structure need not be that of $(M,g_*)$.

For a finite simplicial triangulation and $\Phi:E\to[0,\pi/2]$, the following are Thurston's short circuit conditions \cite[Theorem~13.7.1]{Thurston}. A circuit here is a simple closed edge path, and we consider only circuits contractible in $M$.
\begin{enumerate}
 \item If a three-edge circuit has weight sum at least $\pi$, it bounds a face of $\T$.
 \item If a four-edge circuit has weight sum $2\pi$, it bounds the union of two triangles of $\T$ sharing an edge.
\end{enumerate}
The second case requires all four weights to be $\pi/2$. On a closed surface of genus at least two these conditions are necessary and sufficient for a hyperbolic zero-defect metric \cite[Theorem~1.2]{CL}. For simplicial triangulations they also suffice on the torus \cite[Proposition~1.3]{CL}, \cite[Remark~2.5]{Takatsu}. In particular both tests are automatic for tangencies.

On the torus one can also use the following equivalent condition. For $\varnothing\ne I\subsetneq V$, let $\T_I$ consist of all simplices whose vertices lie in $I$. Let $\operatorname{Lk}(I)$ consist of the pairs $(jk,i)$ for which $ijk\in F$, $i\in I$ and $j,k\notin I$. A flat zero-defect metric exists exactly when
\begin{equation}\label{linktest}
 \sum_{(jk,i)\in\operatorname{Lk}(I)}(\pi-\Phi_{jk})
            >2\pi\chi(\T_I)
 \qquad(\varnothing\ne I\subsetneq V).
\end{equation}
This is the zero Euler characteristic case of \cite[Theorem~1.1]{CL}. To see necessity, suppose $K_i(\rho)=0$ for all $i$. Write $F_j$ for the number of faces having exactly $j$ vertices in $I$ and $E_I$ for the number of edges of $\T_I$. A face counted by $F_1$ contributes an angle strictly less than $\pi-\Phi_{jk}$ at its vertex in $I$. Indeed the Euclidean cosine formula gives $\cos\theta_i^f>-\cos\Phi_{jk}$, since $\ell_{ij}\ell_{ik}>\rho_j\rho_k$. A face counted by $F_2$ contributes strictly less than $\pi$, and one counted by $F_3$ contributes $\pi$. Some face is mixed by connectedness. Thus
\[
 2\pi|I|<\sum_{\operatorname{Lk}(I)}(\pi-\Phi_{jk})+\pi(F_2+F_3).
\]
Since $2E_I=F_2+3F_3$ and $\chi(\T_I)=|I|-E_I+F_3$, this gives \eqref{linktest}. For sufficiency we refer to \cite{CL}.

The assumption that $\T$ is simplicial is relevant here. We recall an example of Takatsu \cite[Remark~2.5]{Takatsu}. Identify opposite sides of a square divided by a diagonal. All four corners represent the same point on the torus. Subdivide one triangle by joining an interior vertex $v$ to its three corners. Assign weight $\pi/3$ to the three old edges and zero to the new edges. The three old edges still bound the other face and no circuit of four edges has total weight $2\pi$. However, for $I=\{v\}$ the left-hand side of \eqref{linktest} is
\[
          3(\pi-\pi/3)=2\pi=2\pi\chi(\T_I).
\]
Thus no flat packing exists. For the degeneration of the combinatorial Ricci flow when equality occurs in the subset inequalities, see \cite[Theorem~1.2]{Takatsu}.

For tangency packings on $S^2$ we use Koebe's theorem \cite{Koebe,BS}. A packing with disjoint disk interiors is unique up to M\"obius transformations if the orientation is fixed. For nonobtuse weights, Jiang-Luo-Zhou \cite[Theorem~4.6]{JLZ} give a sufficient condition for existence on the Riemann sphere. Some face must have total weight less than $\pi$, and every simple circuit $\gamma$ of $s$ edges separating vertices on its two sides must satisfy
\[
                    \sum_{e\in\gamma}\Phi_e<(s-2)\pi .
\]
For $s\ge5$ this follows from $\Phi_e\le\pi/2$. Their local cosine inequalities also hold for these weights. To apply Theorem~\ref{B} we still need a normalization for which the centers give small geodesic triangles satisfying \eqref{family}. We make this choice in Section~\ref{roundconstruction}.

In positive genus, a tangency packing with disjoint disk interiors determines the conformal structure of the surface up to equivalence \cite{BeSt,BS}. There are countably many finite triangulations and marking classes, whereas Teichm\"uller space is uncountable. This is one reason for allowing $g_h$ to vary in Theorem~\ref{existfamily}. The following examples illustrate the distinction between existence on a fixed triangulation and approximation of a prescribed conformal structure.

\begin{example}\label{obstruct}
Subdivide a face by joining an interior vertex $i$ to its three vertices. Give the three sides of the original face weight $\pi/2$ and the new edges arbitrary weights in $[0,\pi/2]$. For $\kappa\le0$, or for sufficiently small radii on the sphere, each new face $ijk$ satisfies $\theta_i^{ijk}<\pi/2$. Indeed, in Euclidean geometry
\[
 \ell_{ij}^2+\ell_{ik}^2>r_j^2+r_k^2=\ell_{jk}^2,
\]
while in hyperbolic geometry $\cosh\ell_{ij}\cosh\ell_{ik}>\cosh r_j\cosh r_k=\cosh\ell_{jk}$. For small spherical triangles $\cos\ell_{ij}\cos\ell_{ik}<\cos r_j\cos r_k=\cos\ell_{jk}$. In all three cases the cosine law gives the assertion. In particular $K_i>\pi/2$.

On a flat torus admitting an equilateral triangulation, take successive equilateral subdivisions of side length $h\to0$. Make the above modification in one face of each subdivision and give all vertices initial radius $h/2$. In this example only, use the initial radii in place of $\rho$ to define $z$ and $m_i$, although the initial curvature does not vanish. All face angles are uniformly bounded below and $m_i=O(h^2)$. Along \eqref{cp},
\[
       \frac{d}{dt}(m_i e^{2z_i})=-2K_i<-\pi .
\]
A positive solution cannot persist beyond $m_i/\pi=O(h^2)$. Thus even bounded degrees, bounded initial radius ratios and small triangles do not suffice for arbitrary weights in the absence of a compatibility condition.
\end{example}

\begin{example}\label{wrongclass}
Consider the lattice $\mathbb E=\mathbb Z+e^{\pi i/3}\mathbb Z$. On $\mathbb C/\mathbb E$ put a circle of radius $1/(2n)$, $n\ge3$, at each point of $n^{-1}\mathbb E/\mathbb E$. The tangency triangulation has $h=1/n$, all degrees six and all radii equal. Yet the resulting metrics cannot converge under any choice of markings to the square flat torus, even after normalizing the areas. Indeed a conformal equivalence of flat tori induces a similarity of the lattices. The two lattices have respectively six and four shortest nonzero vectors and hence represent distinct points of the moduli space.
\end{example}

\begin{example}\label{meshdesign}
Conversely, take a sequence of geodesic triangulations of $g_*$ with all edge lengths in $[\sigma h,h]$ for a fixed $\sigma>1/\sqrt2$ and $h\to0$. Set $\rho_i=h/2$. For each edge the length at angle zero is $h$ and the length at angle $\pi/2$ is $h/\sqrt2+O(h^3)$. Strict monotonicity of the length as a function of the angle gives a unique weight in $[0,\pi/2]$. This gives a regular family of reference packings on $(M,g_*)$. In particular no periodicity or equality of the edge lengths is needed.
\end{example}

\subsection{The combinatorial Ricci flow}\label{clsec}

We use $z_i=u_i-\bar u_i$ as coordinates, with $\bar u_i$ fixed throughout the flow. Thus $\partial_{z_i}=\partial_{u_i}$ and $\dot z_i=\dot u_i$. From now on we write $K_i(z)$ and $A_f(z)$ for the angle defect and the face area at the radii determined by $z$. Put $K(z)=(K_i(z))_{i\in V}$ and $A(z)=\sum_f A_f(z)$. The area denoted by $A(t)$ before Theorem~\ref{B} is now written $A(z(t))$. Thus $A(0)$ is the reference area and $A(z(0))$ is the initial area. In particular, $K(0)=0$ even when $K(z(0))\ne0$.

Summing $\sum_{i\in f}\theta_i^f=\pi+\kappa A_f$ over the faces gives
\begin{equation}\label{GB}
              \sum_i K_i(z)=2\pi\chi(M)-\kappa A(z).
\end{equation}

In Euclidean background geometry the average combinatorial curvature is $k_{\rm av}=2\pi\chi(M)/|V|$. The normalized combinatorial Ricci flow of Chow-Luo is
\[
       \dot r_i=(k_{\rm av}-K_i)r_i.
\]
This flow preserves $\sum_i\log r_i$ and coincides with \eqref{CLflow} on a torus. We recall the following results of Chow-Luo \cite[Theorems~1.1 and 1.2]{CL}.

\begin{theorem}\label{classical}
Let $(\T,\Phi)$ be a weighted triangulation of a closed connected surface $M$, with $0\le\Phi_{ij}\le\pi/2$.
If a Euclidean circle-packing metric with constant angle defect exists, the normalized Euclidean flow from any positive initial radii exists for all time. It converges exponentially to the unique such metric with the initial sum of logarithmic radii.

Suppose $\chi(M)<0$. If a hyperbolic circle-packing metric with zero angle defects exists, the hyperbolic flow \eqref{CLflow} from any positive initial radii exists for all time and converges exponentially to that metric.
\end{theorem}

We now return to the CPRF \eqref{cp}. In all three geometries put $m_i=\tfrac13\sum_{f\ni i}A_f(0)$. In the flat case $\sum_i m_i e^{2z_i}$ need not equal $A(z)$. To treat the three cases together, define
\[
 \mathcal A_h(z)=
 \begin{cases}
 \sum_i m_i e^{2z_i},&\kappa=0,\\
 A(z),&\kappa=\pm1 .
 \end{cases}
\]
Then $\mu_i=\tfrac12\partial_{z_i}\mathcal A_h$. If $M_z=\operatorname{diag}(\mu_i(z))$, equation \eqref{cp} becomes
\[
                      M_z\dot z=-K(z).
\]
In particular the directional derivative is $D\mathcal A_h(z)y=2\sum_i\mu_i(z)y_i$. By \eqref{GB},
\[
 \frac{d}{dt}\mathcal A_h(z(t))
   =2\sum_i \mu_i(z)\dot z_i
   =-2\sum_i K_i(z).
\]
Applying \eqref{GB} also to the reference packing, we get
\begin{equation}\label{area}
 \frac{d}{dt}\mathcal A_h(z)=2\kappa(\mathcal A_h(z)-\mathcal A_h(0)).
\end{equation}
This agrees in form with \eqref{areaG} for $k=\kappa$, since $\kappa\mathcal A_h(0)=2\pi\chi(M)$. In particular, the CPRF preserves $\sum_i m_i e^{2z_i}$ on a flat torus. On the sphere \eqref{area} gives the evolution of the area error stated before Theorem~\ref{B}.

\subsection{The two flows in spherical background geometry}\label{sphereCL}

For a Euclidean circle-packing metric on a triangulated sphere the average combinatorial curvature is $4\pi/|V|$. For a spherical circle-packing metric the condition $K_i=0$ for all $i$ implies $A=4\pi$. Thus the Euclidean assertion in Theorem~\ref{classical} applied to a triangulated sphere concerns a different problem from Theorem~\ref{B}.

In \cite[Section~1.4, pp.~101-102]{CL}, Chow-Luo consider the spherical background with $\Phi\equiv0$. They report numerical observations of L.-T. Cheng for the boundary of a tetrahedron and leave the general asymptotic behavior open. Their account mentions finite-time collapse. To specify the time convention, we use the spherical equation of Chow-Luo~\cite[(1.6)]{CL}, which gives
\[
 \frac{d}{dt}\log\tan(r_i/2)=-K_i\ge-2\pi .
\]
Thus in this time variable a positive radius cannot reach zero at a finite time. The bound alone does not exclude a face reaching the boundary $r_i+r_j+r_k=\pi$ of the spherical tangency domain.

Consider a spherical tangency packing. Since $\partial_{u_i}A=2\mu_i$, the two area derivatives are
\begin{equation}\label{twosphere}
 \frac{dA}{dt}=
 \begin{cases}
 -2\sum_i\mu_i K_i &\text{along \eqref{CLz}},\\[2pt]
 2(A-4\pi)&\text{along \eqref{cp}}.
 \end{cases}
\end{equation}
Both equations have the same stationary solutions. The hypersurface $A=4\pi$ is invariant under \eqref{cp}. Proposition~\ref{sameinitial} gives initial values on this hypersurface for which \eqref{cp} converges to a round packing whereas every radius tends to zero along \eqref{CLz}.

\subsection{Interpolation and norms}\label{interp}
We give the details of the radial projection used to define $I_h$ and record the estimates needed below.

We identify a function on $V$ with a column vector $y=(y_i)_{i\in V}$. Write $\one$ for the vector with all entries equal to one and $v\cdot y=v^Ty$. On a flat face $I_hy$ is the affine interpolant of the $y_i$.

On a curved reference face $f$ lift the vertices to points $\tilde p_i$ on the unit sphere or the upper unit hyperboloid. For $\lambda_i\ge0$ with $\sum_{i\in f}\lambda_i=1$, let $x=\sum_{i\in f}\lambda_i\tilde p_i$. The radial projection onto the model surface is
\[
 \pi(x)=\begin{cases}
          x/|x|,&\kappa=1,\\
          x/\sqrt{-\langle x,x\rangle},&\kappa=-1,
        \end{cases}
\]
where $\langle x,x\rangle=-x_0^2+x_1^2+x_2^2$ on $\R^{2,1}$. The denominators are positive on every sufficiently small triangle. Define $I_hy$ on the lifted face by
\[
                (I_hy)(\pi(x))=\sum_{i\in f}\lambda_i y_i.
\]
A change of lift acts by a linear isometry and commutes with radial projection. On a common edge the opposite barycentric coordinate vanishes in both triangles. Hence the two functions agree there and $I_hy$ is continuous on $M$.

For a reference triangle $f$ put $h_f=\max_{ij\subset f}\ell_{ij}(\rho)$. Unless otherwise stated $\ell_{ij}$ denotes $\ell_{ij}(\rho)$. We use the weighted $L^p$ norm
\[
 \|y\|_{p,m}=\Big(\sum_i m_i|y_i|^p\Big)^{1/p},\quad 1\le p<\infty,
\]
and write $\|y\|_m=\|y\|_{2,m}$. The discrete Dirichlet integral, with each edge counted once, is
\[
                       |y|_{1,h}^2=\sum_{ij\in E}(y_i-y_j)^2.
\]
We write $\|y\|_\infty=\max_{i\in V}|y_i|$ and put $\|y\|_{1,h}^2=\|y\|_m^2+|y|_{1,h}^2$ and $\|y\|_{X_h}=\|y\|_\infty+\|y\|_{1,h}$.
For a time interval $J$, set $\|y\|_{L^p_m(J)}=(\int_J\|y(t)\|_{p,m}^p\dd t)^{1/p}$. We abbreviate $L^p_m((s,t))$ to $L^p_m(s,t)$. For a face $f$, write $\max_f |y|=\max_{i\in f}|y_i|$ and $\osc_f y=\max_{i\in f} y_i-\min_{i\in f}y_i$. Unless specified otherwise, norms of functions on $M$ use $g_*$. In estimates $c,C$ are positive constants which may change from line to line. Subscripts indicate additional dependence. The notation $a\asymp b$ means $cb\le a\le Cb$ with constants independent of the mesh. A bound $O(b)$ has absolute value at most $Cb$.

\begin{lemma}\label{shape}
For a regular family \eqref{family} and all sufficiently small $h$, all reference face angles are bounded away from zero, the degrees are bounded, and $m_i\asymp\rho_i^2\asymp h_f^2\asymp A_f(0)$ for $i\in f$. For vertex functions $y$, smooth functions $w$ on $M$ and $1\le p<\infty$,
\begin{equation}\label{equiv}
 \begin{aligned}
  \|I_hy\|_\infty&=\|y\|_\infty,\\
  \|I_hy\|_{L^p}&\asymp\|y\|_{p,m},\\
  \|I_hy\|_{H^1}&\asymp\|y\|_{1,h}.
 \end{aligned}
\end{equation}
Moreover,
\begin{equation}
 \|I_hP_hw-w\|_\infty+h\|I_hP_hw-w\|_{H^1}
 \le Ch^2\|w\|_{C^2}.\label{ip}
\end{equation}
We shall also use $\sum_f h_f^4\le Ch^2$ and the inequalities
\begin{equation}\label{sum}
 \begin{aligned}
 \sum_f h_f^2\max_f |y|^2&\le C\|y\|_m^2,\\
 \sum_f(\osc_f y)^2&\le 2|y|_{1,h}^2 .
 \end{aligned}
\end{equation}
\end{lemma}
\begin{proof}
Divide radii and lengths on a face by $h_f$. The radii stay in a compact subinterval of $(0,\infty)$ by \eqref{family} and the length bounds. The rescaled triangles converge along subsequences to Euclidean triangles of the limiting radii and angles. Their triangle inequalities are strict even at the endpoints of the angle interval. Compactness gives the angle and area bounds. Since the angles at a vertex sum to $2\pi$, the degrees are uniformly bounded. All faces incident to $i$ have area comparable to $\rho_i^2$, so $m_i\asymp\rho_i^2$. The two inequalities in \eqref{sum} follow by counting incidences and summing face areas. Also $\sum_f h_f^4\le h^2\sum_f h_f^2\le Ch^2$.

Take $g_h$-normal coordinates at one vertex and let $x_i$ denote the coordinates of the vertices of $f$. On the affine triangle with vertices $x_i$, write $P$ for the map obtained by radial projection in the model and passage back to normal coordinates. We have
\[
        \|P-\operatorname{Id}\|_\infty+
           h_f\|DP-I\|_\infty\le Ch_f^3 .
\]
Indeed the tangential components of the model points are $x_i+O(h_f^3)$ and their normal components are $1+O(h_f^2)$. Radial projection multiplies by a factor $1+O(h_f^2)$ with derivative $O(h_f)$. Differentiating the barycentric coordinates introduces a factor at most $C/h_f$ by the angle bound. This proves the estimate. In particular the relative error in the metric is $O(h_f^2)$.

For an affine function on a Euclidean triangle of diameter one and angles bounded below, the $L^p$ norm is equivalent to the $\ell^p$ norm of its three values. Its Dirichlet integral is comparable to the sum of their squared differences, by equivalence of norms modulo constants. Rescaling and summing over the faces yield \eqref{equiv}. The maximum is attained at a vertex since the barycentric coordinates are nonnegative.

To prove \eqref{ip}, subtract from $w$ its affine Taylor polynomial at the chosen vertex. The remainders at the vertices are bounded by $Ch_f^2\|w\|_{C^2}$ and the gradient of their affine interpolation by $Ch_f\|w\|_{C^2}$. Applying the estimate for $P$ to the affine part gives
\[
 \|I_hP_hw-w\|_{L^\infty(f)}
     +h_f\|\nabla(I_hP_hw-w)\|_{L^\infty(f)}
       \le Ch_f^2\|w\|_{C^2}.
\]
Integration and the uniform comparison of $g_h$ and $g_*$ give \eqref{ip}.
\end{proof}

\section{The variational formula for combinatorial curvature}\label{calculus}

\subsection{Derivatives of the face angles}

Fix a face $f=ijk$. In this subsection $\ell_{ij}$ denotes the length at the radii $r$, and we write $s_i=S_\kappa(r_i)$ and $c_i=C_\kappa(r_i)$. Denote the cosines of $\Phi_{ij},\Phi_{ik},\Phi_{jk}$ by $\alpha,\beta,\gamma$, respectively. By the sine law,
\[
          H_f=S_\kappa(\ell_{ij})S_\kappa(\ell_{ik})\sin\theta_i^f
\]
is independent of the choice of $i\in f$. For $\kappa=0$ it is twice the area of $f$.

We shall need the variational formula of Chow-Luo \cite{CL} also when some of the intersection angles equal $\pi/2$. Since a derivative may vanish in this case, we give its exact expression in the three background geometries.

\begin{lemma}\label{jac}
For distinct $i,j$ in $f$ the coefficient $b^f_{ij}=\partial_{z_j}\theta_i^f$ is symmetric, and
\begin{equation}\label{weights}
 \begin{aligned}
 b^f_{ij}=\frac{s_i s_j}{S(\ell_{ij})^2 H_f}
 \big[&s_i s_j c_k(1-\alpha^2)+s_i s_k c_j(\gamma+\alpha\beta)\\
      &+s_j s_k c_i(\beta+\alpha\gamma)\big].
 \end{aligned}
\end{equation}
The diagonal derivative satisfies
\begin{equation}\label{diag}
 -\partial_{z_i}\theta_i^f=C(\ell_{ij})b^f_{ij}+C(\ell_{ik})b^f_{ik}.
\end{equation}
In particular $b^f_{ij}\ge0$, with equality if and only if $\Phi_{ij}=0$ and $\Phi_{ik}=\Phi_{jk}=\pi/2$. If $\kappa=\pm1$, the contribution of $f$ to $\mu_i$ is
\begin{equation}\label{muf}
 \mu_{i,f}=\tfrac12\partial_{z_i}A_f
     =\sum_{j\in f\setminus\{i\}}\frac{1-C(\ell_{ij})}{2\kappa}\,b^f_{ij}>0 .
\end{equation}
\end{lemma}
\begin{proof}
For $\kappa=\pm1$ write $X=C(\ell_{ij})$, $Y=C(\ell_{ik})$, $Z=C(\ell_{jk})$. By \eqref{curv} and $dr_j/dz_j=s_j$,
$\partial_{z_j}X=c_jX-c_i$ and $\partial_{z_j}Z=c_jZ-c_k$. Differentiating the cosine law for $\theta_i^f$ gives
\[
 H_f\dd\theta_i^f=-\kappa\left(\dd Z+
 \frac{XZ-Y}{1-X^2}\dd X+\frac{YZ-X}{1-Y^2}\dd Y\right).
\]
Consequently
\[
 S(\ell_{ij})^2H_f b^f_{ij}
 =c_j(XY-Z)+c_i(XZ-Y)-c_k(X^2-1).
\]
Insert $Y=c_i c_k-\kappa\beta s_i s_k$ and $Z=c_j c_k-\kappa\gamma s_j s_k$. The coefficient of $c_k$ simplifies to
$(1-c_i^2)(1-c_j^2)-(X-c_ic_j)^2=s_i^2s_j^2(1-\alpha^2)$.
The part involving $s_k$ is
\[
 -\kappa s_k\{\beta s_i(c_jX-c_i)+\gamma s_j(c_iX-c_j)\}.
\]
Using $X=c_i c_j-\kappa\alpha s_i s_j$ and $1-c_i^2=\kappa s_i^2$, we obtain
\begin{align*}
 c_jX-c_i&=-\kappa(c_i s_j^2+\alpha c_j s_i s_j),\\
 c_iX-c_j&=-\kappa(c_j s_i^2+\alpha c_i s_i s_j).
\end{align*}
Substitution proves \eqref{weights}. The expression is symmetric in $i,j$. To compute the diagonal derivative, apply $\partial_{z_i}+X\partial_{z_j}+Y\partial_{z_k}$ to the cosine law above. The derivatives of $X,Y,Z$ in this direction are respectively
\begin{align*}
 &-c_j(1-X^2),\\
 &-c_k(1-Y^2),\\
 &c_j(XZ-Y)+c_k(YZ-X).
\end{align*}
The three terms in the differential of $\theta_i^f$ cancel. This proves \eqref{diag}.

If $\kappa=0$, then
\[
 \cos\theta_i^f=
 \frac{r_i^2+\alpha r_i r_j+\beta r_i r_k-\gamma r_jr_k}
      {\ell_{ij}\ell_{ik}} .
\]
Differentiating with respect to $z_j$ and using $\ell_{ij}\partial_{r_j}\ell_{ij}=r_j+\alpha r_i$ gives
\[
 H_f b^f_{ij}
 = r_j\left(\frac{(r_j+\alpha r_i)\ell_{ik}}{\ell_{ij}}\cos\theta_i^f
          -\alpha r_i+\gamma r_k\right).
\]
This is \eqref{weights} with $s_i=r_i$ and $c_i=1$. Since a common scaling preserves the angles, $\sum_{\nu\in f}\partial_{z_\nu}\theta_i^f=0$, proving \eqref{diag}.

All three terms in the bracket are nonnegative. Their simultaneous vanishing requires $\alpha=1$, $\beta=\gamma=0$. Thus at most one of the three coefficients $b^f_{ij}$ on a face can vanish. Differentiate $\sum_{\nu\in f}\theta_\nu^f=\pi+\kappa A_f$ and use symmetry and \eqref{diag}. In detail,
\[
 \kappa\,\partial_{z_i}A_f
 =\partial_{z_i}\theta_i^f+\sum_{j\in f\setminus\{i\}}\partial_{z_i}\theta_j^f
 =\sum_{j\in f\setminus\{i\}}\big(1-C(\ell_{ij})\big)b^f_{ij}.
\]
In either curved geometry $(1-C(\ell_{ij}))/\kappa>0$. At least one of the two coefficients at $i$ is positive, proving \eqref{muf}.
\end{proof}

Write $j\sim i$ for $ij\in E$ and put $B_{ij}(z)=\sum_{f\supset ij} b^f_{ij}(z)$. We use the nonnegative discrete Laplace operator
\[
                  (L_zv)_i=\sum_{j\sim i} B_{ij}(z)(v_i-v_j).
\]
Its Dirichlet form is
\[
 Q_z(v,y)=v^TL_zy=\sum_{ij\in E}B_{ij}(z)(v_i-v_j)(y_i-y_j).
\]
We use the same notation for the diagonal matrix $M_z$ and its bilinear form $M_z(v,y)=v^TM_zy$. We omit the second argument of either form when it equals the first. By Lemma~\ref{jac}, the Jacobian matrix $DK(z)=(\partial_{z_j}K_i)$ satisfies
\begin{equation}\label{linear}
             DK(z)=L_z-2\kappa M_z .
\end{equation}
Indeed, the off-diagonal entry at $ij\in E$ is $-B_{ij}$. By \eqref{diag} and \eqref{muf}, the diagonal entry at $i$ is $\sum_{j\sim i}B_{ij}-2\kappa\mu_i$. The vertex area decomposes as $\mu_i(z)=\sum_{f\ni i}\mu_{i,f}(z)$. For $\kappa=0$ the mass on a face is defined as $\mu_{i,f}=A_f(0)e^{2z_i}/3$. For $\kappa\ne0$ it is given by \eqref{muf} and depends only on the current radii and the prescribed weights. This last property will allow us to change the reference packing on the sphere.

\subsection{Uniform local coefficient estimates}

Fix a regular family \eqref{family} and $B>0$. For $\|z\|_\infty\le B$, the expansion $r_i=e^{z_i}\rho_i(1+O_B(\rho_i^2))$ from the Introduction shows that adjacent radii remain uniformly comparable. The proof of Lemma~\ref{shape} therefore applies to the deformed faces for all sufficiently small $h$. In particular, all these faces are admissible and their angles stay in a compact subinterval of $(0,\pi)$. We continue to measure $h_f$ and $\ell_{ij}$ in the reference metric unless the argument $r$ is indicated.

\begin{lemma}\label{uniform}
Suppose that $\|z\|_\infty\le B$. Then $\mu_{i,f}\asymp h_f^2$, $\mu_i\asymp m_i$ and $0\le b^f_{ij}\le C$. For every vertex function $y$,
\begin{equation}\label{coerc}
                   c|y|_{1,h}^2\le Q_z(y)\le C|y|_{1,h}^2 .
\end{equation}
The directional derivatives in the direction $v$ satisfy
\begin{equation}\label{coeff}
  |D b^f_{ij}[v]|+h_f^{-2}|D\mu_{i,f}[v]|\le C\max_f|v|.
\end{equation}
For a constant $c$ with $|c|\le B$,
\begin{equation}\label{freeze}
 \begin{aligned}
 b^f_{ij}(c\one)&=b^f_{ij}(0)+O(h_f^2),\\
 \sum_{i\in f}\mu_{i,f}(c\one)&=e^{2c}A_f(0)+O(h_f^4).
 \end{aligned}
\end{equation}
The remainders satisfy the same bounds after differentiation in $c$. In addition the second directional derivatives in the vertex variables obey
\[
 |D^2 b^f_{ij}[v,y]|+h_f^{-2}|D^2\mu_{i,f}[v,y]|
 \le C\max_f|v|\max_f|y|.
\]
\end{lemma}
\begin{proof}
Divide all lengths by $h_f$. With $x_i=\rho_i/h_f$, the functions $r_i/h_f$ are smooth in $(h_f^2,x_i,z_i)$ near $h_f=0$ and have value $e^{z_i}x_i$ there. For the side lengths use $2(1-C(\ell))/(\kappa h_f^2)$ in the curved cosine law. For example, writing $\lambda=h_f^2$ and $a=(\ell/h_f)^2$, the function
\[
       \frac{2(1-C(\sqrt{\lambda a}))}{\kappa\lambda}
               =a-\frac{\kappa\lambda a^2}{12}+O(\lambda^2)
\]
extends analytically through $\lambda=0$ with derivative one in $a$ there. The right-hand side obtained from \eqref{curv} also extends smoothly, with positive Euclidean squared length as its limit. Inverting near that limit gives the same assertion for $\ell/h_f$. The cosine law for angles after cancellation of $h_f^2$ is smooth on the compact set so obtained. The angles stay away from $0,\pi$. In particular $H_f/h_f^2$ has positive lower bound.

The area divided by $h_f^2$ also extends smoothly. For instance use the angle excess divided by $\kappa h_f^2$, whose numerator vanishes at $h_f=0$ before division. The limit is the Euclidean area by the normal coordinate comparison in Lemma~\ref{shape}. At constant $c$ this area is $e^{2c}$ times the reference Euclidean area. In the curved cases $\tfrac12(d/dc)A_f(c\one)=\sum_{i\in f}\mu_{i,f}(c\one)$, which gives the second estimate in \eqref{freeze}. In the flat case this estimate is an identity by definition. Formula \eqref{weights} has a homogeneous degree-zero Euclidean limit, proving its part of \eqref{freeze}.

The first and second derivatives of $b^f_{ij}$ and $h_f^{-2}\mu_{i,f}$ are bounded on this compact set. By \eqref{weights} at most one of the three coefficients $b^f_{ij}$ vanishes, also at $h_f=0$. The second largest coefficient is therefore positive on the entire compact set and has a positive minimum. Thus, after a permutation of $i,j,k$, both $b^f_{ik}$ and $b^f_{jk}$ are bounded below by a positive constant independent of $f$. Since
\[
        (y_i-y_j)^2\le 2(y_i-y_k)^2+2(y_j-y_k)^2,
\]
the Dirichlet form on $f$ is comparable with the sum of the three squared differences. Summing over $f$ proves \eqref{coerc}. Each vertex is incident to at least one of these two edges. For $\kappa\ne0$ we use \eqref{muf} and
\[
 \frac{1-C(\ell_{ij}(r))}{2\kappa h_f^2}
       =\frac{\ell_{ij}(r)^2}{4h_f^2}+O(h_f^2)
\]
to get the lower bound for $\mu_{i,f}$. In the Euclidean case the bound follows directly from its definition.
\end{proof}

Integrating along the segment joining $x$ and $y$, where $x,y,q$ have maximum norm at most $B$, gives the following estimates for arbitrary $v,w$.
\begin{align}
 |v^T(DK(x)-DK(y))w|
   &\le C\|x-y\|_\infty\|v\|_{1,h}\|w\|_{1,h},\label{lipD}\\
 |\mathcal A_h(y)-\mathcal A_h(x)-2M_q(y-x,\one)|
   &\le C(\|x-q\|_m+\|y-q\|_m)\|y-x\|_m .\label{lipA}
\end{align}
For the first inequality, use \eqref{coeff} in the edge and mass forms and Cauchy-Schwarz. For the second, integrate the derivative along $x+s(y-x)$, bound the difference on a face by $Ch_f^2\max_f|x+s(y-x)-q|\max_f|y-x|$, and use \eqref{sum}.

\subsection{The Ricci potential}

By the symmetry of $DK$, the $1$-form $\sum_i K_i\,dz_i$ is closed. For small $h$ the entire box $\|z\|_\infty\le B$ is admissible. Since the box is convex, the integral of this form is independent of the path in it. The Ricci potential, normalized by $W(0)=0$, is
\[
                  W(z)=\int_0^1 K(sz)\cdot z\dd s.
\]
Indeed, differentiation in the direction $v$ gives
\[
 DW(z)v=\int_0^1\frac{d}{ds}\big(sK(sz)\cdot v\big)\dd s
       =K(z)\cdot v .
\]
Along a solution of \eqref{cp}, put $\D(z)=\sum_i K_i(z)^2/\mu_i(z)$. Then
\begin{equation}\label{diss}
        -\frac{d}{dt}W(z(t))=\D(z(t))=M_z(\dot z).
\end{equation}
In spherical geometry the quadratic form in \eqref{linear} is negative on constants. We shall use the area constraint before asserting any local coercivity there.

\subsection{Dual edges for intersecting circles}\label{cells}
\begin{figure}[htbp]
\centering
\setlength{\unitlength}{1pt}
\begin{picture}(405,156)
\small
\linethickness{.55pt}
\qbezier(16,19)(96,19)(176,19)
\qbezier(16,19)(48,79)(80,139)
\qbezier(80,139)(128,79)(176,19)
\qbezier(230,19)(310,19)(390,19)
\qbezier(230,19)(270,59)(310,99)
\qbezier(310,99)(350,59)(390,19)
{\color[rgb]{0.07,0.27,0.56}\linethickness{1.05pt}
\qbezier(98.64,19)(98.64,38.91)(98.64,58.82)
\qbezier(98.64,58.82)(74.74,71.57)(50.84,84.32)
\qbezier(98.64,58.82)(112.51,69.92)(126.38,81.02)
\qbezier(270,59)(290,39)(310,19)
\qbezier(310,19)(330,39)(350,59)
\put(98.64,58.82){\circle*{4}}
\put(98.64,19){\circle*{3}}
\put(50.84,84.32){\circle*{3}}
\put(126.38,81.02){\circle*{3}}
\put(270,59){\circle*{3}}
\put(310,19){\circle*{4}}
\put(350,59){\circle*{3}}}
\put(16,19){\circle*{3}}\put(176,19){\circle*{3}}\put(80,139){\circle*{3}}
\put(230,19){\circle*{3}}\put(390,19){\circle*{3}}\put(310,99){\circle*{3}}
\put(13,8){\makebox(0,0){$i$}}\put(180,8){\makebox(0,0){$j$}}
\put(80,149){\makebox(0,0){$k$}}\put(98.64,70){\makebox(0,0){$O$}}
\put(98.64,7){\makebox(0,0){$t_{ij}$}}\put(38,87){\makebox(0,0){$t_{ik}$}}
\put(139,87){\makebox(0,0){$t_{jk}$}}
\put(64,44){\makebox(0,0){$D_{i,f}$}}
\put(227,8){\makebox(0,0){$i$}}\put(393,8){\makebox(0,0){$j$}}
\put(310,111){\makebox(0,0){$k$}}\put(310,7){\makebox(0,0){$O=t_{ij}$}}
\put(257,65){\makebox(0,0){$t_{ik}$}}\put(363,65){\makebox(0,0){$t_{jk}$}}
\put(310,61){\makebox(0,0){$D_{k,f}$}}
\end{picture}
\caption{Power centers in Euclidean comparison triangles. The blue segments are the dual edges before the small inward displacement. On the left all three heights are positive. On the right equal radii and $\Phi_{ij}=0$, $\Phi_{ik}=\Phi_{jk}=\pi/2$ give $b^f_{ij}=0$. The other two dual edges still have positive length.}\label{fig:dual}
\end{figure}
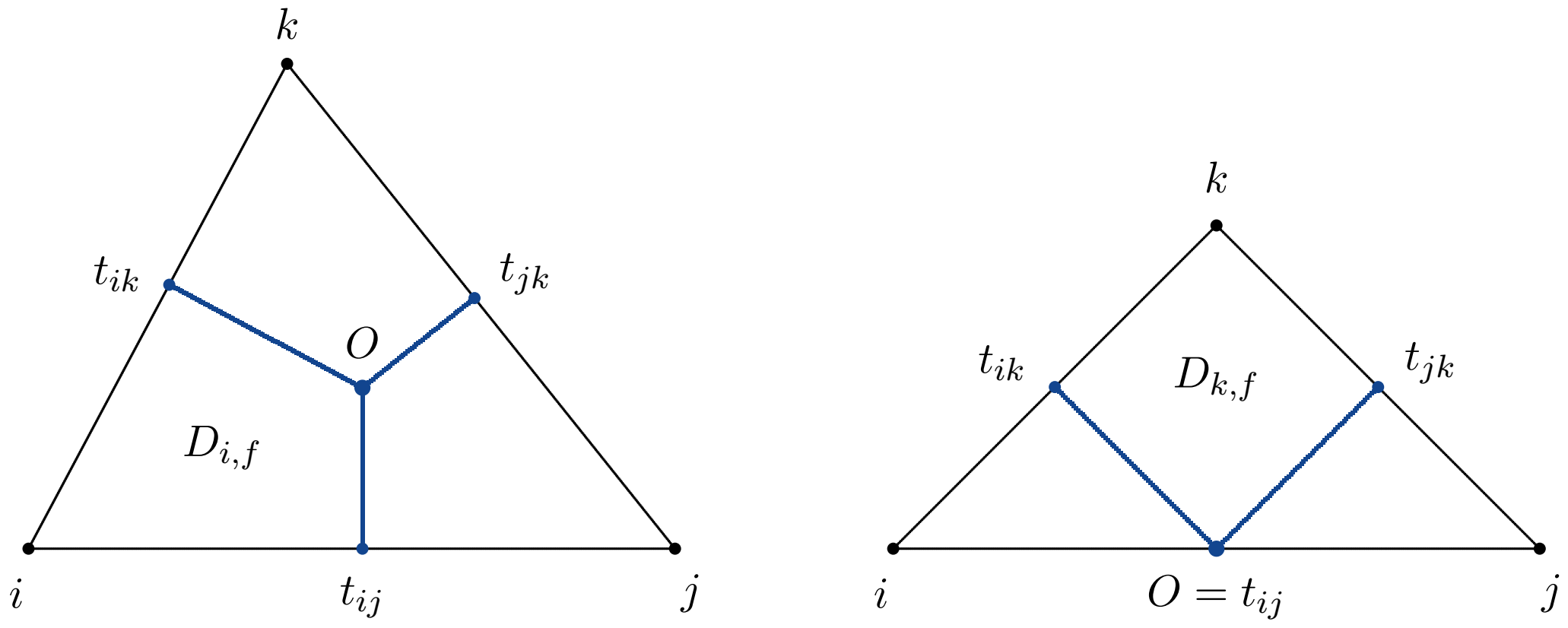

We construct a decomposition of $(M,g_h)$ dual to the geodesic triangulation. For Euclidean tangency packings the incenter projects orthogonally onto the three points of tangency. For intersecting circles we first work in the Euclidean comparison triangle with the same radii and weights. We use its radical center $O$, that is, the point having equal powers with respect to the three circles. The power of $x$ with respect to the circle of center $p$ and radius $\rho$ is $|x-p|^2-\rho^2$. As Figure~\ref{fig:dual} shows, $O$ may lie on the boundary. We move it slightly into the face while keeping the endpoints of the dual edges on the sides fixed. In all three geometries let $t_{ij}$ be the point on $ij$ at distance
\begin{equation}\label{foot}
 d_{ij}=\frac{\ell_{ij}^2+\rho_i^2-\rho_j^2}{2\ell_{ij}}
\end{equation}
from $p_i$. This lies in the edge for fine meshes by \eqref{euc}, compactness after rescaling and the $O(h_f^2)$ relative error in squared lengths. Since $d_{ij}+d_{ji}=\ell_{ij}$, both incident faces use the same point.

\begin{lemma}\label{flux}
For all sufficiently small $h$, in each reference face $f=ijk$ there is a point $o_f$ in its interior such that joining it to the three $t_{ij}$ by geodesic segments subdivides $f$ into three vertex cells $D_{i,f}$. On the segment $[t_{ij},o_f]$ let $n_i$ be the outward unit normal to $D_{i,f}$, pointing toward $D_{j,f}$, and let $ds$ be arc length in $g_h$. For every smooth function $\psi$ on $M$,
\begin{equation}\label{fluxeq}
 \int_{[t_{ij},o_f]}\partial_{n_i}\psi\dd s
   =b^f_{ij}(0)(\psi(p_j)-\psi(p_i))+O(h_f^2\|\psi\|_{C^2}).
\end{equation}
The formula holds even if $b^f_{ij}(0)=0$.
\end{lemma}
\begin{proof}
First form the Euclidean triangle with radii $\rho$ and the given angles by \eqref{euc}. Denote its side lengths by $\ell^E_{ij}$ and its vertices by $x_i$. Its power center $O$ is the solution of
$|O-x_i|^2-\rho_i^2=|O-x_j|^2-\rho_j^2$ for every pair. The orthogonal projection on $ij$ is at the distance \eqref{foot} with $\ell^E$ in place of $\ell$. The signed height toward $x_k$ equals $\ell^E_{ij}b^{f,E}_{ij}$ with $b^{f,E}$ evaluated in this Euclidean triangle. Indeed, set $x_i=0$, $x_j=(\ell^E_{ij},0)$, $x_k=(a,b)$ with $b>0$. Writing $O=(O_1,O_2)$ and denoting the Euclidean version of \eqref{foot} by $d^E_{ij}$ gives $O_1=d^E_{ij}$ and
\[
 bO_2=((\ell^E_{ik})^2+\rho_i^2-\rho_k^2)/2-a d^E_{ij}.
\]
Substituting $a=((\ell^E_{ij})^2+(\ell^E_{ik})^2-(\ell^E_{jk})^2)/(2\ell^E_{ij})$ and using \eqref{weights} with $H_f=b\ell^E_{ij}$ gives $O_2=\ell^E_{ij}b^{f,E}_{ij}$. All three signed heights are nonnegative, so $O$ lies in the closed triangle.

Let $\lambda$ be the vector of barycentric coordinates of $O$. Define $o_f$ by the coordinates $(1-h_f^2)\lambda+h_f^2(1,1,1)/3$ in the parametrization of Section~\ref{interp}. This point lies in the interior even when $O$ lies on a side. In normal coordinates at $p_i$, with $ij$ horizontal, the vertices, the points $t_{ij}$ and $o_f$ differ from their Euclidean counterparts by $O(h_f^3)$. This follows from \eqref{foot}, Lemma~\ref{shape} and the expansion of the edge lengths in Lemma~\ref{uniform}.

Orient the segment as part of the positive boundary of $D_{i,f}$. Since the metric in these coordinates is $I+O(h_f^2)$, integration of the outward normal gives, up to $O(h_f^3)$, the clockwise rotation by $\pi/2$ of the displacement along the segment. By the height formula above,
\[
       \int_{[t_{ij},o_f]} n_i\dd s
          = b^{f,E}_{ij}(x_j-x_i)+O(h_f^3).
\]
The error in replacing $\nabla\psi$ by $\nabla\psi(p_i)$ is at most $Ch_f^2\|\psi\|_{C^2}$. Taylor's formula along $ij$ and $b^f_{ij}(0)=b^{f,E}_{ij}+O(h_f^2)$ give \eqref{fluxeq}. The estimate uses the displacement vector directly and does not involve division by the length of the dual edge. It therefore also holds when $b^f_{ij}(0)=0$.
\end{proof}

\section{Approximation on a fixed time interval}\label{finite}

We first prove the estimate in the norm \eqref{error} on a fixed time interval, assuming $\eps_h\to0$ as in \eqref{initial}. In Section~\ref{rough} we shall remove the assumption on the initial gradients.

\begin{theorem}\label{FT}
Let $(\T_h,\Phi_h,\rho,g_h)$ be a regular family of reference packings for $(M,g_*)$ as in \eqref{family}, with $0\le\Phi_{ij}\le\pi/2$. Let $\varphi$ be a smooth solution of \eqref{smooth} on $[0,T]$, where $0<T<\infty$. If the initial radii satisfy $\eps_h\to0$, then for all sufficiently small $h$ the CPRF \eqref{cp} exists on $[0,T]$ and
\[
 \sup_{[0,T]}\|z-P_h\varphi\|_{X_h}+
 \|\dot z-P_h\varphi_t\|_{L^2_m(0,T)}+\E_h([0,T])\le C_T b_h .
\]
On the sphere this estimate requires no normalization of either initial area.
\end{theorem}

One might try to prove Theorem~\ref{FT} by comparing $K_i/\mu_i$ with $K_G-\kappa$ at $p_i$. The following example shows that this pointwise comparison fails even on a flat torus.

\begin{example}\label{pointwise}
On the flat unit square torus take a square lattice of spacing $a=1/(2n)$. Color the vertices by the parity of the sum of their lattice indices. In each square draw the diagonal joining its two even vertices. Put $\rho_i=a/\sqrt2$ at every vertex. Give the square edges angle $\pi/2$ and the diagonals angle zero. The cosine law gives precisely the square edges and diagonals, hence a regular family with $h=\sqrt2 a$, $R=1$ and $\delta_h=0$.

By \eqref{weights}, the coefficient on a diagonal is zero and those on the other two edges of a face are $1/2$. Hence $(L_0y)_i$ is $4y_i$ minus the sum of $y$ at the four nearest neighbors. The number of incident triangles is eight at an even vertex and four at an odd vertex. Therefore
\[
 m_i=\begin{cases}
       4a^2/3,&i\text{ even},\\
       2a^2/3,&i\text{ odd}.
       \end{cases}
\]
Consider $w(x,y)=\cos(2\pi x)$ and a vertex $p_i$ on $x=0$. In its star the differences from $w(p_i)$ are $O(a^2)$. Scale invariance, Taylor expansion in these differences, and the bounded second derivatives of the face angles give
\[
 K_i(P_hw)=(L_0P_hw)_i+O(a^4)
     =2(1-\cos(2\pi a))+O(a^4)=-a^2\Delta_*w(p_i)+O(a^4).
\]
After division by $m_i e^{2w(p_i)}$ the limits at even and odd vertices are $3/4$ and $3/2$ times the smooth curvature, respectively. For example, take the neighboring vertices $(0,0)$ and $(0,a)$ approaching the same point. Thus the two sequences approach the same point but give different limits for the curvature per unit area.
\end{example}

\subsection{An estimate for the curvature in integral form}

Let $U=P_h\varphi$ and put $\eta_h=h+\delta_h$. Substitution of $U$ into the discrete equation gives the residual
\[
             \RR=M_U\dot U+K(U).
\]
Choose an orientation of each edge and write $\delta_{ij}y=y_i-y_j$. For a function $J$ on the oriented edges we define $\operatorname{div}_h J$ by
\[
        (\operatorname{div}_h J)\cdot y=\sum_{ij\in E}J_{ij}\delta_{ij}y .
\]
In particular, $\operatorname{div}_h J$ has zero sum. We shall use this cancellation to estimate $\RR$ in the dual of the discrete $H^1$ norm.

\begin{lemma}\label{res}
Under the geometric and smoothness assumptions of Theorem~\ref{FT}, one can choose a vertex function $\mathbf f(t)=(f_i(t))_{i\in V}$ and an edge function $J(t)$ on $[0,T]$ such that $\RR=\mathbf f+\operatorname{div}_h J$ and
\begin{equation}\label{resid}
 \begin{aligned}
 |J_{ij}|+|\dot J_{ij}|&\le C_T\ell_{ij}^2,\\
 |f_i|+|\dot f_i|&\le C_T\eta_h m_i .
 \end{aligned}
\end{equation}
Consequently, for every vertex function $y$,
\[
           |\RR\cdot y|+|\dot\RR\cdot y|\le C_T\eta_h\|y\|_{1,h}.
\]
\end{lemma}
\begin{proof}
Since the defects vanish at the reference radii, integrate \eqref{linear} on the segment $sU$, $0\le s\le1$, to obtain
\[
 K(U)=\int_0^1 (L_{sU}U-2\kappa M_{sU}U)\dd s .
\]
For $f=ijk$, \eqref{coeff} and \eqref{freeze} give
\[
 \begin{aligned}
 |b^f_{ij}(sU)-b^f_{ij}(0)|
 &\le |b^f_{ij}(sU)-b^f_{ij}(sU_i\one)|
      +|b^f_{ij}(sU_i\one)-b^f_{ij}(0)|\\
 &\le C_T(\osc_f U+h_f^2)\le C_T h_f .
 \end{aligned}
\]
Let $D_i=\bigcup_{f\ni i}D_{i,f}$ be the cell at $i$ from Lemma~\ref{flux}. Since $|\delta_{ij}U|\le C_T h_f$, replacing $b^f_{ij}(sU)$ by $b^f_{ij}(0)$ in the edge term costs $O_T(h_f^2)$. By \eqref{fluxeq}, the resulting term is the negative of the outward flux across $[t_{ij},o_f]$ up to the same error. Summing over the boundary of $D_i$ gives
\[
 (L_{sU}U)_i=-\int_{D_i}\Delta_{g_h}\varphi\dd A_{g_h}
                        +\sum_{j\sim i}J_{ij}(s),
\]
where $J_{ij}(s)$ is the sum of the errors from the two faces incident to $ij$. Both the discrete difference and the outward normal change sign when $i$ and $j$ are interchanged. Hence $J_{ji}(s)=-J_{ij}(s)$ and $|J_{ij}(s)|\le C_T\ell_{ij}^2$.

For the mass terms fix one face $f=ijk$ and $s\in[0,1]$. For each vertex $\nu$ of the face and a smooth test function $\psi$ define the local quadrature discrepancy by
\[
 c_\nu=\mu_{\nu,f}(sU)\psi(p_\nu)-
     \int_{D_{\nu,f}}e^{2s\varphi}\psi\dd A_{g_h}\quad(\nu\in f).
\]
Each $c_\nu$ is $O_T(h_f^2)$, but their sum is $O_T(h_f^3)$. Replacing $\varphi,\psi$ by their values at $p_i$ in the sum and using \eqref{freeze}, we have
\[
 \sum_{\nu\in f} c_\nu
 =\psi(p_i)\left(\sum_{\nu\in f}\mu_{\nu,f}(sU_i\one)
                -e^{2sU_i}A_f(0)\right)+O_T(h_f^3)=O_T(h_f^3).
\]
For every vertex function $y$ we have the identity
\[
 \sum_{\nu\in f}c_\nu y_\nu
   =c_j(y_j-y_i)+c_k(y_k-y_i)+y_i\sum_{\nu\in f}c_\nu .
\]
The first two terms multiply differences of vertex values, so they can be assigned to $J$ on edges $ij$ and $ik$ with signs given by the chosen orientations. Each coefficient is $O_T(h_f^2)$. The last term contributes to the vertex source at $i$. Summing $O_T(h_f^3)$ over the faces at $i$ gives at most $C_T h m_i$, since $h_f\le h$ and $\sum_{f\ni i}h_f^2\le C m_i$.

Apply the preceding computation to $\psi=\varphi$ in the integral for $K(U)$ and to $\psi=\varphi_t$ at $s=1$ in $M_U\dot U$. The sum of the integrands is
\[
 \begin{aligned}
 &e^{2\varphi}\varphi_t-\Delta_{g_h}\varphi
       -2\kappa\int_0^1\varphi e^{2s\varphi}\dd s\\
 &\hspace{20mm}=(\Delta_*-\Delta_{g_h})\varphi
 \end{aligned}
\]
by \eqref{smooth}. Its integral over $D_i$ is bounded by $C_T\delta_h m_i$. This proves the estimates without time derivatives.

The sets $D_i$ are independent of time. For the time derivative of the edge coefficient put $a=sU_i$ and $b=b^f_{ij}$ on a fixed face. Then
\begin{align*}
 \partial_t b(sU)
 &=\big(Db(sU)-Db(a\one)\big)[s\dot U]\\
 &\quad+Db(a\one)[s(\dot U-\dot U_i\one)]
       +s\dot U_i\frac{d}{da}b(a\one).
\end{align*}
The first term is $O_T(h_f)$ by the second derivative bound of Lemma~\ref{uniform} and $\osc_f U\le C_T h_f$. The second has the same bound since $\osc_f\dot U\le C_T h_f$. The third is $O_T(h_f^2)$ by \eqref{freeze}. Multiplying by $\delta_{ij}U$ or differentiating that difference therefore preserves the $O_T(h_f^2)$ flux error.

For the quadrature error there is an additional factor $h_f^2$ in the derivative bounds. For constant values on a face we differentiate the second identity of \eqref{freeze}. Terms with a derivative on $\psi$ are covered by the same argument with $\dot\psi$. Thus the differentiated sum of the three discrepancies is still $O_T(h_f^3)$, including when $\psi=\varphi_t$.

Finally $|\mathbf f\cdot y|\le C_T\eta_h(\sum_i m_i)^{1/2}\|y\|_m$ and
\[
 \left|\sum_{ij}J_{ij}\delta_{ij}y\right|
 \le C_T\left(\sum_{ij}\ell_{ij}^4\right)^{1/2}|y|_{1,h}
 \le C_T h |y|_{1,h}
\]
by $\sum_{ij}\ell_{ij}^4\le C\sum_f h_f^4\le Ch^2$ from Lemma~\ref{shape}. The same bounds apply after differentiation. In particular these estimates do not divide the individual residuals by the smallest vertex area.
\end{proof}

\begin{corollary}\label{correct}
Let $(S^2,g_*)$ be the unit round sphere with a regular family of reference packings. Suppose $\varphi_0\in C^\infty(S^2)$ and $\int_{S^2}e^{2\varphi_0}\dd A_*=4\pi$. For sufficiently small $h$ there is a unique $s_h\in[-1,1]$ such that
\[
                 A(P_h\varphi_0+s_h\one)=4\pi,
                 \qquad |s_h|\le Ch .
\]
More generally, if $\|x_h-P_h\varphi_0\|_\infty=o(1)$, there is a unique $s_h\in[-1,1]$ such that $A(x_h+s_h\one)=4\pi$, and $|s_h|\le C(h+\|x_h-P_h\varphi_0\|_m)$.
\end{corollary}
\begin{proof}
By the face area expansion in the proof of Lemma~\ref{uniform}, replacing $\varphi_0$ on each face by its value at one vertex gives $A(P_h\varphi_0)=4\pi+O(h)$. On the segment joining $P_h\varphi_0$ to $x_h$ we have $\mu_i\asymp m_i$ by the same lemma. Integrating $DA$ along this segment and using Cauchy-Schwarz gives
\[
 |A(x_h)-4\pi|\le C(h+\|x_h-P_h\varphi_0\|_m).
\]
For $|s|\le1$ the derivative of $A(x_h+s\one)$ is $2\sum_i\mu_i(x_h+s\one)\ge c\sum_i m_i=4\pi c$. Thus the area is strictly increasing in $s$ and attains $4\pi$ exactly once in $[-1,1]$ for small $h$. The derivative bound gives the stated estimate. Taking $x_h=P_h\varphi_0$ proves the first assertion.
\end{proof}

\subsection{Relative energy estimates}

Let $e=z-U$ and consider the Taylor remainder of the Ricci potential
\[
               B=W(z)-W(U)-K(U)\cdot e .
\]
Taylor's formula gives
\[
            B=\int_0^1(1-s)e^TDK(U+se)e\dd s.
\]
Thus \eqref{linear} and Lemma~\ref{uniform} imply, for bounded $z,U$,
\begin{equation}\label{relativeB}
     c|e|_{1,h}^2-C\|e\|_m^2\le B\le C\|e\|_{1,h}^2 .
\end{equation}
For $N=K(z)-K(U)-DK(U)e$, we also have
\begin{equation}\label{nonlinearerror}
        |N\cdot P_h\psi|\le C\|\psi\|_{C^1}\|e\|_{1,h}^2 .
\end{equation}
Indeed, by symmetry,
\[
 N\cdot P_h\psi=\int_0^1 e^T\{DK(U+se)-DK(U)\}P_h\psi\dd s.
\]
In the edge terms one factor is the oscillation of $e$ and the other is a difference of smooth samples of size $O(h_f)\|\psi\|_{C^1}$. In a mass term the small factor comes from the derivative of the mass itself. Hence the contribution on $f$ is bounded by
$C\|\psi\|_{C^1}(h_f\max_f|e|\osc_f e+h_f^2\max_f|e|^2)$ by \eqref{coeff}. Sum using \eqref{sum}.

Subtract $M_U\dot U+K(U)=\RR$ from $M_z\dot z+K(z)=0$ to obtain
\begin{equation}\label{difference}
 M_z\dot e=-K(z)+K(U)-(M_z-M_U)\dot U-\RR .
\end{equation}
A prime on a time-dependent scalar denotes its time derivative. Differentiating $B$ and using symmetry of $DK(U)$ gives
\[
 B'=(K(z)-K(U))\cdot\dot e+N\cdot\dot U.
\]
Taking the scalar product of \eqref{difference} with $\dot e$ and using the product rule for $\RR\cdot e$ now gives
\begin{equation}\label{relative}
 (B+\RR\cdot e)' + M_z(\dot e)
 =-(M_z-M_U)(\dot U,\dot e)+N\cdot\dot U+\dot\RR\cdot e .
\end{equation}
Including $\RR\cdot e$ in the energy avoids estimating the spatial differences of $\dot e$.

\begin{lemma}\label{energy}
On any subinterval $[0,s]\subset[0,T]$ on which $\|e\|_\infty\le1$,
\[
 \sup_{[0,s]}\|e\|_{1,h}^2+\int_0^s\|\dot e\|_m^2\dd t\le C_T b_h^2 .
\]
\end{lemma}
\begin{proof}
For positive constants $C_1,C_2$ to be chosen, use the energy
\[
          H=B+\RR\cdot e+C_1\|e\|_m^2+C_2\eta_h^2 .
\]
By \eqref{relativeB} and Lemma~\ref{res}, we can first choose $C_1$ and then $C_2$ sufficiently large that $H\asymp\|e\|_{1,h}^2+\eta_h^2$. By \eqref{coeff}, \eqref{sum}, \eqref{nonlinearerror} and Lemma~\ref{res},
\begin{align*}
 |(M_z-M_U)(\dot U,\dot e)|&\le C_T\|e\|_m\|\dot e\|_m,\\
 |N\cdot\dot U|&\le C_T\|e\|_{1,h}^2,\\
 |\dot\RR\cdot e|&\le C_T\eta_h\|e\|_{1,h}.
\end{align*}
Using Young's inequality in \eqref{relative}, also for $2C_1\sum_i m_ie_i\dot e_i$, we obtain
\[
                      H'+c\|\dot e\|_m^2\le C_T H .
\]
By \eqref{equiv} and \eqref{initial}, $\|e(0)\|_{1,h}\le C\eps_h$. Hence $H(0)\le C_T b_h^2$ and the lemma follows from Gronwall's inequality.
\end{proof}

\subsection{A maximum norm estimate by Moser iteration}

Let $V_i=\{i\}\cup\{j:j\sim i\}$ and set $\max_{V_i}|v|=\max_{j\in V_i}|v_j|$. We need a version of Moser iteration \cite{Moser} that allows both time-dependent masses and vanishing edge coefficients.
On a fixed edge $ij$ we write $\delta y$ for $y_i-y_j$.
\begin{lemma}\label{moser}
Let $I=[0,s]$ with $0<s\le1$. Let $v(t)$ be a differentiable vertex vector, $d_i(t)>0$ differentiable vertex masses and $a_{ij}(t)=a_{ji}(t)$ edge coefficients. With a reaction term $R_i$, a vertex source $f_i$ and an edge flux $J$, suppose
\[
 d_i\dot v_i+\sum_{j\sim i}a_{ij}(v_i-v_j)
       =R_i+f_i+(\operatorname{div}_h J)_i .
\]
Assume \eqref{family}, $d_i\asymp m_i$ and $|\dot d_i|\le m_i(C+g_i)$ for a nonnegative vertex function $g$. Suppose that $a_{ij}$ is the sum of nonnegative bounded coefficients on the two incident faces, with at least two coefficients on each face bounded below by a common positive constant. For some $b\ge0$ assume
\begin{align*}
 |R_i|&\le Cm_i\max_{V_i}|v|,\\
 |f_i|&\le b m_i,\\
 |J_{ij}|&\le b\ell_{ij}.
\end{align*}
There is a uniform $\eta>0$ such that if $\|g\|_{L^2_m(I)}\le\eta$, then
\[
 \sup_I\|v\|_\infty\le C(\|v(0)\|_\infty+\|v\|_{L^2_m(I)}+b).
\]
For $s=1$ the same estimate holds with the supremum taken over $[1/2,1]$ and with $\|v(0)\|_\infty$ omitted. The $L^2_m$ norm on the right is still taken over $[0,1]$.
\end{lemma}
\begin{proof}
Choose $c_0>0$ smaller than the common lower bound in the hypothesis. If $a_{ij}<c_0$, choose a face $ijk$ containing $ij$. Then $a_{ik},a_{kj}\ge c_0$. In the sum defining $\operatorname{div}_hJ$ use
\[
           J_{ij}(y_i-y_j)=J_{ij}(y_i-y_k)+J_{ij}(y_k-y_j).
\]
Adding these two terms to the coefficients of the corresponding differences leaves $\operatorname{div}_h J$ unchanged. Each edge occurs a bounded number of times and the three edge lengths of a face are comparable. Thus we may assume $|J_{ij}|\le Cb\ell_{ij}$ and $J_{ij}=0$ whenever $a_{ij}<c_0$. This choice can be made measurably in time by fixing an ordering of the faces.

For any time-dependent vertex function $Z$ apply the two-dimensional interpolation inequality to $I_h Z(t)$ at each time. Integrating and using \eqref{equiv} gives
\begin{equation}\label{lady}
 \|Z\|_{L^4_m(I)}^4\le C\sup_I\|Z\|_m^2\int_I\|Z\|_{1,h}^2\dd t .
\end{equation}
Take $b>0$, $p\ge2$, $Y=(b^2+v^2)^{1/2}$, $Z=Y^{p/2}$ and $\xi=vY^{p-2}$ componentwise. Test by $p\xi$. The time term is
$(\sum_i d_i Y_i^p)'-\sum_i\dot d_iY_i^p$. The coefficient of the second sum is independent of $p$. On an edge,
\begin{align*}
 p\,\delta v\,\delta\xi&\ge4(1-1/p)|\delta Z|^2,\\
 |\delta\xi|^2&\le(p-1)(Y_i^{p-2}+Y_j^{p-2})\delta v\,\delta\xi .
\end{align*}
Here primes on $\xi$ and $Z$ denote scalar derivatives with respect to a single entry of $v$. Indeed $\xi'=Y^{p-2}+(p-2)v^2Y^{p-4}$, which lies between $4(p-1)|Z'|^2/p^2$ and $(p-1)Y^{p-2}$. Integrate on the interval between the two entries and use Cauchy-Schwarz.

For each edge with $J_{ij}\ne0$, write $a=a_{ij}$. By Young's inequality,
\[
 p|J_{ij}\delta\xi|
 \le \tfrac p2 a\,\delta v\,\delta\xi
   +C p(p-1)\frac{|J_{ij}|^2}{a}
                    (Y_i^{p-2}+Y_j^{p-2}).
\]
Since $a\ge c_0$ on these edges, $b\le Y_i$ and $\sum_{j\sim i}\ell_{ij}^2\le Cm_i$, the sum of the last terms is at most $Cp^2\sum_i m_iY_i^p$. The same bound holds for the terms containing $R_i$ and $f_i$, by $pY_i^{p-1}Y_j\le(p-1)Y_i^p+Y_j^p$ and the comparability of $m_i,m_j$. Arguing on each face as in Lemma~\ref{uniform}, we obtain
\[
 \frac{d}{dt}\sum_i d_iY_i^p+c|Z|_{1,h}^2
 \le Cp^2\|Z\|_m^2+\sum_i m_i g_i Z_i^2 .
\]
The last term comes solely from differentiating the masses. In particular it has no growing factor of $p$.

Multiply by a nondecreasing time cutoff $0\le\chi\le1$ and integrate. Put
\[
 E=\sup_I\chi\|Z\|_m^2+\int_I\chi\|Z\|_{1,h}^2\dd t .
\]
The term with $g$ is at most $\eta\|\sqrt\chi Z\|_{L^4_m(I)}^2\le C\eta E$ by \eqref{lady}. Choosing $\eta$ sufficiently small, independently of $p$, we can absorb this term into the left-hand side. It follows that
\[
 E\le C\left(\chi(0)\sum_i m_iY_i(0)^p+
    (p^2+\|\chi'\|_\infty)\int_{\{\chi>0\}}\sum_i m_iY_i^p\dd t\right).
\]
For $\chi=1$, let $A_p=\max(\|Y(0)\|_\infty,\|Y\|_{L^p_m(I)})$. Since $\sum_i m_i$ is uniformly bounded, \eqref{lady} gives
\[
 \|Y\|_{L^{2p}_m(I)}^p=\|Z\|_{L^4_m(I)}^2\le CE\le Cp^2 A_p^p .
\]
Thus $A_{2p}\le(Cp^2)^{1/p}A_p$. For $p_k=2^{k+1}$ the logarithm of the product of these factors is bounded by $C\sum_{k\ge0}(1+k)2^{-k}$. For each fixed triangulation the limit of the space-time norms is the maximum by positivity of all $m_i$ and continuity in time. No lower bound for $\min_i m_i$ enters the product.

For the interior bound let $t_k=(1-2^{-k})/2$ and choose $\chi$ piecewise linear, zero up to $t_k$ and one from $t_{k+1}$ onwards. Since $\chi(0)=0$, the same estimate gives
\[
 \|Y\|_{L^{2p_k}_m(t_{k+1},1)}
      \le\big(C(p_k^2+2^{k+2})\big)^{1/p_k}
                        \|Y\|_{L^{p_k}_m(t_k,1)}.
\]
The product of these factors also converges. Letting $k\to\infty$ proves the estimate on $[1/2,1]$. If the data satisfy the hypotheses with $b=0$, apply the estimates with $b>0$ and let $b\downarrow0$.
\end{proof}

\begin{proof}[Proof of Theorem~\ref{FT}]
By \eqref{initial} and \eqref{equiv}, $\|e(0)\|_\infty\le\eps_h<1$ for small $h$. Consider the maximal interval starting at $0$ in $[0,T]$ on which the discrete solution exists and $\|e\|_\infty\le1$. Denote the averages of $L$ and $\mu_i$ on the segment $[U,z]$ by $\overline L$ and $\overline\mu_i$, respectively. For example,
\[
                     \overline L=\int_0^1 L_{U+\theta e}\dd\theta.
\]
By \eqref{linear} and \eqref{difference},
\[
 \mu_i(z)\dot e_i+(\overline L e)_i
   =2\kappa\overline\mu_i e_i-(\mu_i(z)-\mu_i(U))\dot U_i-\RR_i .
\]
For every pair of edges in the same face the sum of their two coefficients has a uniform positive lower bound by Lemma~\ref{uniform}. This remains true after integration in $\theta$. In particular at least two of the three averaged coefficients on each face have a uniform positive lower bound.

The first two terms on the right have absolute value at most $C_Tm_i\max_{V_i}|e|$. By Lemma~\ref{res} we may take $b=C_T\eta_h$ in Lemma~\ref{moser}. Moreover,
\[
 \frac{|\dot\mu_i(z)|}{m_i}\le C_T+C\max_{j\in V_i}|\dot e_j|.
\]
By bounded degree, comparability of adjacent $m_i$ and Lemma~\ref{energy},
\[
 \int_0^t\sum_i m_i\max_{j\in V_i}|\dot e_j|^2\dd s
        \le C\int_0^t\|\dot e\|_m^2\dd s\le C_T b_h^2.
\]
Thus the function $g_i=C\max_{j\in V_i}|\dot e_j|$ satisfies the smallness condition in Lemma~\ref{moser} for small $h$. For $0<t\le1$ apply Lemma~\ref{moser} on $[0,t]$. For $t>1$ apply its interior estimate on $[t-1,t]$. In either case $\|e(t)\|_\infty\le C_Tb_h<1$ for small $h$. For fixed $h$ the radii thus remain in a compact subset of the domain of the equation. The solution therefore extends to $T$. Applying \eqref{equiv} to $e,\dot e$ and \eqref{ip} to $\varphi,\varphi_t$ gives the estimate for $\E_h([0,T])$.
\end{proof}

\section{Convergence in positive genus}\label{positive}

We now estimate the decay of the CPRF as $t\to\infty$. We first compare the discrete and smooth eigenvalues in all three geometries, since we shall also need this comparison on the sphere. At a packing $q$ with $K(q)=0$ denote by $\lambda_{j,h}(q)$ the eigenvalues of
\[
                        L_q y=\lambda M_q y,
\]
in increasing order with multiplicity, starting with $\lambda_{0,h}(q)=0$. We use the same convention for the eigenvalues $\lambda_j(-\Delta_*)$ of the surface.

\subsection{Eigenvalues of the discrete Laplace operator}

\begin{lemma}\label{spectral}
Let the reference packings satisfy \eqref{family} and put $\eta_h=h+\delta_h$. For each fixed $j\ge0$ and sufficiently small $h$, we have $|\lambda_{j,h}(0)-\lambda_j(-\Delta_*)|\le C_j\eta_h$.
\end{lemma}
\begin{proof}
For smooth $\psi$ and arbitrary vertex vectors $v,y$ we have
\begin{align}
 |Q_0(P_h\psi,y)-M_0(P_h(-\Delta_*\psi),y)|
      &\le C_\psi \eta_h \|y\|_{1,h},\label{test}\\
 \left|M_0(v,y)-\int_M I_hv\, I_hy\dd A_*\right|
      &\le C\eta_h \|v\|_{1,h}\|y\|_{1,h}.\label{massquad}
\end{align}
The first follows by the cell argument of Lemma~\ref{res} at $z=0$, applied to the flux of $\psi$ and to the mass of $-\Delta_*\psi$. For the second subtract $v_iy_i$ on each face. The oscillation errors are bounded by
$Ch_f^2(\max_f|v|\osc_f y+\max_f|y|\osc_f v)$.
The constant product has relative error $O(h_f^2+\delta_h)$ by \eqref{freeze} and metric comparison. Sum using \eqref{sum}.

Suppose $L_0v=\lambda^h M_0v$, $M_0(v)=1$ and $\lambda^h$ is bounded. We claim that
\[
 \left|\int_M I_hv\,(-\Delta_*\psi-\lambda^h\psi)\dd A_*\right|
   \le C_\psi\eta_h .
\]
Indeed, the eigenvalue equation gives $Q_0(P_h\psi,v)=\lambda^h M_0(P_h\psi,v)$ and Lemma~\ref{uniform} bounds $\|v\|_{1,h}$. We now use \eqref{test} and \eqref{massquad}, followed by \eqref{ip} on each smooth factor.

Let $\psi_0,\ldots,\psi_j$ be orthonormal eigenfunctions corresponding to the first $j+1$ eigenvalues of $-\Delta_*$. By \eqref{ip}, \eqref{test} and \eqref{massquad}, for $\psi$ in their linear span we have
\[
 \frac{Q_0(P_h\psi)}{M_0(P_h\psi)}
 =\frac{\int_M|\nabla\psi|^2\dd A_*}{\int_M\psi^2\dd A_*}
    +O_j(\eta_h)
 \le\lambda_j(-\Delta_*)+C_j\eta_h
\]
whenever $\psi\ne0$. This proves the upper bound by the min-max principle.

To prove the reverse inequality in the limit, take a subsequence realizing the lower limit of $\lambda_{j,h}(0)$. Let $v_0,\ldots,v_j$ be corresponding first eigenvectors, orthonormal with respect to $M_0$. By the upper bound and \eqref{coerc}, the functions $I_hv_k$ are bounded in $H^1$. Passing to a further subsequence, we may assume that $I_hv_k\to w_k$ in $L^2$ and $\lambda_{k,h}(0)\to\lambda_k'$ for $0\le k\le j$. The functions $w_k$ are orthonormal by \eqref{massquad}. The preceding estimate gives
\[
        \int_M w_k(-\Delta_*\psi-\lambda_k'\psi)\dd A_*=0
\]
for every smooth $\psi$. Thus $\lambda_j(-\Delta_*)\le\lambda_j'$, as desired.

We have proved convergence for each fixed index. To obtain the rate, we estimate all discrete eigenvalues converging to the same smooth eigenvalue $\lambda$ together. Let $\psi$ belong to the eigenspace of $\lambda$ with $\|\psi\|_{L^2}=1$. Write $P_h\psi=\sum_k c_kv_k$ in an $M_0$-orthonormal basis of eigenvectors. By \eqref{ip} and \eqref{massquad}, $\sum_k|c_k|^2=1+O_\lambda(\eta_h)$. The functional
\[
             y\longmapsto Q_0(P_h\psi,y)-\lambda M_0(P_h\psi,y)
\]
has norm at most $C_\lambda\eta_h$ in the dual of the norm $(Q_0+M_0)^{1/2}$ by \eqref{test} and \eqref{coerc}. Computing this norm in the above basis, we obtain
\[
 \sum_k\frac{(\lambda_{k,h}(0)-\lambda)^2}{1+\lambda_{k,h}(0)}
                 |c_k|^2\le C_\lambda\eta_h^2 .
\]
If fewer than $\dim\ker(-\Delta_*-\lambda)$ eigenvalues satisfy $|\lambda_{k,h}(0)-\lambda|\le D\eta_h$, the corresponding $c_k$ impose fewer linear conditions than the dimension of the eigenspace. We can therefore choose a unit eigenfunction $\psi$ for which all these $c_k$ vanish. The left-hand side is then at least $c_\lambda D^2\eta_h^2$ for fixed $D$ and sufficiently small $h$. Taking $D$ large gives a contradiction. Convergence at the two neighboring distinct eigenvalues, already proved above, gives the assertion with multiplicity. For $\lambda=0$ the conclusion is immediate.
\end{proof}

\begin{lemma}\label{rate}
Suppose $K(q)=0$ and $\|q\|_\infty$ is uniformly bounded. Let $v=z-q$, $l=\|v\|_\infty$ and $J=v^TDK(q)v$. Assume that for some $\gamma\in[c_0,C_0]$, $c_0>0$,
\begin{align*}
 J&\ge c\|v\|_{1,h}^2,\\
 M_q(v)&\le(\gamma^{-1}+Cl)J .
\end{align*}
Then for $l$ sufficiently small we have
\begin{align*}
 2(W(z)-W(q))&=(1+O(l))J,\\
 \D(z)&\ge2(\gamma-C'l)(W(z)-W(q)).
\end{align*}
\end{lemma}
\begin{proof}
Integrating \eqref{lipD} along $q+sv$ with weights $2(1-s)$ and $1$ proves the first assertion and $K(z)\cdot v=(1+O(l))J$. For $v\ne0$, use \eqref{coeff} and Cauchy-Schwarz to get
\[
 \D(z)\ge\frac{(K(z)\cdot v)^2}{M_z(v)}
 \ge\frac{(1-Cl)J}{(1+Cl)(\gamma^{-1}+Cl)} .
\]
The result follows, with equality at $v=0$.
\end{proof}

\subsection{Flat tori}

\begin{proposition}\label{torus}
On any fixed flat reference packing, the CPRF \eqref{cp} from arbitrary positive initial radii exists for all time. As $t\to\infty$, $z(t)$ converges to $q_h=c_h\one$, where the conserved quantity $\mathcal A_h$ determines $c_h$ by
\[
 e^{2c_h}=\frac{\sum_i m_i e^{2z_i(0)}}{\sum_i m_i}.
\]
For the families of Theorem~\ref{A} with $\eps_h\to0$ we have
\[
       \|z(t)-q_h\|_{X_h}+\|\dot z\|_{L^2_m(t,\infty)}
                  \le Ce^{-\beta_h t},
\]
where $\beta_h=e^{-2c_h}\lambda_{1,h}(0)$.
\end{proposition}
\begin{proof}
By \eqref{linear}, $K(z)=\int_0^1 L_{sz}z\dd s$. At a maximum of $z$ we have $K_i\ge0$, and at a minimum we have $K_i\le0$. Hence
\[
       \min_j z_j(0)\le z_i(t)\le\max_j z_j(0).
\]
This proves long-time existence. By \eqref{area}, $\mathcal A_h(z(t))=\mathcal A_h(z(0))$. Among constant vectors only $q_h=c_h\one$ has this value of $\mathcal A_h$.

Let $v=z-q_h$ and $\bar z=\sum_i m_i z_i/\sum_i m_i$. Lemma~\ref{spectral} and \eqref{coerc} imply $\|z-\bar z\one\|_m\le C|z|_{1,h}$. For a single triangulation this follows from connectedness and positivity of the quadratic form modulo constants. Since $e^{2x}$ has derivative bounded above and below on the initial range,
\[
 |\bar z-c_h|\le C\left|e^{2\bar z}-e^{2c_h}\right|
              \le C\|z-\bar z\one\|_m .
\]
Since $K(c\one)=0$ for all $c$, we have $W(q_h)=W(0)=0$. Integrating \eqref{linear} along the segment joining $q_h$ to $z$ gives
\begin{align*}
 W(z)&\asymp |v|_{1,h}^2\asymp\|v\|_{1,h}^2,\\
 c\|v\|_{1,h}^2&\le K(z)\cdot v\le\sqrt{\D(z)M_z(v)}.
\end{align*}
Thus $W'=-\D\le-cW$. In particular $z(t)\to q_h$ on each fixed triangulation. For a regular family with $\eps_h\to0$, \eqref{initial}, \eqref{equiv} and \eqref{ip} bound $\|z(0)\|_{1,h}$ and hence $W(z(0))$ uniformly in $h$. Integrating \eqref{diss}, we get, for some $\alpha>0$ independent of $h$,
\[
      \|v(t)\|_{1,h}+\|\dot z\|_{L^2_m(t,\infty)}\le Ce^{-\alpha t}.
\]
The equation for $v$ is $M_z\dot v+\int_0^1L_{q_h+sv}v\dd s=0$. Since $|\dot\mu_i|/m_i\le C|\dot z_i|$, the preceding integral estimate gives the smallness required in Lemma~\ref{moser} on $[t-1,t]$ for all sufficiently large $t$, uniformly in $h$. Its interior estimate gives $l(t)=\|v(t)\|_\infty\le Ce^{-\alpha t}$ for large $t$.

We now determine the exponent. Since $DK(q_h)=L_0$ and $M_{q_h}=e^{2c_h}M_0$, the first positive eigenvalue at $q_h$ is $\beta_h$. By area preservation and \eqref{lipA}, $|M_{q_h}(v,\one)|\le C\|v\|_m^2$. Consequently,
\[
 M_{q_h}(v)\le\beta_h^{-1}Q_0(v)
       +\frac{M_{q_h}(v,\one)^2}{M_{q_h}(\one)}
 \le\beta_h^{-1}Q_0(v)+Cl^2 M_{q_h}(v).
\]
For large $t$, Lemma~\ref{rate} gives $W'\le(-2\beta_h+Cl)W$. Since $\int_0^\infty l(t)\dd t\le C$, we obtain $W(t)\le Ce^{-2\beta_h t}$. Applying \eqref{diss} and Lemma~\ref{moser} once more gives the desired estimate.
\end{proof}

\subsection{Hyperbolic surfaces}

\begin{proposition}\label{hyper}
On a fixed hyperbolic reference packing the CPRF \eqref{cp} with arbitrary positive initial radii exists for all time and converges to the reference packing. For the families of Theorem~\ref{A} with $\eps_h\to0$ we have
\[
                 \|z(t)\|_{X_h}+\|\dot z\|_{L^2_m(t,\infty)}\le Ce^{-2t}.
\]
\end{proposition}
\begin{proof}
The coordinate domain is a product of intervals with lower end $-\infty$ and upper ends $-\log\tanh(\rho_i/2)$. Write $l(t)=\|z(t)\|_\infty$. At $|z_i|=l$ the edge part of $\int_0^1 DK(sz)z\dd s$ has the sign of $z_i$ or is zero. Write $D^+l(t)=\limsup_{s\downarrow0}(l(t+s)-l(t))/s$ for the upper right Dini derivative. Then
\begin{equation}\label{dini}
 D^+l\le -2l\min_{|z_i|=l}\int_0^1\frac{\mu_i(sz)}{\mu_i(z)}\dd s .
\end{equation}
Thus $l$ is nonincreasing and every radius is bounded away from zero for a fixed triangulation. To bound $r_i$ from above, denote the current side lengths of a face $ijk$ by $a=\ell_{jk}(r)$, $b=\ell_{ik}(r)$ and $c=\ell_{ij}(r)$. The hyperbolic cosine law gives
\[
 \sin^2(\theta_i^f/2)=\frac{\cosh a-\cosh(b-c)}{2\sinh b\sinh c}
 \le \frac{\cosh(r_j+r_k)}
 {2\sinh r_i\cosh r_k\,\sinh r_i\cosh r_j}\le\frac1{\sinh^2 r_i}.
\]
Indeed $\cosh b\ge\cosh r_i\cosh r_k$ implies $\sinh b\ge\sinh r_i\cosh r_k$, and similarly for $c$. Thus $K_i>0$ whenever $\sinh r_i>1/\sin(\pi/\deg i)$. By the flow equation $r_i$ then decreases. The radii stay in a compact subset of $(0,\infty)^V$ and the solution exists for all time. Now the quotient in \eqref{dini} has a positive lower bound, which gives $l(t)\to0$.

For the families in Theorem~\ref{A}, $l(t)\le l(0)\le C$. By Lemma~\ref{uniform}, $\mu_i(sz)/\mu_i(z)\ge c>0$ for $0\le s\le1$. Hence \eqref{dini} gives $l(t)\le Ce^{-\alpha t}$ for some uniform $\alpha>0$. Using \eqref{coeff} in \eqref{dini} again, we obtain $D^+l\le(-2+Cl)l$. It follows that
\[
       l(t)\le l(0)\exp\left(-2t+C\int_0^t l(s)\dd s\right)\le Ce^{-2t}.
\]
By \eqref{linear}, $W(z)\asymp\|z\|_{1,h}^2$. Since $J=Q_0(z)+2M_0(z)$, we can take $\gamma=2$ in Lemma~\ref{rate}. Hence for large $t$,
\[
            W'(t)+(4-Cl(t))W(t)\le0.
\]
As in the flat case, $\eps_h\to0$ gives $W(z(0))\le C$. Since $\int_0^\infty l(t)\dd t\le C$, integration yields $W(z(t))\le Ce^{-4t}$. Now \eqref{diss} and $\mu_i\asymp m_i$ give the required bound for $\dot z$.
\end{proof}

\section{Round packings and stability on the sphere}\label{round}

Fix a regular family of reference packings on the unit sphere $(S^2,g_*)$. We call a packing \emph{round} if its disks and the geodesic triangulation joining their centers form a reference packing in the sense of Definition~\ref{refpacking} on $(S^2,g_*)$. At its discrete conformal factor $q$, \eqref{linear} reads
\[
                       DK(q)=L_q-2M_q.
\]
The constant vector is a negative direction for this form. Since $DA(q)y=2M_q(y,\one)$, the tangent space to $A=4\pi$ is the $M_q$-orthogonal complement of the constants. We shall show that at the round packings considered below the restriction of $DK(q)$ to this space has a three-dimensional kernel. Its elements arise from M\"obius transformations of the packing.

\subsection{M\"obius transformations of a circle packing}

Write $x=(x_0,x')\in\R\times\R^3$ and equip $\R^{3,1}$ with the Lorentz form $\langle x,y\rangle=-x_0y_0+x'\cdot y'$. We view the unit sphere as $\{p\in\R^3:|p|=1\}$ and its points as rays through the null vectors $(1,p)$. Let $o=(1,0,0,0)$. Identify the space of orientation-preserving M\"obius transformations modulo postcomposition by rotations with
$\HH^3=\{a:\langle a,a\rangle=-1,\ a_0>0\}$.
We use the hyperbolic distance $\dist_{\HH^3}$, abbreviated to $\dist$ when the space is clear. For $a\in\HH^3$, choose a Lorentz transformation $\Lambda$ preserving orientation and time orientation such that $\Lambda^{-1}o=a$. We choose $\Lambda$ smoothly in local coordinates on $\HH^3$. Let $F_a:S^2\to S^2$ be its boundary map and $\sigma_a$ the function satisfying $F_a^*g_*=e^{2\sigma_a}g_*$. Write $a=(a_0,a^\prime)$ and let $p_i(a),r_i(a)$ be the center and radius of the image disk $F_a(B_i)$. Denote the relative coordinate vector of these image radii by $q(a)=(q_i(a))_{i\in V}$. Thus
\[
q_i(a)=\log\frac{\tan(r_i(a)/2)}{\tan(\rho_i/2)}.
\]
A rotation after $F_a$ changes neither $q(a)$ nor $\sigma_a$. In general the center $p_i(a)$ of the image disk differs from $F_a(p_i)$.

\begin{proposition}\leavevmode\label{mob}
Uniformly for $a$ in any fixed compact ball about $o$ and for sufficiently small $h$, the image disks give a reference packing with the same weights, $K(q(a))=0$, and
\begin{align}
 \sigma_a(p)&=-\log(a_0-a'\cdot p),\label{sigma}\\
 |q_i(a)-\sigma_a(p_i)|+|p_i(a)-F_a(p_i)|&\le C\rho_i^2,\label{center}\\
 \|I_hq(a)-\sigma_a\|_\infty+h\|I_hq(a)-\sigma_a\|_{H^1}&\le Ch^2 .\label{centernorm}
\end{align}
The error bounds in \eqref{center} and \eqref{centernorm} remain valid after one or two differentiations with respect to $a$ in smooth local frames. The image of $Dq(a)$ is $\ker DK(q(a))$. The first five eigenvalues of $L_{q(a)}$ with mass $M_{q(a)}$ are
\[
                   0,\quad 2,\quad 2,\quad 2,\quad 6+O(h).
\]
\end{proposition}
\begin{proof}
The $i$-th disk consists of $p$ with $\langle(1,p),N_i\rangle\ge0$, where $N_i=(\cos\rho_i,p_i)/\sin\rho_i$. The image normal is $\Lambda N_i=(\cos r_i(a),p_i(a))/\sin r_i(a)$. To compute its components write
\[
              (T_i,X_i)=\Lambda(\cos\rho_i,p_i)\in\R\times\R^3 .
\]
Thus $p_i(a)=X_i/|X_i|$ and
\begin{align*}
 \cot r_i(a)&=-\langle a,N_i\rangle,\\
 e^{q_i(a)}&=\frac{1+\cos\rho_i}{T_i+|X_i|}.
\end{align*}
The latter equality follows from $\tan(r/2)=\sin r/(1+\cos r)$. On the light cone,
\[
       \Lambda(1,p)=(a_0-a'\cdot p)(1,F_a(p)).
\]
Taking the Lorentz norm of the differential in a tangent direction proves \eqref{sigma}, since $(1,F_a(p))$ is null and orthogonal to $(0,dF_a)$. The quantity $a_0-a'\cdot p$ has a positive lower bound on the given compact set. Replacing $\cos\rho_i$ by $1$ in the preceding formulae thus changes $p_i(a)$ and $q_i(a)$ by $O(\rho_i^2)$, also after one or two differentiations with respect to $a$. This proves \eqref{center}. Moreover,
\[
       |q(a)-P_h\sigma_a|_{1,h}^2\le C\sum_f h_f^4\le Ch^2.
\]
Together with \eqref{ip} this gives \eqref{centernorm}.

The image radii are uniformly comparable to the reference radii. Conformality preserves exterior intersection angles, including tangencies. Along the geodesic from $o$ to $a$ in the ball, all center triangles are small and nondegenerate by Lemma~\ref{uniform}. Thus their orientations are unchanged. At a vertex the cyclic sum of their angles is a continuous integer multiple of $2\pi$, initially $2\pi$. Gluing these oriented faces into the round sphere now defines a local homeomorphism, including at vertices. Compactness and simple connectivity make it a homeomorphism. This proves the realization assertion without using a rigidity theorem for weighted packings.

Consider the image configuration as a new reference and apply a second transformation with parameter $b(s)$, where $b(0)=o$ and $\dot b(0)=(0,\xi)$ for $\xi\in\R^3$. Denote the resulting radii by $r_i(s)$ in this calculation. The cotangent formula gives
\[
        \dot r_i(0)=\sin r_i(a)\,\xi\cdot p_i(a).
\]
Consequently the derivative of $\log\tan(r_i(s)/2)$ at $s=0$ is $\xi\cdot p_i(a)$. The new parameter in the original family is $\Lambda^{-1}b(s)$. Since $\Lambda$ is an isometry of $\HH^3$, the coordinate unit vectors $\xi$ induce an orthonormal frame at $a$. The three corresponding vectors $v_\xi=(\xi\cdot p_i(a))_{i\in V}$ are linearly independent for small $h$, as the centers are dense to within $O(h)$ of every point of $S^2$. Differentiating $K(q(a))=0$, we obtain
\[
                  L_{q(a)}v_\xi=2M_{q(a)}v_\xi.
\]
Both forms are computed using the image radii and the same weights. Hence Lemma~\ref{spectral} applies to the image packing, whose maximal edge length is $O(h)$ and whose adjacent radii have uniformly bounded ratios. Since the first five eigenvalues of $-\Delta_*$ are $0,2,2,2,6$, $\lambda_{4,h}(q(a))=6+O(h)>2$ for small $h$. Thus the three vectors above span the entire eigenspace for $2$, which is $\ker DK(q(a))$ by \eqref{linear}.
\end{proof}

\subsection{Stability of a round circle packing}

For $a$ in a fixed compact set let $\gamma(a)=\lambda_{4,h}(q(a))-2$. Proposition~\ref{mob} gives $\gamma(a)=4+O(h)$.

\begin{theorem}\label{local}
Fix a compact subset of $\HH^3$. There are constants $\eps_0,C>0$ such that the following holds for every $a_{\rm in}$ in this set and all sufficiently small $h$. Suppose that the initial radii satisfy
\[
 A(z(0))=4\pi,\qquad \eps=\|z(0)-q(a_{\rm in})\|_{X_h}\le\eps_0.
\]
Then the CPRF \eqref{cp} exists for all time and $z(t)$ converges to $q(a_h)$ for some $a_h\in\HH^3$ with $\dist_{\HH^3}(a_h,a_{\rm in})\le C\eps$. More precisely,
\[
 \|z(t)-q(a_h)\|_{X_h}+\|\dot z\|_{L^2_m(t,\infty)}\le C\eps e^{-\gamma(a_h)t}.
\]
\end{theorem}
\begin{proof}
Write $q_\alpha=\partial q/\partial a^\alpha$ in local coordinates near $a_{\rm in}$. By Proposition~\ref{mob} the three $q_\alpha$ span $\ker DK(q(a))$. We choose $a=a(t)$ so that $v=z-q(a)$ satisfies
\begin{equation}\label{orth}
M_{q(a)}(v,q_\alpha)=0\quad (1\le\alpha\le3).
\end{equation}
Denote the left-hand side by $\mathcal G_\alpha(z,a)$. In the orthonormal frame used in the proof of Proposition~\ref{mob}, \eqref{massquad} on the image triangulation gives
\[
     \big(M_{q(a)}(q_\alpha,q_\beta)\big)_{\alpha,\beta=1}^3
       =\int_{S^2}pp^T\dd A_*+O(h)=\frac{4\pi}{3}I+O(h).
\]
In particular the inverse is uniformly bounded. By \eqref{coeff} and Proposition~\ref{mob}, $|\partial_\alpha\mu_i(q)|\le Cm_i$, and the first two derivatives of $q$ are uniformly bounded in $X_h$. Writing $q=q(a)$, we have
\begin{align*}
 \partial_\beta\mathcal G_\alpha
   ={}&-M_q(q_\beta,q_\alpha)
       +M_q(v,\partial_\beta q_\alpha)
       +\sum_i(\partial_\beta\mu_i(q))v_i(q_\alpha)_i .
\end{align*}
The last two terms are $O(\|v\|_m)$ by Cauchy-Schwarz. The first term varies Lipschitz continuously with the parameter by the derivative estimates. Write $D_0$ for the matrix $D_a\mathcal G$ at $(q(a_{\rm in}),a_{\rm in})$. Its inverse is bounded independently of the mesh. On a fixed small coordinate ball the map
\[
                a\longmapsto a-D_0^{-1}\mathcal G(z,a)
\]
has derivative of norm at most $1/2$ if $\|z-q(a_{\rm in})\|_m$ is small enough. At the center its displacement is at most $C\|z-q(a_{\rm in})\|_m$, so by reducing this distance the map preserves the ball. The contraction mapping theorem gives a unique solution of \eqref{orth} in this ball. In particular $\dist(a(0),a_{\rm in})\le C\eps$. A finite cover gives the same constants for $a_{\rm in}$ in the prescribed compact set. Differentiating $\mathcal G(z(t),a(t))=0$ and using $|M_q(\dot z,q_\alpha)|\le C\|\dot z\|_m$ gives
\begin{equation}\label{motion}
|\dot a|\le C\|\dot z\|_m\le C\sqrt{\D(z)} .
\end{equation}

Put $q=q(a)$, $l=\|v\|_\infty$ and let $v_0=M_q(v,\one)\one/M_q(\one)$ be the $M_q$-orthogonal projection of $v$ onto constants. Both $z$ and $q$ have area $4\pi$. By \eqref{lipA}, $|M_q(v,\one)|\le C\|v\|_m^2$, so $M_q(v_0)\le Cl^2M_q(v)$. The eigenvalue $2$ contributes nothing by \eqref{orth}. Hence
\[
 J=Q_q(v)-2M_q(v)\ge\gamma(a)M_q(v)-(\gamma(a)+2)M_q(v_0).
\]
By Proposition~\ref{mob}, $\gamma(a)=4+O(h)$. For small $l$ we have $M_q(v)\le(\gamma(a)^{-1}+Cl^2)J$ and $Q_q(v)=J+2M_q(v)$, so \eqref{coerc} gives $\|v\|_{1,h}^2\le CJ$. Thus both hypotheses of Lemma~\ref{rate} hold. Since $K(q(a))=0$ and $q(o)=0$, integration along a geodesic from $o$ to $a$ gives $W(q(a))=0$. Hence $W(z)\asymp\|v\|_{1,h}^2$ and
\begin{equation}\label{trans}
-W'=\D\ge2(\gamma(a)-Cl)W .
\end{equation}

Let $[0,T)$ be the maximal interval on which $z$ stays in the neighborhood where \eqref{orth} is solvable, $a$ stays in a smaller coordinate ball, and $l<l_0$. Choose $l_0$ so small that $\gamma(a)-Cl\ge2$. By \eqref{trans}, $W(z(t))\le C\eps^2e^{-4t}$. Hence by \eqref{motion}, for $s<T$ and $s'=\min(s+1,T)$,
\[
 \int_s^{s'}|\dot a|\dd t
   \le C\left(\int_s^{s'}\D\dd t\right)^{1/2}
   \le C\sqrt{W(s)}\le C\eps e^{-2s}.
\]
Summing over consecutive intervals bounds the entire remaining length by $C\eps e^{-2s}$. In particular small initial error keeps $a$ strictly inside the parameter ball. To check the other condition for the implicit function theorem, \eqref{trans} and the bounded parameter derivatives give, up to the endpoint of the interval,
\[
 \|z(t)-q(a_{\rm in})\|_m
 \le C\sqrt{W(t)}+C\dist(a(t),a_{\rm in})\le C\eps .
\]
For sufficiently small $\eps$, the parameter stays in the chosen ball and \eqref{orth} remains solvable. To continue the solution we still need a maximum norm bound for $v$.

To avoid differentiating the moving reference $q(a(t))$, fix $b$ in the coordinate ball. Since $K(q(b))=0$, the difference $y=z-q(b)$ satisfies
\[
 \mu_i(z)\dot y_i+(\overline L y)_i=2\overline\mu_i y_i
\]
where the coefficients are averaged along $[q(b),z]$. For $t\le1$, take $b=a_{\rm in}$. The maximum principle gives $D^+\|y\|_\infty\le C\|y\|_\infty$ and hence $l(t)\le C\eps$ by \eqref{motion} and the preceding length estimate.

For $1\le t<T$, take $b=a(t-1)$ and keep $b$ fixed on $[t-1,t]$. For every $s$ in this interval,
\[
 \|y(s)\|_m\le C\sqrt{W(z(s))}+C\int_{t-1}^{s}|\dot a|\dd\tau
                         \le C\eps e^{-2t}.
\]
By \eqref{coeff}, $|\dot\mu_i|/m_i\le C\max_{V_i}|\dot z|$. By bounded degree and comparability of adjacent masses, the $L^2_m$ norm of this upper bound on $[t-1,t]$ is at most $C\sqrt{W(z(t-1))}$ by \eqref{diss}. This is uniformly small. Lemma~\ref{moser} and the estimate on $|\dot a|$ now give
\[
 l(t)\le\|y(t)\|_\infty+C\dist(a(t),a(t-1))\le C\eps e^{-2t}.
\]
Thus $l(t)<l_0/2$ for sufficiently small $\eps$. The radii stay in the domain of the equation, whence $T=\infty$. The length estimate implies that $a(t)$ converges to some $a_h$ with $\dist(a(t),a_h)\le C\eps e^{-2t}$.

Finally, by \eqref{coeff} and \eqref{coerc}, the Rayleigh quotients at $q(a)$ and $q(b)$ differ by a relative error at most $C\dist(a,b)$. Applying the min-max principle we get $|\gamma(a)-\gamma(b)|\le C\dist(a,b)$. Integration of \eqref{trans} gives
\[
 W(z(t))\le C\eps^2\exp\left(-2\gamma(a_h)t+
        C\int_0^t(l(s)+\dist(a(s),a_h))\dd s\right)
 \le C\eps^2e^{-2\gamma(a_h)t}.
\]
Repeating the length estimate and the application of Lemma~\ref{moser} with this exponent proves the assertion, since $\int_t^\infty\|\dot z\|_m^2\dd s\le CW(z(t))$.
\end{proof}

\section{Global convergence on the sphere}\label{entry}

Theorem~\ref{local} requires the discrete solution to be close to a round packing at just one time. We first prove that the smooth spherical flow exists for all time and reaches such a neighborhood, modulo a M\"obius transformation, at some finite time $T$. We then use Theorem~\ref{FT} on $[0,T]$ to apply Theorem~\ref{local}. Both $T$ and the transformation are independent of $h$.

\subsection{A continuation criterion}

The following criterion applies in all three geometries. For a smooth function $w$, the norm $\|w\|_{C^j}$ controls its covariant derivatives of orders zero through $j$ with respect to $g_*$. We use $\varphi_{tt}$ for the second time derivative. A stationary solution $\sigma$ means a time-independent solution of \eqref{smooth}, or equivalently a function such that $e^{2\sigma}g_*$ has curvature $\kappa$.

\begin{lemma}\label{extend}
For $\varphi_0\in C^\infty(M)$, equation \eqref{smooth} has a unique smooth solution on a maximal interval $[0,T_*)$, where $T_*$ is the maximal existence time. A bound for $\|\varphi\|_\infty$ up to a finite endpoint implies continuation. If $\varphi$ is uniformly bounded and $\sigma$ is a smooth stationary solution, then for $2\le t<T_*$ and every integer $j\ge0$,
\begin{equation}\label{upgrade}
 \|\varphi(t)-\sigma\|_{C^j}+\|\varphi_t(t)\|_{C^j}+\|\varphi_{tt}(t)\|_{C^j}
     \le C_j\sup_{[t-1,t]}\|\varphi-\sigma\|_\infty .
\end{equation}
\end{lemma}
\begin{proof}
Local existence and uniqueness follow from standard quasilinear parabolic theory \cite{Lieberman}. For $v=e^{2\varphi}$ the equation is
\[
 v_t=\operatorname{div}_*(v^{-1}\nabla_*v)+2\kappa(v-1).
\]
Bounds for $\varphi$ bound $v$ above and away from zero. Interior H\"older estimates for divergence form equations give a H\"older bound for $v$. Now apply interior Schauder estimates to $\varphi_t=e^{-2\varphi}\Delta_*\varphi+\kappa(1-e^{-2\varphi})$ and differentiate on smaller intervals. This bounds all derivatives away from time zero. At a finite endpoint, time derivative bounds give limiting data in each $C^j$, so local existence continues the solution. For the last assertion put $w=\varphi-\sigma$ and $\hat g=e^{2\sigma}g_*$. Then
\[
 w_t=e^{-2w}\Delta_{\hat g}w+\kappa w\int_0^1 2e^{-2sw}\dd s.
\]
All coefficients have uniformly bounded derivatives on the indicated unit intervals. Linear interior estimates give \eqref{upgrade}.
\end{proof}

\subsection{Compactness modulo M\"obius transformations}

For a M\"obius transformation $F$ write $F^*g_*=e^{2\sigma_F}g_*$. Since $F_*G=(F^{-1})^*G$, the conformal factor of $F_*(e^{2\varphi}g_*)$ relative to $g_*$ is $(\varphi-\sigma_F)\circ F^{-1}$.
\begin{lemma}\label{one}
Let $\varphi_0\in C^\infty(S^2)$ satisfy $\area(e^{2\varphi_0}g_*)=4\pi$. Then the solution of \eqref{smooth} exists for all $t\ge0$. For each $\eta>0$ there are a finite time $T$ and a M\"obius transformation $F$ such that
\begin{equation}\label{almost}
\|(\varphi(T)-\sigma_F)\circ F^{-1}\|_X<\eta.
\end{equation}
If $\varphi_0$ is invariant under a rotation group with no common nonzero fixed vector in $\R^3$, one can take $F$ to be the identity.
\end{lemma}
\begin{proof}
All spatial integrals in this proof are over $S^2$, unless a domain is indicated. For a function $v$ write $\bar v=(4\pi)^{-1}\int v\dd A_*$ for its round mean and $\|v\|_p$ for its $L^p(dA_*)$ norm. By Onofri's inequality \cite{Onofri},
\[
 \log\left((4\pi)^{-1}\int e^{2(\varphi-\bar \varphi)}\dd A_*\right)
       \le(4\pi)^{-1}\int|\nabla_*\varphi|^2\dd A_*.
\]
Since $\int e^{2\varphi}\dd A_*=4\pi$, it follows that
\[
 \mathcal F(\varphi)=\tfrac12\int|\nabla_*\varphi|^2\dd A_*+\int \varphi\dd A_*\ge0.
\]
Put
\[
                E(\varphi)=\int (K_G-1)^2e^{2\varphi}\dd A_* .
\]
Since $1-\Delta_*\varphi=K_Ge^{2\varphi}$, $\varphi_t=1-K_G$ and $\int \varphi_t e^{2\varphi}\dd A_*=0$, integration by parts gives
\begin{equation}\label{smoothenergy}
              \frac{d}{dt}\mathcal F(\varphi(t))=-E(\varphi(t)).
\end{equation}
Both functionals are invariant under M\"obius pullback. For $\mathcal F$ expand at $\varphi\circ F+\sigma_F$, use conformal invariance of the Dirichlet integral, $-\Delta_*\sigma_F=e^{2\sigma_F}-1$ in the cross term and $\mathcal F(\sigma_F)=0$ by equality in Onofri's inequality.

We first prove long-time existence. Suppose that the maximal existence time $T_*$ is finite. By the maximum principle, $\varphi\le\max\varphi_0+T_*$. Differentiating the curvature gives
\[
                 (K_G)_t=\Delta_G K_G+2K_G(K_G-1).
\]
Thus $K_G\ge\min(0,\min K_{G(0)})$. For $B=\{p:\varphi(t,p)\ge-1\}$ the area identity implies
\[
           4\pi\le |B|e^{2(\max\varphi_0+T_*)}+4\pi e^{-2}.
\]
In particular $|B|\ge c_{T_*}>0$ in the round metric. Averaging over $B$ and applying the Poincar\'e inequality, we obtain
\[
 -\bar\varphi\le1+|B|^{-1/2}\|\varphi-\bar\varphi\|_2
                     \le1+C_{T_*}\|\nabla_*\varphi\|_2.
\]
Since $\bar\varphi\le0$ and $\frac12\|\nabla_*\varphi\|_2^2+4\pi\bar\varphi\le\mathcal F(\varphi_0)$, both $\bar\varphi$ and $\|\nabla_*\varphi\|_2$ are bounded.

Let $G_*(p,x)$ be the Green function of $-\Delta_*$ with zero mean, shifted by the same constant for all $p$ so that $G_*\ge0$. This is possible since its logarithmic singularity is positive. As $K_Ge^{2\varphi}-1\ge-C_{T_*}$, we get
\[
 \varphi(p)-\bar\varphi
   =\int G_*(p,x)(K_Ge^{2\varphi}-1)(x)\dd A_*(x)
   \ge -C_{T_*}\int G_*(p,x)\dd A_*(x).
\]
The last integral is independent of $p$. Thus $\|\varphi\|_\infty$ is bounded up to $T_*$, so Lemma~\ref{extend} extends the solution past $T_*$, a contradiction.

We next prove \eqref{almost}. Since $\mathcal F\ge0$, \eqref{smoothenergy} gives $\int_0^\infty E(\varphi(t))\dd t<\infty$. Choose $t_n\to\infty$ with $E(\varphi(t_n))\to0$. Regard $p\in S^2$ as its position vector in $\R^3$. By Hersch's lemma \cite{Hersch} there are M\"obius transformations $F_n$ such that $w_n=(\varphi(t_n)-\sigma_{F_n})\circ F_n^{-1}$ satisfies
\[
           \int_{S^2}p\,e^{2w_n(p)}\dd A_*=0 .
\]
In the symmetric case uniqueness preserves the symmetry of the solution. The first moment of $e^{2\varphi(t_n)}dA_*$ is then fixed by every rotation in the group and hence vanishes. We may then take $F_n$ to be the identity. The improved Onofri inequality under this moment constraint \cite{Chang} gives
\[
-2\bar w_n\le\frac{3}{16\pi}\int|\nabla_*w_n|^2\dd A_*+C.
\]
It follows from invariance and \eqref{smoothenergy} that
\[
 \tfrac18\|\nabla_*w_n\|_2^2-C\le\mathcal F(w_n)
                   =\mathcal F(\varphi(t_n))\le\mathcal F(\varphi_0).
\]
Hence $\bar w_n$ is bounded below, and $\bar w_n\le0$ by Jensen's inequality. Thus $\|w_n\|_{H^1}\le C$. For $1\le p<\infty$, applying Onofri's inequality to $p w_n/2$ gives
\[
 \int e^{p w_n}\dd A_*
 \le 4\pi\exp\left(p\bar w_n+\frac{p^2}{16\pi}
                         \|\nabla_*w_n\|_2^2\right)\le C_p .
\]

Write $K_n=K_{e^{2w_n}g_*}$. We have
\[
-\Delta_*w_n=(K_n-1)e^{2w_n}+e^{2w_n}-1.
\]
The second term is bounded in $L^{3/2}$. By H\"older's inequality,
\[
 \|(K_n-1)e^{2w_n}\|_{3/2}
 \le\|(K_n-1)e^{w_n}\|_2\|e^{w_n}\|_6
 \le C\sqrt{E(w_n)}\longrightarrow0.
\]
The elliptic estimate gives $\|w_n\|_{W^{2,3/2}}\le C$. By compact embedding, a subsequence converges to $w$ in $X$. The moment identity passes to the limit, and the weak equation gives $-\Delta_*w=e^{2w}-1$. By elliptic regularity, $w$ is smooth.

Thus $e^{2w}g_*$ has curvature one and admits an orientation-preserving isometry to the unit round sphere. This isometry is conformal, so by \eqref{sigma} we have $e^{2w}=(a_0-a'\cdot p)^{-2}$ for some $a\in\HH^3$. Pairing $p$ with $-p$ in the limiting moment identity gives
\[
 0=\int_{S^2}(a'\cdot p)e^{2w}\dd A_*
    =2a_0\int_{S^2}\frac{(a'\cdot p)^2}{(a_0^2-(a'\cdot p)^2)^2}\dd A_* .
\]
Thus $a'=0$ and $w=0$. Taking $T=t_n$ and $F=F_n$ for one sufficiently large $n$ proves \eqref{almost}.
\end{proof}

\subsection{Convergence of the spherical flow}

\begin{theorem}\label{sphere}
Under the hypotheses of Theorem~\ref{B}, assume in addition that $\eps_h\to0$. For all sufficiently small $h$ the CPRF \eqref{cp} exists for all time. There are parameters $a_h$ in a fixed compact subset of $\HH^3$ such that, in the original marking,
\[
\|z(t)-q(a_h)\|_{X_h}+\|\dot z\|_{L^2_m(t,\infty)}\le Ce^{-\beta_h t},
\]
where $\beta_h=\lambda_{4,h}(q(a_h))-2=4+O(h)$.
\end{theorem}
\begin{proof}
First choose $\eps_0$ in Theorem~\ref{local} at the identity for mesh families of ratio bound $2R$. Let $C_R$ be the norm comparison constant from \eqref{equiv} for such families on the round sphere. Choose $\eta<\eps_0/(2C_R)$, then choose $T,F$ by Lemma~\ref{one}. This order avoids assuming a bound for $F$ in advance.

By Proposition~\ref{mob}, the disks $F(B_i)$ give a new reference packing for small $h$. Denote their centers and radii by $p'_i$ and $\rho'_i$. The center $p'_i$ of the image disk need not be $F(p_i)$. We put a prime on the sampling operator $P'_h$, the reference masses $m'_i$ and the norm $X'_h$ when these are computed on the image triangles. The new mesh size is $O_F(h)$ and its neighboring radius ratios are at most $2R$ for small $h$, by \eqref{center} and smoothness of $\sigma_F$. Write $q(F)=q(a)$ for the parameter $a$ representing $F$ modulo rotations as in Section~\ref{round}. The same evolving radii $r_i(t)$ have new relative coordinates
\[
 \log\frac{\tan(r_i(t)/2)}{\tan(\rho'_i/2)}
 =z_i(t)-q_i(F).
\]
Only the reference coordinates have changed. The current radii and weights determine $K_i$, $A$ and $\mu_i$ by \eqref{curv} and \eqref{muf}, so the CPRF and the area constraint are unchanged. With $w=(\varphi(T)-\sigma_F)\circ F^{-1}$ we obtain
\[
       |\varphi(T,p_i)-q_i(F)-w(p'_i)|\le C_{F,T}\rho_i^2
\]
from \eqref{center}. In vector notation this bounds the entries of $P_h\varphi(T)-q(F)-P'_hw$. Their maximum is $O_{F,T}(h^2)$. On a face $f$ each edge difference is $O_{F,T}(h_f^2)$, so summing the squares gives $O_{F,T}(h^2)$ by Lemma~\ref{shape}. Thus the error in $X'_h$ is $O_{F,T}(h)$. Old and new masses are comparable for fixed $F$, and the graph seminorm is unchanged. Hence Theorem~\ref{FT}, \eqref{ip} and \eqref{equiv} give
\[
 \limsup_{h\to0}\|z(T)-q(F)\|_{X'_h}\le C_R\|w\|_X<\eps_0/2.
\]
We may now apply Theorem~\ref{local} at time $T$ in the new coordinates. Composing the resulting transformations with the fixed map $F$ keeps the parameters $a_h$ in a compact set. The eigenvalues at the limiting packing are unchanged by the choice of reference radii. Proposition~\ref{mob} gives the assertion on $\beta_h$. On $[0,T]$ Theorem~\ref{FT} bounds $z$ in $X_h$ and $\dot z$ in $L^2_m(0,T)$ uniformly in $h$. Combining these bounds with the estimate from $T$ onwards proves the assertion for all $t\ge0$.
\end{proof}

\section{Uniform convergence for all time}\label{passage}

We first use the discrete decay estimates to prove convergence of the smooth flow. We then estimate the approximation error uniformly for $t\ge0$. Until Section~\ref{rough} we assume $\eps_h\to0$, with both area normalizations in genus zero.

\subsection{Passage to the smooth limit}

\begin{lemma}\label{limits}
Let $x_h(t)\to x(t)$ in a Banach space for each fixed $t\ge0$. Suppose there are $y_h$ independent of $t$ such that $\|x_h(t)-y_h\|\le Ce^{-\beta_h t}$ with $\beta_h\to\beta>0$. Then $y_h\to y$ for some $y$ and
\[
\|x(t)-y\|\le Ce^{-\beta t}.
\]
Moreover $x_{h_n}(t_n)\to y$ whenever $h_n\to0$ and $t_n\to\infty$.
\end{lemma}
\begin{proof}
For $s\ge t$ we have
\[
 \|x(s)-x(t)\|=\lim_{h\to0}\|x_h(s)-x_h(t)\|
       \le C(e^{-\beta s}+e^{-\beta t}).
\]
Thus $x(t)$ is Cauchy as $t\to\infty$. Letting $s\to\infty$ gives the asserted estimate for its limit $y$. For fixed $t$, $\limsup_{h\to0}\|y_h-y\|\le2Ce^{-\beta t}$, proving $y_h\to y$. The last assertion follows from $\beta_{h_n}\ge\beta/2$ for large $n$.
\end{proof}

\begin{theorem}\label{pass}
Let $(M,g_*)$ and $\varphi_0$ be as in Theorem~\ref{A} or~\ref{B}. Suppose there is a regular family of reference packings with initial radii satisfying $\eps_h\to0$ and, on the sphere, $A(z(0))=4\pi$ for each $h$. Then the solution $\varphi$ of \eqref{smooth} exists for all time and converges to a smooth stationary solution $\varphi_\infty$.

Let $q_h=\lim_{t\to\infty}z(t)$. On a torus define $c_*$ by $e^{2c_*}=\area(e^{2\varphi_0}g_*)/\area(g_*)$ and let $c_h$ be as in Proposition~\ref{torus}. On the sphere the parameters $a_h$ in Theorem~\ref{sphere} converge to a point $a_\infty\in\HH^3$. The limits and the smooth decay exponent $\beta$ are given by
\[
\begin{array}{c|c|c|c}
 &q_h&\varphi_\infty&\beta\\ \hline
 g\ge2 &0&0&2\\
 g=1 &c_h\one&c_*& e^{-2c_*}\lambda_1(-\Delta_*)\\
 g=0 &q(a_h)&\sigma_{a_\infty}&4
\end{array}
\]
For every $j\ge0$, $\|\varphi(t)-\varphi_\infty\|_{C^j}\le C_je^{-\beta t}$. Furthermore $I_h q_h\to \varphi_\infty$ in $X$, and $I_hz(t)$ converges to $\varphi_\infty$ in $X$ whenever $h\to0$ and $t\to\infty$.
\end{theorem}
\begin{proof}
In positive genus let $[0,T_*)$ be the maximal interval of existence of $\varphi$. Propositions~\ref{torus} and~\ref{hyper}, together with \eqref{equiv}, give \eqref{tailintro} for the discrete flow without assuming that $T_*=\infty$. At $t=0$, \eqref{initial} and \eqref{ip} bound $\|I_hz(0)\|_X$, so \eqref{tailintro} gives $\|I_hq_h\|_X\le C$. Applying it again at time $t$ yields
\[
                 \sup_{t\ge0}\|I_hz(t)\|_X\le C.
\]
For each fixed $t<T_*$ we may now let $h\to0$ by Theorem~\ref{FT}. We get $\|\varphi(t)\|_X\le C$ with the same constant for every $t<T_*$. Hence $T_*=\infty$ by Lemma~\ref{extend}.

On the sphere Lemma~\ref{one} already gives long-time existence for the smooth flow. Theorem~\ref{sphere} then gives \eqref{tailintro}. Thus in all three cases we have approximation on every fixed interval and a discrete decay estimate uniform in $h$.

On the torus, integrating $e^{2\varphi_0}$ face by face and using \eqref{initial}, we obtain
\[
 e^{2c_h}=\frac{\sum_i m_i e^{2z_i(0)}}{\sum_i m_i}
          =\frac{\int_M e^{2\varphi_0}\dd A_*}{\area(g_*)}+O(b_h).
\]
Hence $c_h=c_*+O(b_h)$ and Lemma~\ref{spectral} gives the assertion on the exponent. The other two exponents follow from Proposition~\ref{hyper} and Theorem~\ref{sphere}.

Apply Lemma~\ref{limits} in $X$ with $x_h=I_hz$ and $y_h=I_hq_h$. Its hypothesis at each fixed time follows from Theorem~\ref{FT}. This proves convergence in $X$ with rate $\beta$ for the smooth flow and gives both assertions about the discrete limits. In positive genus the limits are explicit. On the sphere take a convergent subsequence of $a_h$ in the compact set of Theorem~\ref{sphere}. By \eqref{centernorm}, its limit $a$ satisfies $\varphi_\infty=\sigma_a$. Formula \eqref{sigma} determines $a$ uniquely, giving convergence of the full sequence to $a_\infty=a$. All three limits are smooth stationary solutions, so \eqref{upgrade} proves the $C^j$ estimates.
\end{proof}

\subsection{Estimates near the limiting metric}

The preceding argument already gives $\E_h([0,\infty))\to0$. Indeed, splitting at a fixed $T\ge2$ and using \eqref{upgrade} and \eqref{tailintro} on the second interval gives
\[
 \E_h([0,\infty))\le C_T b_h+\|I_h q_h-\varphi_\infty\|_X+Ce^{-\beta T/2}
\]
for small $h$. First let $h\to0$, then $T\to\infty$. This argument gives no rate in $h$, since it controls neither the growth of $C_T$ nor the error in the limiting factors. We now control the error on an interval whose length grows like $\log(1/b_h)$.

On the sphere choose once and for all $F$ with $\sigma_F=\varphi_\infty$ and use the disks $F(B_i)$ as reference, as in the proof of Theorem~\ref{sphere}. Set $w=(\varphi-\sigma_F)\circ F^{-1}$. This solves \eqref{smooth} in the new round coordinates, and the discrete coordinates become $z-q(F)$. Let $p'_i$ denote the center of the image disk as in the proof of Theorem~\ref{sphere}. The change of sampling point satisfies
\begin{align*}
 |\varphi(t,p_i)-q_i(F)-w(t,p'_i)|&\le C_F\rho_i^2(1+\|w\|_{C^1}),\\
 |\varphi_t(t,p_i)-w_t(t,p'_i)|&\le C_F\rho_i^2\|w_t\|_{C^1}.
\end{align*}
The term $\sigma_F(p_i)-q_i(F)$ in the first difference is independent of $t$ and drops out upon differentiation. For any vector $y$ with $|y_i|\le C\rho_i^2$ we have $\|y\|_\infty+\|y\|_m\le Ch^2$ and
\[
                |y|_{1,h}^2\le C\sum_f h_f^4\le Ch^2 .
\]
For the time derivative the estimates contain the factor $\|w_t\|_{C^1}$ in the norms, which is square integrable by \eqref{upgrade}. By Lemma~\ref{shape}, \eqref{upgrade} and Theorem~\ref{pass}, the resulting errors are $O(h)$ in $X_h$ uniformly and $O(h^2)$ for the velocity in $L^2_m(0,\infty)$. The discrete norms before and after the transformation are equivalent for this fixed $F$. Thus it suffices to estimate the sampled errors in the new coordinates. We again denote the solutions by $\varphi,z$ and use $h$ as a mesh bound up to a fixed factor.

In these coordinates the smooth limit is a constant $q$, equal to $0$ in curved geometry and to $c_*$ on the torus. In vertex expressions $q$ stands for the constant vector $q\one$. For $0<\nu\le\beta$ put $d(t)=e^{-\nu t}$. By Theorem~\ref{pass} and \eqref{upgrade},
\begin{equation}\label{decayu}
 \|\varphi-q\|_{C^2}+\|\varphi_t\|_{C^2}+\|\varphi_{tt}\|_{C^2}\le Cd(t).
\end{equation}

\begin{lemma}\label{smallres}
With $U=P_h\varphi$, the coefficients in Lemma~\ref{res} can be chosen with
\begin{align*}
 |J_{ij}|+|\dot J_{ij}|&\le C\ell_{ij}^2 d(t),\\
 |f_i|+|\dot f_i|&\le C\eta_h m_i d(t).
\end{align*}
In genus zero, $|A(U)-4\pi|\le Chd(t)$.
\end{lemma}
\begin{proof}
In the flux estimate subtract $q$ before estimating gradients and differences. Both Laplacians annihilate constants. The mass terms contain $\varphi_t$, or in curved geometry $\varphi$ with $q=0$. Thus \eqref{decayu} supplies the factor $d$ at every step, including time differentiation. On the sphere, compare $2\int_0^1M_{sU}(U,\one)\dd s$ with $\int(e^{2\varphi}-1)\dd A_*=0$ by the mass calculation of Lemma~\ref{res}. The first expression equals $A(U)-4\pi$ and the error is $O(h)\|\varphi\|_{C^1}$.
\end{proof}

\subsection{The error in the kernel of the curvature derivative}

\begin{lemma}\label{logtime}
Let $U=P_h\varphi$ and $e=z-U$ in the coordinates just chosen. Write $b=b_h$ and choose the time $S=\nu^{-1}\log(1/b)$ so that $d(S)=b$. For a sufficiently large fixed $T$ and all sufficiently small $h$ we have $T<S$ and
\[
        \sup_{T\le t\le S}\|e(t)\|_{X_h}+\|\dot e\|_{L^2_m(T,S)}\le C b.
\]
\end{lemma}
\begin{proof}
By Theorem~\ref{FT}, $\|e(T)\|_{X_h}\le C_T b$. Set $k(t)=d(t)+\sqrt b$. On the maximal subinterval of $[T,S]$ containing $T$ on which $\|e\|_\infty\le\sqrt b$, both $z$ and $U$ differ from $q$ by at most $Ck(t)$ in the maximum norm. Observe that
\[
 \int_T^S k(t)\dd t\le\nu^{-1}\big(d(T)+\sqrt b\log(1/b)\big).
\]

On the sphere $\mathcal A_h(z)=4\pi$ and Lemma~\ref{smallres} applies. On the torus $\mathcal A_h(z)$ differs from the smooth area by $O(b)$ by the initial quadrature and area preservation. The quadrature error for $\mathcal A_h(U)$ is uniformly $O(\eta_h )$ by \eqref{decayu}. Consequently, in both cases,
\[
 |2M_q(e,\one)|\le|\mathcal A_h(z)-\mathcal A_h(U)|
               +C(\|z-q\|_m+\|U-q\|_m)\|e\|_m
\]
by \eqref{lipA}. This gives
\begin{equation}\label{meanerror}
                 |M_q(e,\one)|\le Ck(t)\|e\|_m+Cb .
\end{equation}

Let $\Pi$ be the $M_q$-orthogonal projection onto $\ker DK(q)$ on the sphere, and put $\Pi=0$ in positive genus. The area estimate \eqref{meanerror} already controls the constant component on the torus and the sphere. On the sphere it leaves the three directions generated by M\"obius transformations uncontrolled. To measure these components, add their squared $M_q$ norm to the relative energy. With $B$ as in \eqref{relativeB}, set
\[
                  H=B+\RR\cdot e+M_q(\Pi e).
\]
We claim that for some fixed $A_0>0$,
\begin{equation}\label{compareH}
             H+A_0b^2\asymp\|e\|_{1,h}^2+b^2 .
\end{equation}
By \eqref{lipD} we have
\[
 \left|2B-Q_q(e)+2\kappa M_q(e)\right|\le Ck\|e\|_{1,h}^2.
\]
For $\kappa=-1$ the quadratic form $Q_q+2M_q$ is coercive. For $\kappa=0$, Lemma~\ref{spectral} gives coercivity on the orthogonal complement of the constants. On the sphere $Q_q(\Pi e)=2M_q(\Pi e)$, while the next eigenvalue tends to $6$ by Proposition~\ref{mob}. Expanding in an $M_q$-orthonormal basis, we obtain for $\kappa=0,1$
\[
 Q_q(e)-2\kappa M_q(e)+2M_q(\Pi e)
        \ge c\|e\|_{1,h}^2-C|M_q(e,\one)|^2 .
\]
The last term is bounded in absolute value by $Ck^2\|e\|_m^2+Cb^2$ by \eqref{meanerror}. Choosing $T$ large and then $h$ small, we can absorb the terms involving $k$. Finally $|\RR\cdot e|\le Cbd\|e\|_{1,h}$ by Lemma~\ref{smallres}. Young's inequality gives \eqref{compareH}.

Since $\Pi$ is independent of time and $DK(q)\Pi e=0$, taking the scalar product of \eqref{difference} with $\Pi e$ gives
\begin{align*}
\frac12\frac{d}{dt}M_q(\Pi e)={}&(M_q-M_z)(\dot e,\Pi e)\\
        &
       -[K(z)-K(U)-DK(q)e]\cdot\Pi e\\
       &-(M_z-M_U)(\dot U,\Pi e)-\RR\cdot\Pi e .
\end{align*}
The first term is bounded by $Ck\|\dot e\|_m\|e\|_m$. Since $Q_q(\Pi e)=2M_q(\Pi e)$ on the sphere, \eqref{coerc} gives $\|\Pi e\|_{1,h}\le C\|e\|_m$. For the second term, integrate $DK-DK(q)$ on $[U,z]$ and use \eqref{lipD} to obtain $Ck\|e\|_{1,h}^2$. The last two terms are bounded by $Cd\|e\|_m^2+Cbd\|e\|_m$. By \eqref{coeff}, \eqref{nonlinearerror} and Lemma~\ref{smallres}, the terms in \eqref{relative} satisfy
\begin{align*}
 |(M_z-M_U)(\dot U,\dot e)|&\le Cd\|e\|_m\|\dot e\|_m,\\
 |N\cdot\dot U|&\le Cd\|e\|_{1,h}^2,\\
 |\dot\RR\cdot e|&\le Cbd\|e\|_{1,h}.
\end{align*}
Young's inequality and \eqref{compareH} therefore give
\[
 H'+c\|\dot e\|_m^2\le Ck(H+A_0b^2)+Cb^2d.
\]
At $T$, \eqref{compareH} gives $H(T)+A_0b^2\le C_Tb^2$. Both $k$ and $d$ have integrals on $[T,S]$ bounded independently of $h$. By Gronwall's inequality, for each $t$ in the interval under consideration,
\[
 \sup_{T\le s\le t}\|e(s)\|_{1,h}+\|\dot e\|_{L^2_m(T,t)}\le Cb.
\]
By \eqref{coeff} the part of $|\dot\mu_i|/m_i$ involving $\dot e$ is bounded by $C\max_{V_i}|\dot e|$. As in the proof of Theorem~\ref{FT}, its $L^2_m$ norm is at most $Cb$. Applying Lemma~\ref{moser} first on intervals starting at $T$ of length at most one, and then on $[t-1,t]$, we get $\|e(t)\|_\infty\le Cb<\sqrt b$. By continuity the interval extends to $S$.
\end{proof}

\begin{proof}[Proof of Theorems~\ref{A} and \ref{B} for $\eps_h\to0$]
Theorem~\ref{FT} controls the error on $[0,T]$ and Lemma~\ref{logtime} on $[T,S]$. Since $d(S)=b$, both $U(S)$ and $z(S)$ are within $Cb$ of $q$ in $X_h$. On the sphere $q=0=q(o)$. Apply Theorem~\ref{local} at time $S$ with $a_{\rm in}=o$. The limiting parameter is within $Cb$ of the identity, giving
\[
        \sup_{t\ge S}\|z(t)-q\|_{X_h}+\|\dot z\|_{L^2_m(S,\infty)}\le Cb .
\]
On the torus the maximum principle bounds $\|z-q\|_\infty$ by its value at $S$, while $W(z(S))\le Cb^2$ controls the squared edge seminorm and all remaining dissipation. In negative curvature use \eqref{dini} and full coercivity of $W$. The corresponding smooth estimate follows from \eqref{decayu} and $\int_S^\infty d^2\dd t=b^2/(2\nu)$. Return to the original sampling points and use \eqref{equiv} and \eqref{ip} for $\varphi,\varphi_t$. The interpolation error for $\varphi_t$ is square integrable in time by \eqref{upgrade}. This proves the all-time estimate with $b_h$. The sharper maximum estimate in terms of $b_h^\infty$ alone is proved in Section~\ref{rough}.
\end{proof}

\begin{corollary}\label{endpoints}
Under the hypotheses of Theorem~\ref{A} or \ref{B} with $\eps_h\to0$, let $q_h$ and $\varphi_\infty$ be the limits in Theorem~\ref{pass} and $\beta_h$ the discrete rate in \eqref{tailintro}. In the original marking,
\begin{align*}
 \|I_h q_h-\varphi_\infty\|_X&\le Cb_h,\\
 \|I_h z(t)-\varphi_\infty\|_X&\le C(b_h+e^{-\beta_h t}).
\end{align*}
On the sphere $\dist_{\HH^3}(a_h,a_\infty)\le C(h+\eps_h)$.
\end{corollary}
\begin{proof}
Let $t\to\infty$ in the all-time estimate and use \eqref{tailintro}. On the sphere \eqref{centernorm} controls the difference of the smooth factors. By \eqref{sigma}, integrating $e^{-\sigma_a}$ against $1$ and the three coordinate functions of $p\in S^2$ recovers $a_0,-a'_1,-a'_2,-a'_3$ up to fixed factors. Exponentiation and the comparison of Euclidean and hyperbolic distances are Lipschitz on the compact sets in question.
\end{proof}

\subsection{Convergence of distances and curvature measures}

We now return to the original marking. Recall that $g_h$ is the smooth reference metric, fixed for each mesh. Let $G_h(t)$ be the intrinsic metric obtained by gluing the deformed triangles, pulled back to the reference faces by keeping the barycentric coordinates of Section~\ref{interp}. The face maps agree along common edges. We denote the induced distance by $d_h(t)$, as in the Introduction. Write $G(t)=e^{2\varphi(t)}g_*$ for the smooth solution. Let $\delta_{p_i}$ denote the unit point mass at $p_i$ and $dA_{G_h(t)}$ the sum of the actual area measures on the deformed faces, pulled back in the same way. Let $\Omega(t)=K_{G(t)}\,dA_{G(t)}$ be the curvature measure of $G(t)$. The curvature measure of $G_h(t)$ is
\[
      \Omega_h(t)=\kappa\,dA_{G_h(t)}+\sum_i K_i(z(t))\,\delta_{p_i}.
\]
In particular, $dA_{G_h(t)}$ always measures the actual areas of the triangles, even in the flat case where the CPRF uses the quadrature $\mathcal A_h$.

\begin{corollary}\label{geometric}
Under the hypotheses of Theorem~\ref{A} or~\ref{B} with $\eps_h\to0$, the following estimates hold for all sufficiently small $h$, all $t\ge0$ and all $\psi\in C^1(M)$.
\begin{align}
 (1-Cb_h)G(t)&\le G_h(t)\le(1+Cb_h)G(t)
                      \quad\text{on face interiors},\label{bilip}\\
 \left|\int_M \psi\,(\Omega_h(t)-\Omega(t))\right|
                  &\le Cb_h\|\psi\|_{C^1(g_*)}.\label{curvtest}
\end{align}
In particular, the relative error between $d_h(t)$ and $d_{G(t)}$ is at most $Cb_h$, uniformly for all distinct pairs of points and all $t\ge0$.
\end{corollary}
\begin{proof}
Fix a face $f$ with vertex $p_i$. For each vertex $j$ of $f$ we have $z_j=\varphi(t,p_i)+O(b_h)$ by the all-time estimate just proved and the uniform $C^1$ bound for $\varphi$ from Theorem~\ref{pass}. Hence the length expansion in the proof of Lemma~\ref{uniform} gives
\[
     \ell_{jk}(r(t))=e^{\varphi(t,p_i)}\ell_{jk}(\rho)(1+O(b_h))
                    \quad(jk\subset f).
\]
For a Euclidean comparison triangle with adjacent side lengths $l_1,l_2$ and opposite side length $l_3$, the Gram matrix of the two adjacent sides is
\[
 \begin{pmatrix}
   l_1^2 & (l_1^2+l_2^2-l_3^2)/2\\
   (l_1^2+l_2^2-l_3^2)/2 & l_2^2
 \end{pmatrix}.
\]
For the reference triangle its least eigenvalue is at least $ch_f^2$ by Lemma~\ref{shape}. After removing the factor $e^{2\varphi(t,p_i)}$, the matrix of the deformed triangle differs from the reference one by $O(b_hh_f^2)$. By the same lemma, radial projection introduces a relative error $O(h_f^2)$ on both triangles. Since the oscillation of $\varphi$ on $f$ is at most $Ch_f$ and $\|g_h-g_*\|_{C^0}\le\delta_h$, this proves \eqref{bilip}. The comparison holds also on vectors tangent to an edge. Integrating along piecewise smooth paths and taking infima gives the distance estimate.

For \eqref{curvtest}, the area term is controlled by \eqref{bilip}. Put $U=P_h\varphi$ in the original marking. Integrating \eqref{linear} along $[U,z]$ and applying Lemma~\ref{uniform} and Cauchy-Schwarz gives
\[
 |(K(z)-K(U))\cdot P_h\psi|
       \le C\|z-U\|_{1,h}\|P_h\psi\|_{1,h}\le Cb_h\|\psi\|_{C^1}.
\]
Here $\|P_h\psi\|_{1,h}\le C\|\psi\|_{C^1}$ follows by summing $\ell_{ij}^2$. The proof of Lemma~\ref{res} applies uniformly in time, since Theorem~\ref{pass} and \eqref{upgrade} bound the required smooth norms. Testing the residual against $P_h\psi$ and using the face quadrature estimate there gives
\[
 K(U)\cdot P_h\psi
   =-\int_M e^{2\varphi}\varphi_t\psi\dd A_*+O(\eta_h )\|\psi\|_{C^1}.
\]
Since $-\varphi_t=K_G-\kappa$, adding the area term proves \eqref{curvtest}.
\end{proof}

\subsection{Initial radii without a discrete gradient bound}\label{rough}

We now remove the assumption $\eps_h\to0$. We first allow the initial error to tend to zero in the weighted $L^2$ norm while remaining uniformly small at the vertices. This gives the full estimate from any fixed positive time. To control the maximum error from time zero we use $b_h^\infty$ from \eqref{initialsup}.

\begin{proposition}\label{roughprop}
Let the reference packings and $\varphi_0$ be as in Theorem~\ref{A} or \ref{B}, with both area conditions in genus zero. There exists $\eta_0>0$ depending only on the smooth data and the constants in \eqref{family} such that the following holds. Suppose $\|z(0)-P_h\varphi_0\|_\infty\le\eta_0$ and
\begin{equation}\label{weakinitial}
 \widehat b_h=h+\delta_h+\|z(0)-P_h\varphi_0\|_m\longrightarrow0 .
\end{equation}
For sufficiently small $h$ the discrete solutions are global and converge to stationary packings of the same types as in Theorems~\ref{A} and \ref{B}. For every fixed $\tau>0$,
\begin{align}
 \E_h([\tau,\infty))&\le C_\tau\widehat b_h,\label{laterr}\\
 \sup_{t\ge0}\|I_hz(t)-\varphi(t)\|_\infty&\le Cb_h^\infty .\label{maxrough}
\end{align}
The metric comparison \eqref{bilip} and the resulting relative distance estimate hold with $b_h^\infty$ in place of $b_h$. Thus if $b_h^\infty\to0$, both the conformal factors and the intrinsic distances converge uniformly from time zero.
\end{proposition}

\begin{proof}
For the given regular family apply Theorem~\ref{pass} first to the auxiliary sampled values $P_h\varphi_0$, with the shift of Corollary~\ref{correct} on the sphere. The auxiliary data have $\eps_h=0$ in positive genus and $\eps_h=O(h)$ in genus zero. This establishes global smooth existence independently of the rough discrete data considered here. We work on a short interval of fixed length $T_0\le1$. Write $U=P_h\varphi$ and $e=z-U$.

Consider first the interval on which $\|e\|_\infty\le l_0$, where $0<l_0<1$ will be fixed below. By \eqref{resid}, $|\RR_i|\le Cm_i$, using $\sum_{j\sim i}\ell_{ij}^2\le Cm_i$. At an absolute maximum in \eqref{difference} the edge part has favorable sign. The mass term and reaction are bounded by $Cm_i\|e\|_\infty$. Consequently
\[
 D^+\|e\|_\infty\le C(1+\|e\|_\infty).
\]
It follows that $\|e(t)\|_\infty\le C(\|e(0)\|_\infty+t)$ for $t\le1$.
The constant is uniform for $l_0\le1$. After fixing $l_0$, we choose $\eta_0$ and $T_0$ so small that $\|e(t)\|_\infty<l_0$ on $[0,T_0]$. Indeed, this strict bound keeps the radii in a compact subset of the admissible domain for each fixed sufficiently small $h$, so the solution continues to $T_0$.

There is no a priori bound on $\dot\mu_i(z)$ near $t=0$. To differentiate only the masses at the smooth samples $U$, we test \eqref{difference} with the vector $y$ given by
\[
                y_i=\frac{\mu_i(U)}{\mu_i(z)}e_i.
\]
Put $\omega_i=\max_{j\sim i}|e_i-e_j|$. We claim that
\begin{equation}\label{testmass}
       \|y-e\|_{1,h}\le C l_0\|e\|_{1,h}.
\end{equation}
We first compare $\mu_i(U+s\one)$ with $\mu_i(U)$ for $|s|\le l_0$. On each normalized face the Euclidean limiting mass is homogeneous of degree two in the radii. The smooth expansion in $h_f^2$ in Lemma~\ref{uniform}, now with arbitrary bounded $U$, gives
\[
 |\mu_{i,f}(U+s\one)-e^{2s}\mu_{i,f}(U)|\le Ch_f^4 |s|.
\]
Indeed the difference divided by $h_f^2$ vanishes at $h_f^2=0$ for every $s$, and also at $s=0$ for every face size. Its mixed derivative in $h_f^2,s$ is bounded. This identity is exact with zero error for the flat mass. Apply it with $s=e_i$ and then use \eqref{coeff} for the remaining changes of neighboring coordinates. Summing over the star and dividing by the comparable masses gives
\[
 \left|\frac{\mu_i(U)}{\mu_i(z)}-e^{-2e_i}\right|
                \le C(\omega_i+\rho_i^2|e_i|).
\]
Thus $y_i-e_i=e_i(e^{-2e_i}-1)+R_i$ with $|R_i|\le C l_0(\omega_i+\rho_i^2|e_i|)$. The scalar function $s(e^{-2s}-1)$ has derivative $O(l_0)$ on this range. Moreover
\[
 \sum_i R_i^2\le C l_0^2\big(|e|_{1,h}^2+h^2\|e\|_m^2\big)
\]
by $\sum_i\omega_i^2\le2|e|_{1,h}^2$ and $\rho_i^2\asymp m_i$. Bounded degree controls the squared graph seminorm of the remainder vector $(R_i)_{i\in V}$ by this unweighted sum. These observations prove \eqref{testmass}.

Test \eqref{difference} by $y$. Its time term is
\[
       M_U(\dot e,e)=\tfrac12(M_U(e))'-\tfrac12\sum_i\dot\mu_i(U)e_i^2 .
\]
Since $U=P_h\varphi$, $|\dot\mu_i(U)|\le Cm_i$. Integrating \eqref{linear} along $[U,z]$ and using \eqref{testmass}, we obtain
\begin{align*}
 (K(z)-K(U))\cdot e&\ge c|e|_{1,h}^2-C\|e\|_m^2,\\
 |(K(z)-K(U))\cdot(y-e)|&\le C l_0\|e\|_{1,h}^2 .
\end{align*}
By \eqref{coeff} and Lemma~\ref{res}, $|(M_z-M_U)(\dot U,y)|\le C\|e\|_m^2$ and $|\RR\cdot y|\le C\eta_h\|e\|_{1,h}$. Choosing $l_0$ small and applying Young's inequality gives
\[
       \frac{d}{dt} M_U(e)+c\|e\|_{1,h}^2
                       \le C M_U(e)+C\eta_h^2.
\]
Gronwall's inequality and \eqref{weakinitial} imply
\begin{equation}\label{averaged}
 \sup_{[0,T_0]}\|e\|_m^2+\int_0^{T_0}\|e\|_{1,h}^2\dd t\le C\widehat b_h^2 .
\end{equation}

To estimate the gradient at a positive time, take $H=B+\RR\cdot e+C_1\|e\|_m^2+C_2\eta_h^2$ as in the proof of Lemma~\ref{energy}. We have $H\asymp\|e\|_{1,h}^2+\eta_h^2$ and $H'+c\|\dot e\|_m^2\le CH$. Accordingly,
\[
        (tH)' +ct\|\dot e\|_m^2\le (1+Ct)H.
\]
Although $H(0)$ need not be bounded uniformly in $h$, for each fixed triangulation $tH(t)$ vanishes at $t=0$. Integrating from zero and using \eqref{averaged} on the right-hand side, we get
\begin{equation}\label{weightedtime}
 \sup_{0<t\le T_0} t\|e(t)\|_{1,h}^2+
                  \int_0^{T_0}t\|\dot e\|_m^2\dd t\le C\widehat b_h^2 .
\end{equation}
Fix $0<\tau\le T_0$. By \eqref{weightedtime},
\[
 \|e(\tau)\|_{1,h}^2+\int_{\tau/2}^\tau\|\dot e\|_m^2\dd t
              \le C\tau^{-1}\widehat b_h^2.
\]
Apply the interior estimate of Lemma~\ref{moser} after setting $t=\tau(1+s)/2$, $0\le s\le1$. The spatial coefficients and the right-hand side acquire a factor $\tau/2$. For fixed $\tau$ the lower bound on the positive face coefficients is still uniform in $h$. By \eqref{coeff} and the preceding inequality, the part of $|\partial_s\mu_i|/m_i$ involving $\dot e$ has $L^2_m(0,1)$ norm at most $C\widehat b_h$. Thus \eqref{averaged} and Lemma~\ref{moser} give $\|e(\tau)\|_\infty\le C_\tau\widehat b_h$.

Together with the gradient estimate at $\tau$, this gives $\|I_he(\tau)\|_X\le C_\tau\widehat b_h$ by \eqref{equiv}. We can therefore restart both flows at $\tau$ and apply the case $\eps_h\to0$ proved above, with smooth initial factor $\varphi(\tau)$. In genus zero both areas are still $4\pi$. This proves global existence, convergence to the stated stationary packings and \eqref{laterr}. For $\tau>T_0$ we use the result at $T_0$.

It remains to prove \eqref{maxrough}. Decrease $\eta_0$ so that $b_h^\infty<T_0/2$ for small $h$. On $[0,b_h^\infty]$ the maximum principle above gives $\|e\|_\infty\le Cb_h^\infty$. Since $\sum_i m_i=\area(g_h)$ is uniformly bounded, $\widehat b_h\le Cb_h^\infty$. By \eqref{weightedtime},
\[
 \int_{b_h^\infty}^{T_0}\|\dot e\|_m^2\dd t
         \le C\widehat b_h^2/b_h^\infty \le Cb_h^\infty .
\]
For $\eta_0$ sufficiently small, Lemma~\ref{moser} with initial time $b_h^\infty$ applies on $[b_h^\infty,T_0]$. The constants in this estimate are independent of the length of the interval. Using \eqref{averaged} and \eqref{resid}, we obtain $\sup_{[0,T_0]}\|e\|_\infty\le Cb_h^\infty$. Now \eqref{maxrough} follows by \eqref{ip} on $[0,T_0]$ and \eqref{laterr} with $\tau=T_0$ on $[T_0,\infty)$. The proof of \eqref{bilip} uses only the maximum norm of the difference of the conformal factors, and hence gives the asserted distance estimate.
\end{proof}

\begin{proof}[Completion of the proof of Theorems~\ref{A} and \ref{B}]
If $b_h^\infty\to0$, the initial maximum error is eventually less than $\eta_0$ and $\widehat b_h\le C b_h^\infty\to0$. Proposition~\ref{roughprop} therefore gives the maximum norm estimate from $t=0$ and the estimate in \eqref{error} from every fixed $\tau>0$. Together with the case $\eps_h\to0$ proved above, this proves both theorems.
\end{proof}

\begin{example}
On equilateral tori one can perturb the initial discrete conformal factors $z_i(0)=\varphi_0(p_i)$ by alternating $\pm\sqrt h$ on consecutive lattice rows in a fixed coordinate patch and leave the other values unchanged. There are at least $ch^{-2}$ edges crossing consecutive rows in a smaller patch. The squared discrete gradient error is at least $c/h$, while the maximum error tends to zero. Proposition~\ref{roughprop} gives uniform convergence of the intrinsic distances from time zero and the full estimate on every $[\tau,\infty)$, $\tau>0$.
\end{example}

\section{Reference packings and the Hamilton-Chow theorem}\label{HC}

We now construct the tangency packings in Theorem~\ref{existfamily}. A tangency packing is called \emph{univalent} if its disks have pairwise disjoint interiors. We use two classical results~\cite{Koebe,BeSt,BS,RS}.

\begin{enumerate}
\item A finite oriented simplicial triangulation of a closed surface has a univalent tangency packing on a surface of the same topological type with its uniformizing metric. The packing realizes the oriented complex. In positive genus we take the corresponding carrier in the universal cover and pass to the quotient. In genus zero we will normalize the configuration before using its geodesic faces.
\item In a univalent Euclidean flower, consisting of a central disk surrounded by at most $D$ disks (the petals), each tangent to the central disk and to its two neighbors in cyclic order, the Ring Lemma bounds the radius of each petal below by $c(D)$ times the central radius. One must check that the petals surround the central disk in the chart being used.
\end{enumerate}
In genus at least two the conformal structure of the packing surface is determined by the triangulation. We must therefore choose the triangulations so that the marked conformal structures converge to the prescribed one.

\subsection{The flat and round cases}\label{roundconstruction}

\begin{proof}[Proof of Theorem~\ref{existfamily} for tori]
Represent the marked flat torus as $\mathbb C/(\omega\mathbb Z+\omega\tau\mathbb Z)$, with $\omega\ne0$ and $\operatorname{Im}\tau>0$. Write $\zeta=e^{\pi i/3}$ and $\mathbb E=\mathbb Z+\zeta\mathbb Z$. We approximate the two periods by periods in a single triangular lattice. For an integer $N\ge1$ reduce the $(N+1)^2$ points $(m+n\zeta)\tau$, $0\le m,n\le N$, modulo $\mathbb E$ into a half-open fundamental parallelogram partitioned into $N^2$ congruent pieces. Two residues belong to the same piece. Subtraction gives $p,q\in\mathbb E$ with $0<|q|\le 2N$ and $|q\tau-p|\le C/N$. In particular,
\[
 |\tau-p/q|\le 2C/|q|^2.
\]
If the denominators stay bounded, a pair occurs infinitely often and gives $q\tau=p$ exactly. We can then take its multiples. In either case we have $|q|\to\infty$ along a sequence with $\operatorname{Im}(p/q)>0$.

Take the equilateral triangulation of the plane with vertex set $(\omega/q)\mathbb E$ and divide by the periods $\omega,\omega p/q$. Put a circle of radius $|\omega/q|/2$ at every vertex. Since $p/q\to\tau$ and $\operatorname{Im}\tau>0$, the shortest nonzero period is bounded away from zero. Thus the quotient is simplicial for large $|q|$ and $h=|\omega/q|$. The real linear map $A_q$ taking the basis $(\omega,\omega\tau)$ to $(\omega,\omega p/q)$ induces the marking. In orthonormal coordinates,
\[
          \|A_q^T A_q-I\|\le C|\tau-p/q|\le C'h^2.
\]
The pullback metric $g_h$ and $g_*$ have constant coefficients in these coordinates. Hence $\delta_h=O(h^2)$ and $g_h\to g_*$ in $C^\infty$.
\end{proof}

\begin{proof}[Proof of Theorem~\ref{existfamily} for the sphere]
Identify $(M,g_*)$ isometrically with the round unit sphere. Start from the boundary of an icosahedron. Subdivide each triangle into four by joining its edge midpoints and repeat $n$ times. Old degrees are unchanged and new degrees are six. By Koebe's theorem each subdivision admits a univalent tangency packing on $S^2$. Fix three distinct original vertices, choose one point in the interior of each of their disks, and send these three points to three fixed distinct points of the round sphere by a M\"obius transformation. Use the image disks and their own spherical centers. We show that the largest radius tends to zero, following Bowers-Stephenson \cite[Lemma~3.4]{BS}.

For this argument only, equip the original abstract icosahedron with the intrinsic metric of unit equilateral triangles. Denote this fixed auxiliary sphere by $S$ and put $N=2^n$, so every refined edge in $S$ has length $1/N$. Embed the refined graph in the round sphere by joining each spherical disk center radially to its tangencies. Disjoint disk interiors make this a planar embedding on the sphere. It extends over the faces to a homeomorphism since the packing realizes the oriented triangulation. No smallness of the spherical disks is used for this topological identification.

Fix any refined vertex $v$. Let $L_k$ consist of the vertices at graph distance $k$ from $v$. Choose $c>0$ independent of $n,v$ so small that in $S$ there is a topological disk neighborhood of the closed $2c$-ball about $v$ whose closure misses at least two of the three original marked vertices. This is possible by a finite cover by small coordinate disks and the positive separation of the three vertices. For $1\le k\le cN$ the union of the closed spherical disks belonging to $L_k$ separates the open disk at $v$ from a connected set joining the two marked points corresponding to these vertices.

Extend graph distance from $v$ affinely over the faces of $S$. The values at adjacent vertices differ by at most one. Thus the level $k$ consists of vertices, edges and possibly entire triangles. Under the embedding its vertices and edges lie in the closed disks of $L_k$. A path from $v$ to a vertex of distance greater than $k$ must meet this part of the level, since it cannot enter an entire level triangle without first meeting its boundary.

To join the two marked vertices outside the chosen disk neighborhood, take a path in its complement and consider the refined triangles meeting the path. Every vertex $w$ of such a triangle satisfies
\[
  N^{-1}\dist_{\rm graph}(v,w)\ge\dist_S(v,w)\ge 2c-N^{-1}.
\]
For large $N$ this gives $\dist_{\rm graph}(v,w)>k+1$. The union of these triangles is connected, so its edges contain a path between the two vertices. The corresponding disks are disjoint from every disk of $L_k$, since tangencies occur only along edges. They form a connected set containing both marked points. Finally the open disk at $v$ is connected and disjoint from the disks of $L_k$. This proves the separation assertion.

Write $a_k=\sum_{i\in L_k}\rho_i$ for the sum of the spherical radii. A graph ball of radius $2k$ has at most $Ck^2$ vertices, since its incident equilateral faces lie in a ball of radius $(2k+1)/N$ on $S$, of area at most $C(k/N)^2$. Thus for every dyadic integer $m$ with $2m\le cN$,
\[
 m\min_{m\le k<2m}a_k
 \le\sum_{m\le k<2m} a_k
 \le Cm\left(\sum_{m\le k<2m}\ \sum_{i\in L_k}\rho_i^2\right)^{1/2}.
\]
Since $2\pi(1-\cos\rho)\ge c_1\rho^2$ for $0\le\rho\le\pi$, disjointness gives $\sum_i\rho_i^2\le C$. Squaring the preceding inequality after division by $m$ and summing over $m=1,2,4,\ldots$ with $2m\le cN$, we obtain
\[
   \sum_{\substack{m=2^j,\ j\ge0\\2m\le cN}}
                  \min_{m\le k<2m} a_k^2\le C .
\]
Consequently there is a $k\le cN$ with $a_k\le C(\log N)^{-1/2}$, independently of the choice of $v$.

For this $k$ cover the level disks by pairwise disjoint closed balls of total radius at most $a_k$. To do so, merge any two intersecting balls into a ball of radius at most the sum of their radii, using a center on a shortest segment between their centers. All radii are small in this step. The complement of the final balls is path connected. Every connected set of diameter greater than $2a_k$ meets that complement. The diameter of the connected set joining the two marked points is at least their fixed distance. Hence the open disk at $v$ has diameter at most $2a_k$, by separation. Its radius is at most its diameter. Thus $\max_i\rho_i\le C(\log N)^{-1/2}\to0$.

Each edge now follows the short great circle arc through the point of tangency. Each triangular boundary lies in a cap of diameter $O(\max_i\rho_i)$ and bounds a small convex triangle on one side. If a face occupied the other side, all centers would lie in that cap. This contradicts the separation of the marked points since their disks shrink. Thus the small triangles tile the round sphere with the prescribed orientations. In particular $h\le2\max_i\rho_i\to0$. The twelve original vertices retain degree five, and every other vertex has degree six.

Project stereographically from the antipode of the center of a chosen disk. Its entire flower lies in a small cap. The central disk is surrounded by its petals in this chart, since the incident small triangles fill its star. Spherical and planar radii on the cap are uniformly comparable by the bounds on the conformal scale there. The Ring Lemma with degree bound six, applied at each endpoint of an edge in its own chart, gives a two-sided ratio bound. Pulling back by the fixed round isometry gives $g_h=g_*$.
\end{proof}

\subsection{Hyperbolic surfaces}\label{hypconstruction}

Let $g\ge2$. We first approximate the given conformal structure by equilateral triangulations with prescribed vertex degrees. For each fixed equilateral surface we then apply the convergence theorem of Bowers-Stephenson. The two limits will be taken successively.

We use Teichm\"uller space with the marking of $M$. For marked Riemann surfaces $X,Y$ let $d_{\rm T}(X,Y)$ denote one half of the infimum of $\log K(f)$ over quasiconformal homeomorphisms $f:X\to Y$ in the prescribed homotopy class. Here $K(f)$ is the essential supremum of the ratio of the larger to the smaller singular value in conformal charts. In an equilateral surface the flat charts define a conformal structure off the cone points. At a tip of angle $\omega$, a developed sector with complex coordinate $w$ centered at the cone point has conformal coordinate $w^{2\pi/\omega}$ after identifying its two rays. These charts give the conformal structure used below.

\begin{lemma}\label{equilateral}
The marked conformal surface $(M,[g_*])$ is a limit in Teichm\"uller space of surfaces glued from equilateral Euclidean triangles with exactly $12(g-1)$ vertices of degree seven and every other vertex of degree six.
\end{lemma}
\begin{proof}
We follow the construction of Colin de Verdi\`ere-Marin \cite[Sections~4-5]{CVM} using a holomorphic differential of order six with simple zeros. We give the details concerning the marking and the vertex degrees.

On the Riemann surface of $g_*$ let $K_M$ be the holomorphic cotangent bundle and put $L=K_M^{\otimes6}$. A holomorphic section of $L$ is locally $\phi=f(z)(dz)^6$ with $f$ holomorphic. There is a section having only simple zeros. Indeed, for each $p$, Riemann-Roch gives
\[
       \dim H^0(L)-\dim H^0(L(-2p))=2.
\]
Here $H^1(L(-2p))$ is dual to $H^0(K_M^{-5}(2p))$, which vanishes by negativity of the degree. The notation $H^0$ denotes the space of holomorphic sections, and $L(-2p)$ imposes a zero of order at least two at $p$. It follows that
\[
 \{(p,\phi)\in M\times H^0(L):\operatorname{ord}_p\phi\ge2\}
\]
is a vector bundle over $M$ of complex dimension $\dim H^0(L)-1$ as a total space. Its projection to $H^0(L)$ has measure zero by Sard's theorem. Choose a section outside this image. Its zeros are all simple and their number is $\deg L=12(g-1)$.

The length element $|\phi|^{1/6}=|f(z)|^{1/6}|dz|$ is flat off the zeros. Integrating a local sixth root of $\phi$ gives coordinates whose transitions are $w\mapsto\zeta^j w+b$, where $\zeta=e^{\pi i/3}$. Near a simple zero, on a slit disk, a primitive vanishing at the zero has the form $w=z^{7/6}a(z)$ with $a(0)\ne0$. Replacing $z$ by $z\,a(z)^{6/7}$ gives $w=z^{7/6}$ in the new coordinate. Thus the total angle at each zero is $7\pi/3$, and the conformal structure extends across the zero as the original one.

Choose a finite straight triangulation of this flat cone surface with every cone point a vertex, allowing extra regular vertices. For example, take disjoint small polygonal stars of the cone points, with sector angles less than $\pi$. Cover their compact complement by interiors of finitely many small Euclidean polygons in flat charts. Subdivide their boundaries at crossings, taking the edges in general position and retaining the star boundaries. Each complementary region outside the stars lies in a chart. Cut polygonal regions with holes by diagonals or extra segments and triangulate them, subdividing common sides consistently. Join the resulting boundary vertices of each star to its cone point. Further straight subdivision if necessary gives an ordinary simplicial triangulation.

Develop each oriented face in a chart of the sixth root. Assign to each of its oriented sides its complex vector $v_{f,e}$ in boundary order. The constraints are
\begin{align*}
       \sum_{e\subset f}v_{f,e}&=0,\\
               v_{f',e}&=-\zeta^{j(f,f',e)}v_{f,e}
\end{align*}
for adjacent faces $f,f'$ with common side $e$. The minus sign comes from the boundary orientations. Keeping the integers $j(f,f',e)$ fixed, we obtain a homogeneous linear system over $\mathbb Q(\zeta)$. Its complex kernel has a basis with entries in $\mathbb Q(\zeta)$. Since $\mathbb Q(\zeta)$ is dense in $\mathbb C$, we can approximate the given solution by solutions with entries in this field. The finitely many signed areas remain positive under a sufficiently small perturbation. The new triangles thus give a flat cone metric on the same marked surface.

Let $\Theta_p$ and $\widetilde\Theta_p$ denote the angle sums before and after the perturbation. The product of the rotations around $p$ is unchanged. Hence
\[
         \widetilde\Theta_p-\Theta_p\in2\pi\mathbb Z.
\]
By continuity the difference is zero at every vertex for a sufficiently small perturbation. The maps which are affine on corresponding triangles agree on edges. Their maximal dilatation tends to one since there are finitely many nondegenerate source faces. They are quasiconformal across the straight sides by gluing, and isolated vertices are removable in the indicated conformal coordinates. These homeomorphisms give the required markings.

Multiply by a common denominator, which preserves conformal structure. With one corner of each face at the origin all its developed vertices now lie in $\mathbb E=\mathbb Z+\zeta\mathbb Z$. Transitions across old edges have rotational part $\zeta^j$ and translation part in $\mathbb E$, since corresponding endpoints are lattice points. Consequently the grids $N^{-1}\mathbb E$ agree in overlapping charts for every positive integer $N$. In particular a grid triangle crossing an old edge continues across it, even if the old edge is not parallel to a lattice direction.

At a cone point cut the chart along a grid ray and continue the grid through seven successive sectors of angle $\pi/3$. The two rays are identified by the prescribed rotation. At regular grid vertices the ordinary six sectors meet. For sufficiently large $N$ this local description gives a simplicial triangulation globally. Indeed take disjoint cone charts, smaller concentric charts within them, and a finite cover of the remaining compact region by flat disks. A sufficiently small pair of neighboring grid stars lies in one of these models by the Lebesgue number property. Each model has embedded stars, no loops or doubled edges, and distinct neighboring faces meet in their common simplex. There are only the original $12(g-1)$ exceptional vertices. Varying the rational approximation proves the assertion.
\end{proof}

\begin{lemma}\label{hex}
Fix a marked equilateral surface $S$ of genus $g\ge2$ as in Lemma~\ref{equilateral}. At each step subdivide every triangle into four by joining the midpoints of its edges. Let $S_n$ be the marked hyperbolic surface carrying the univalent tangency packing after $n$ steps. Then $S_n$ converges to $S$ in Teichm\"uller space. The largest hyperbolic radius tends to zero as $n\to\infty$. Once the largest radius is at most one, the ratio of adjacent radii is bounded in terms of the degree bound alone.
\end{lemma}
\begin{proof}
We give the refinement argument of Bowers-Stephenson \cite[Sections~3-4, especially Theorem~4.5]{BS} for the direct subdivisions used here. We need both the limiting conformal structure and control of the radii. At every stage the old degrees are unchanged and every new vertex belongs to six small triangles. Apply the circle packing theorem to this triangulation. Map each small equilateral face of $S$ to the corresponding center triangle of $S_n$ by the barycentric parametrization of Section~\ref{interp}. Their common edge traces define a homeomorphism $H_n:S\to S_n$ which specifies the marking class.

Every embedded disk of hyperbolic radius $r$ has area $2\pi(\cosh r-1)\le4\pi(g-1)$, giving an upper bound depending only on $g$. Let $D$ be the maximal vertex degree. Lift a flower to the Poincar\'e disk with its center at zero. If $t_i=\tanh(\rho_i/2)$, its central Euclidean radius is $t_i$. A neighboring disk with hyperbolic center $a$ in disk coordinates has Euclidean radius
\[
          R_j=\frac{(1-|a|^2)t_j}{1-|a|^2t_j^2}\le t_j ,
\]
by applying a disk automorphism to a centered disk. The petals surround the central disk in this chart because the lifted triangles fill its star and radial geodesics through zero are straight. Thus the Ring Lemma gives $c(D)t_i\le R_j$. Recenter at the other endpoint to get $c(D)t_j\le t_i$. Since $r/\tanh(r/2)$ is bounded above and below for the available radii, the hyperbolic radii are comparable. On $0<r\le1$ this conversion is absolute, as claimed.

For triples of small comparable radii the normalized center triangles stay in a compact set of nondegenerate shapes by the Euclidean limit of the cosine law. If the largest radius is bounded below, use the compact set of positive comparable triples and the strict triangle inequalities for the three sums of radii. In the latter case radial projection of each chordal triangle is nonsingular. Its vertex lifts are linearly independent, and a positive barycentric combination is timelike. In the former case the normal coordinate computation in Lemma~\ref{shape} gives uniform bounds for the rescaled derivatives and their inverses. This local computation needs no assumption on convergence of the ambient surfaces. The face maps have the same traces on common edges. Gluing and removability at the vertices therefore give
\[
                          \sup_n K(H_n)<\infty .
\]

In particular,
\[
      d_{\rm T}(S,S_n)\le \tfrac12\log K(H_n)\le C .
\]
Closed bounded balls in Teichm\"uller space are compact. From any subsequence we may therefore extract one converging to a marked surface $S'$. Choose maps $J_n:S_n\to S'$ in the given marking classes with $K(J_n)\to1$. The maps $J_n\circ H_n$ are uniformly quasiconformal between two fixed compact surfaces of genus at least two and belong to a fixed homotopy class. Passing to a further subsequence, they converge uniformly to a quasiconformal homeomorphism $H:S\to S'$ \cite[proof of Theorem~4.5]{BS}. If $f$ runs through the faces of the $n$-th subdivision, uniform continuity of $H$ gives
\[
           \max_f\operatorname{diam}_{S'}(J_n H_n(f))\longrightarrow0.
\]

We claim that $\max_f\operatorname{diam}_{S_n}H_n(f)\to0$ as well. In fact the inverses $J_n^{-1}$ have a common modulus of continuity in the hyperbolic distances. Lift a shortest path between two points in $S'$ to the disk. Center the source lift and a lift of its image at zero by isometries. Normalized quasiconformal self-maps of the disk with bounded dilatation are equicontinuous at zero, and projection to the quotient can only decrease distance. This proves the assertion. Each radius is the distance from a disk center to a tangency in an incident face, since an embedded metric disk is isometric radially up to its boundary. Thus the maximal radius tends to zero along the subsequence.

Let $D$ be a compact subset of $S$ disjoint from the original vertices. A finite covering by flat disks shows that the number of complete hexagonal rings around any vertex in $D$ tends uniformly to infinity. Lift these packings to the Poincar\'e disk, taking the center of the disk at $i$ to zero. For a neighbor $j$ with hyperbolic center $a$, the Hexagonal Packing Lemma \cite{RS} gives $R_j/t_i\to1$ uniformly. Since the distance between the centers is $\rho_i+\rho_j\to0$, we have $|a|\to0$. Hence
\[
 \frac{\tanh(\rho_j/2)}{\tanh(\rho_i/2)}
    =\frac{R_j}{t_i}\frac{1-|a|^2t_j^2}{1-|a|^2}
    \longrightarrow1 .
\]
It follows that $\rho_j/\rho_i\to1$. The center triangles, after rescaling, tend uniformly to equilateral triangles. By the normal coordinate estimates in the proof of Lemma~\ref{shape}, the dilatations of $H_n$ tend to one in essential supremum on $D$.

On every compact set away from the original vertices the dilatations of $J_n\circ H_n$ therefore tend uniformly to one in essential supremum. The limit $H$ is conformal there and extends conformally across the finitely many original vertices. Uniformly close maps into $S'$ are homotopic by short geodesics, so it has the desired marking. Every subsequence has a further subsequence giving this same marked limit and shrinking radii. This proves both conclusions for the full sequence.
\end{proof}

\begin{lemma}\leavevmode\label{smoothmarking}
Let $(Y_n,\gamma_n)$ be marked closed hyperbolic surfaces converging to $(M,g_*)$ in Teichm\"uller space, where $M$ has genus at least two. There exist orientation-preserving diffeomorphisms $\iota_n:M\to Y_n$ in the prescribed marking classes for which
\[
             \iota_n^*\gamma_n\longrightarrow g_*
                         \quad\text{in }C^\infty(M).
\]
In particular all lengths, radii and incidences of any reference packing on $Y_n$ are retained on the pullback surface.
\end{lemma}
\begin{proof}
A bound on the quasiconformal dilatation alone gives no estimate for the second derivatives of the marking maps. We therefore choose smooth representatives as follows. Write $J_*$ for the complex structure of $g_*$. By the local slice for complex structures \cite[Chapter~2]{Tromba}, a neighborhood of $[J_*]$ is represented on $M$ by a smooth family $J(\xi)$, with $J(0)=J_*$ and $\xi$ in a finite-dimensional ball. One can take harmonic Beltrami differentials at $J_*$ as local parameters. Thus for all large $n$ the complex structure of $Y_n$ pulls back to $J(\xi_n)$ for some $\xi_n\to0$ by a diffeomorphism $\iota_n$ in the given marking class.

For tangent vectors $X,Y$ consider the $J(\xi)$-Hermitian metric
\[
 b_\xi(X,Y)=\tfrac12\big(g_*(X,Y)+g_*(J(\xi)X,J(\xi)Y)\big)
\]
on $M$. Then $b_0=g_*$ and $b_\xi\to g_*$ smoothly. The curvature equation for $e^{2v}b_\xi$ is
\[
 \mathcal F(\xi,v)=K_{b_\xi}-\Delta_{b_\xi}v+e^{2v}=0 .
\]
The derivative in the second variable at $(0,0)$ is $-\Delta_*+2$. Since
\[
      \int_M v(-\Delta_*+2)v\dd A_*=\int_M(|\nabla_*v|^2+2v^2)\dd A_*,
\]
this operator has trivial kernel. Elliptic theory implies that it is an isomorphism from $C^{k+2,\alpha}$ to $C^{k,\alpha}$ for $k\ge0$ and $0<\alpha<1$. The implicit function theorem gives $v(\xi)\to0$ in $C^{2,\alpha}$. Applying the same argument for successive $k$ gives convergence in every $C^k$. All these solutions agree by uniqueness. Indeed the difference of two solutions satisfies $-\Delta_{b_\xi}w+c(x)w=0$ with $c(x)>0$ by the mean value formula. The maximum principle forces $w=0$. In particular
\[
               \iota_n^*\gamma_n=e^{2v(\xi_n)}b_{\xi_n}.
\]
The last assertion follows because $\iota_n$ is an isometry when the source carries the pullback metric.
\end{proof}

\begin{proof}[Completion of the proof of Theorem~\ref{existfamily}]
For each positive integer $m$ apply Lemma~\ref{equilateral} to choose an equilateral surface $S_m$ at Teichm\"uller distance less than $1/m$ from $[g_*]$. For each fixed $m$ choose the number $n(m)\ge m$ of successive subdivisions in Lemma~\ref{hex} so that the packing surface $Y_m$ has
\[
\max\{d_{\rm T}(Y_m,S_m),\max_i\rho_i\}<1/m .
\]
Then $d_{\rm T}(Y_m,[g_*])<2/m$. The degree bound $D=7$ in Lemma~\ref{hex} gives a bound for the ratios independent of $m$, and by tangency $h_m=\max_{ij}(\rho_i+\rho_j)<2/m$. Each subdivision adds only vertices of degree six and preserves all old degrees. In particular the number of vertices of degree seven remains $12(g-1)$ for every $m$. Lemma~\ref{smoothmarking} now gives diffeomorphisms in the chosen marking classes for which the pullback hyperbolic metrics converge to $g_*$ in $C^\infty$. Pulling back the packings by the same diffeomorphisms proves \eqref{family}.
\end{proof}

\subsection{Realizing small positive angles on the prescribed metric}\label{prescribed}

We next keep $g_*$ fixed and allow the intersection angles to vary. We retain the vertices $p_i$ of the tangency packings in Theorem~\ref{existfamily} and their incidences. Two facts need proof. The new geodesic edges must still give a triangulation, and the new distances must be realized by a single choice of radii and admissible weights.

\begin{corollary}\label{fixedweighted}
Let $(M,g_*)$ be as in Theorem~\ref{existfamily}. There is a regular family of reference packings on $(M,g_*)$ with $0<\Phi_{ij}<\pi/2$ and $\max_{ij\in E}\Phi_{ij}\to0$. The triangulations have the same vertex degrees as those in Theorem~\ref{existfamily}.
\end{corollary}
\begin{proof}
Start with the tangencies of Theorem~\ref{existfamily}. Throughout this proof $g_h,h,\rho_i$ refer to the original family. Put $a_{ij}=\rho_i+\rho_j$ and $d_{ij}=\dist_{g_*}(p_i,p_j)$. For sufficiently small $h$ the old edges are minimizing, by the uniform lower bound on injectivity radii. Comparison of lengths of curves gives
\begin{equation}\label{edgechange}
       |d_{ij}/a_{ij}-1|\le C_0\delta_h
\end{equation}
with a single $C_0\ge1$, even on very short edges.

We justify that the short $g_*$-geodesics realize the same triangulation. Parametrize each old and new face on the same standard simplex by the affine or radial construction of Section~\ref{interp}, using the same ordered vertices. To check that the new triangles are nondegenerate and correctly oriented, work in a fixed finite atlas with smaller charts still covering $M$. For a face of size $h_f$ write $x_i,x_j,x_k$ for the chart coordinates of its vertices. For either metric the face map in these coordinates, with parameters $t,u\ge0$, $t+u\le1$, is
\[
 x_i+t(x_j-x_i)+u(x_k-x_i)+O_{C^1}(h_f^2).
\]
Indeed in normal coordinates the projection error is $O_{C^1}(h_f^3)$ in simplex parameters by the calculation of Lemma~\ref{shape}. The Taylor remainder for the change of coordinates is $O_{C^1}(h_f^2)$, uniformly by the smooth metric convergence. The radial parametrization as a function of the three points has this expansion even before nondegeneracy is known. The affine derivative has least singular value at least $c h_f$ by shape regularity of the old faces. The new faces thus have the old orientations, and their parametrizations agree along common edges.

Composing each new face map with the inverse of the old one defines a continuous map $P:M\to M$ moving points by $O(h^2)$. Its coordinate derivative differs from the identity by $O(h_f)$ inside each face. On every smaller convex coordinate ball the function $P-\mathrm{Id}$ is therefore Lipschitz with constant $Ch$. Indeed its piecewise derivative is its weak derivative, since the traces agree, and the $W^{1,\infty}$ bound gives the Lipschitz estimate. Thus $P$ is locally injective and open. It is a covering by compactness and is homotopic to the identity by the short geodesic homotopy. Its degree is one, so the triangles tile $M$.

Set $\sigma_h=2C_0\delta_h+h^2$ and $\widehat\rho_i=(1+\sigma_h)\rho_i$. Let $L_{ij}(\theta)$ be the model length given by \eqref{euc} or \eqref{curv} at these new radii and exterior angle $\theta$. It is continuous and strictly decreasing on $[0,\pi/2]$. By \eqref{edgechange},
\[
                  L_{ij}(0)=(1+\sigma_h)a_{ij}>d_{ij}.
\]
On the other hand, uniformly on edges,
\[
 \frac{L_{ij}(\pi/2)}{a_{ij}}
    =(1+\sigma_h)\frac{\sqrt{\rho_i^2+\rho_j^2}}{\rho_i+\rho_j}
       +O(h^2).
\]
Since $R^{-1}\le \rho_i/\rho_j\le R$, the quotient involving the two radii is bounded away from one. Hence $L_{ij}(\pi/2)<d_{ij}$ for small $h$, and there is a unique $\Phi_{ij}\in(0,\pi/2)$ with $L_{ij}(\Phi_{ij})=d_{ij}$. By the cosine law and \eqref{edgechange},
\[
 \frac{2\rho_i\rho_j}{a_{ij}^2}(1-\cos\Phi_{ij})
   =1-\frac{d_{ij}^2}{(1+\sigma_h)^2a_{ij}^2}+O(h^2)
   =O(\delta_h+h^2).
\]
The coefficient of $1-\cos\Phi_{ij}$ is at least $2R/(1+R)^2$. Thus $\max_{ij}\Phi_{ij}\to0$. The ratios of the radii are unchanged. By \eqref{edgechange} the new maximal edge length is $\widehat h=(1+O(\delta_h))h$. Thus the new family satisfies \eqref{family} with reference metric $g_*$ and mesh size $\widehat h$.
\end{proof}

Here the intersection angles are determined by the new radii and the prescribed metric. For angles prescribed in advance the obstruction in Example~\ref{obstruct} may occur.

\subsection{The geometry near vertices of degree six}

A vertex of degree six need not have a large neighborhood isomorphic to part of the triangular lattice. For instance, a sequence of rings of vertices of degree six may surround a noncontractible curve. In the subdivisions used in Theorem~\ref{existfamily} one can estimate the size of such neighborhoods in terms of the distance to the vertices of degree different from six.

For a closed set $D\subset M$ we use the capacity
\[
 \operatorname{Cap}_{H^1}(D)=
 \inf\big\{\|v\|_{H^1(g_*)}^2:\ v\ \text{is Lipschitz on }M,\
                  v\ge1\ \text{in a neighborhood of }D\big\}.
\]
By a combinatorial ball of radius $k$ we mean the full subcomplex spanned by the vertices at graph distance at most $k$ from its center.

\begin{corollary}\label{generations}
For the spherical and hyperbolic families constructed in the proof of Theorem~\ref{existfamily}, there are integers $k_h\to\infty$ with $k_h h\to0$ and closed unions $D_h$ of faces containing all vertices of degree different from six such that the following hold.
\begin{enumerate}
\item Outside $D_h$ every vertex has a combinatorial ball of radius $k_h$ isomorphic, as a rooted triangulated complex, to the corresponding ball of the plane triangular lattice.
\item Uniformly over all edges having at least one endpoint outside $D_h$,
\[
                         |\log(\rho_i/\rho_j)|\longrightarrow0 .
\]
\item The area of $D_h$, its $H^1$ capacity and the maximum diameter of its connected components tend to zero, all measured in $g_*$.
\end{enumerate}
The same assertions hold for the families obtained by Corollary~\ref{fixedweighted}.
\end{corollary}

\begin{proof}
Before the successive midpoint subdivisions, take the icosahedron in genus zero and the equilateral surface $S_m$ in genus at least two. Give each of its faces the metric of a Euclidean equilateral triangle of side length one. Denote this auxiliary cone surface by $S$ and its set of exceptional vertices by $Z$. The number of elements of $Z$ depends only on the genus. There is an absolute $c>0$ such that for $x\notin Z$ the auxiliary ball of radius
\[
                       c\min\{1,\dist_S(x,Z)\}
\]
develops isometrically into the Euclidean plane. To see the uniformity, use disjoint small cone disks about the coarse vertices. In a cone of angle $5\pi/3$ or $7\pi/3$ this claim follows by dilation from a point at unit distance from the cone point. The ordinary six-sector model covers a regular vertex. Elsewhere a point is in the interior of a coarse face or near an open edge away from its endpoints, where one face or two unfolded faces suffice. The sizes can be chosen uniformly by compactness of these finitely many unit triangle models. This also gives disjoint embedded cone disks of a fixed radius about $Z$, even as $S$ varies.

Write $N=2^n$ for the number of subdivisions along each coarse side. Since $n(m)\ge m$ in the hyperbolic construction, $N\to\infty$ in both cases. Take
\[
                  k_h=\left\lfloor\min\{\sqrt N,h^{-1/2}\}\right\rfloor .
\]
Then $k_h\to\infty$ and $k_h h\to0$. In the following write $q=k_h$. Choose a fixed $B>4/c$ and let $D_h$ consist of the closed refined triangles meeting the auxiliary $Bq/N$-balls about $Z$, transported to their corresponding faces on $M$. At a vertex outside this union the auxiliary planar chart contains a disk of radius $3q/N$ for large $N$. The lattice spacing is $1/N$. Every path of at most $q+1$ edges from that vertex stays in the chart, and conversely every lattice path of this length lifts there. This proves the first assertion, including the incidences along the outer ring.

The disks corresponding to this combinatorial ball lie in a $g_h$-ball of radius $(q+2)h=o(1)$. In a centered Poincar\'e or stereographic chart they form a univalent Euclidean circle packing. By the Hexagonal Packing Lemma \cite{RS} the ratios of the radii in the first ring to the central radius tend uniformly to one. The conformal factor of the chart divided by its value at the center also tends uniformly to one on these balls. Comparing the diameters of the disks gives the same conclusion for the original radii.

Each vertex in an exceptional region is within $(Bq+1)/N$ of some $p\in Z$ in the auxiliary metric. Expressing its position in the two lattice directions of a sector at $p$ gives a path to $p$ with at most $Cq$ edges. Each edge has $g_h$-length at most $h$. By comparison with $g_*$,
\[
                     D_h\subset\bigcup_{p\in Z}B_{g_*}(p,Cqh).
\]
Here $Z$ is identified with the corresponding set of points in $M$. Since $|Z|$ is bounded in terms of the genus, the area of $D_h$ is $O((qh)^2)$. Each component lies in a connected union of at most $|Z|$ such balls, so its diameter is $O(qh)$.

Set $r=2Cqh$. Around each cone point use a function of its $g_*$-distance $s$, equal to one for $s\le r$, zero for $s\ge\sqrt r$ and equal to $\log(\sqrt r/s)/\log(1/\sqrt r)$ in between. Its squared $L^2$ norm is $O(r)$ and its Dirichlet integral is at most
\[
             \frac{C}{|\log r|^2}\int_r^{\sqrt r}\frac{\dd s}{s}
                      \le\frac{C}{|\log r|}.
\]
Summing over the cone points proves the capacity claim. In Corollary~\ref{fixedweighted} the incidence structure and all ratios are unchanged. The new mesh is asymptotic to the old one, and the same edge paths give the same covering bound for the new faces. The radius ratios are therefore inherited from the tangency packings without applying the Hexagonal Packing Lemma to intersecting circles. This proves the final assertion.
\end{proof}

\subsection{Initial radii associated with the smooth metric}\label{initialmetric}

\begin{proof}[Proof of Theorem~\ref{C}]
Let $\overline K=2\pi\chi(M)/\area(G_0)$ and put $c=|\overline K|$ when $\chi(M)\ne0$, $c=1$ otherwise. We first rescale $G_0$ by $c$ so that its average curvature is $\kappa$. In this subsection $\varphi_0$ denotes the conformal factor of the rescaled initial metric relative to $g_*$. By classical uniformization there is a metric $g_*$ with $K_{g_*}=\kappa$ such that
\[
cG_0=e^{2\varphi_0}g_* .
\]
Fix the scale of $g_*$ on the torus and a round marking on the sphere. Choose the tangency packings of Theorem~\ref{existfamily} for $g_*$. Let $s_h=0$ in positive genus. On the sphere $\area(cG_0)=4\pi$, so we can choose $s_h$ by Corollary~\ref{correct} to make the initial discrete area $4\pi$ as well. In terms of the Chow-Luo coordinates the initial condition is
\begin{equation}\label{initialize}
           u_i(0)=\bar u_i+\varphi_0(p_i)+s_h .
\end{equation}
The inverse coordinate formulas give the actual radii explicitly,
\[
 r_i(0)=
 \begin{cases}
     e^{u_i(0)} &(\kappa=0),\\
     2\operatorname{arctanh}(e^{u_i(0)}) &(\kappa=-1),\\
     2\arctan(e^{u_i(0)}) &(\kappa=1).
 \end{cases}
\]
In the curved cases $\bar u_i\to-\infty$ uniformly as $h\to0$. Since $\varphi_0$ and $s_h$ are bounded, these formulas give admissible radii for all sufficiently small $h$. By \eqref{initialize}, $\eps_h=0$ in positive genus and $\eps_h=O(h)$ on the sphere.

Let $s$ be the time variable for the rescaled metric. Theorem~\ref{pass} implies that $\widetilde G(s)=e^{2\varphi(s)}g_*$ exists for all $s\ge0$ and converges exponentially in every $C^j$ norm to a metric of curvature $\kappa$. Put $G(t)=c^{-1}\widetilde G(ct)$. Then $G(0)=G_0$ and $K_{G(t)}=cK_{\widetilde G(ct)}$. Since $c\kappa=\overline K$,
\[
 \frac{\partial G}{\partial t}
 =2(\kappa-K_{\widetilde G(ct)})\widetilde G(ct)
 =2(\overline K-K_{G(t)})G(t).
\]
The limit has curvature $\overline K$ and the exponent in the original time variable is $c\beta$. Uniqueness follows from the scalar equation in the fixed conformal class.
\end{proof}

This proof of Theorem~\ref{C} uses only approximation on fixed time intervals and the uniform discrete decay estimates to pass to the smooth limit. We now use the all-time error estimate to prove the main approximation theorem stated in the Introduction.

\begin{proof}[Proof of the main approximation theorem]
Keep the normalization $cG_0=e^{2\varphi_0}g_*$ above. For any regular family, the initial radii in \eqref{initialize} depend only on $G_0$ and the reference packing. Theorems~\ref{A} and~\ref{B} give global existence of the CPRF for small $h$. Let $d_h(s)$ be the intrinsic distance of the evolving triangles at time $s$. Since $G(t)=c^{-1}\widetilde G(ct)$, define
\[
                    \widetilde d_h(t)=c^{-1/2}d_h(ct).
\]
The same length factor $c^{-1/2}$ relates $d_{G(t)}$ to $d_{\widetilde G(ct)}$. It cancels in their comparison with the discrete distances. Since $b_h=O(h+\delta_h)$, Corollary~\ref{geometric} gives
\[
 \sup_{t\ge0}\ \sup_{x\ne y}
 \left|\frac{\widetilde d_h(t)(x,y)}{d_{G(t)}(x,y)}-1\right|
 \le C(h+\delta_h).
\]
For the tangency packings in Theorem~\ref{existfamily} we have no general bound of order $h$ for $\delta_h$ in higher genus. Instead choose the weighted packings of Corollary~\ref{fixedweighted} before prescribing the initial radii. Now $h$ is the maximal edge length of these packings and $g_h=g_*$, so $\delta_h=0$. The right-hand side is therefore $Ch$, as claimed.
\end{proof}

\begin{remark}
The conclusion of Theorem~\ref{C} extends to a closed nonorientable surface. Lift the initial metric to the oriented double cover. The area and Euler characteristic both double, so the normalization is unchanged. Uniqueness preserves the deck symmetry, and the flow and its smooth limit descend.
\end{remark}

\section{Decay rates and comparison with the Chow-Luo flow}\label{special}

\subsection{Spherical decay rates and rotational symmetry}

Let $\Gamma$ be a finite subgroup of the rotation group of the unit sphere. We say that $\Gamma$ preserves the weighted reference packing if it permutes the disks $B_i$ and the induced permutations preserve the triangulation and its weights. A vertex function is invariant if its entries are constant on each orbit of this permutation action. A smooth function is invariant if it is constant on each orbit on the sphere.

\begin{proposition}\label{symmetry}
Assume the hypotheses of Theorem~\ref{B} and $\eps_h\to0$. Suppose that $\Gamma$ has no common nonzero fixed vector in $\R^3$ and preserves each weighted reference packing. Assume also that $\varphi_0$ and the initial radii are $\Gamma$-invariant. Let $\Lambda_\Gamma$ and $\lambda_{\Gamma,h}$ be the first positive eigenvalues of $-\Delta_*$ and $M_0^{-1}L_0$, respectively, on invariant functions.

Then $z(t)\to0$ and $\varphi(t)\to0$ as $t\to\infty$. In \eqref{tailintro} one may take $\beta_h=\lambda_{\Gamma,h}-2$, and in Theorem~\ref{pass} one may take $\beta=\Lambda_\Gamma-2$. Moreover,
\[
 \lambda_{\Gamma,h}=\Lambda_\Gamma+O(h).
\]
For the icosahedral rotation group the smooth exponent is $40$.
\end{proposition}
\begin{proof}
Uniqueness implies that both flows are $\Gamma$-invariant. In Lemma~\ref{one} we can take $F=\operatorname{Id}$. For any invariant vertex function $v$ and $\xi\in\R^3$ we have
\[
 \sum_i\mu_i(0)v_i\,\xi\cdot p_i
 =\xi\cdot\sum_i\mu_i(0)v_i
             \left(\frac1{|\Gamma|}\sum_{\gamma\in\Gamma}\gamma p_i\right)=0.
\]
By Proposition~\ref{mob}, the vectors $(\xi\cdot p_i)_i$ span $\ker DK(0)$. Thus once the solution enters the neighborhood of $q(o)=0$, $a=o$ satisfies \eqref{orth} and is its unique nearby solution. In the proof of \eqref{trans} we can therefore use the first positive eigenvalue on invariant functions. Since $P_h$ and $I_h$ commute with the rotations, averaging test functions over $\Gamma$ proves Lemma~\ref{spectral} on the invariant subspaces. Hence $\lambda_{\Gamma,h}=\Lambda_\Gamma+O(h)$. Lemma~\ref{limits} transfers the resulting decay estimate to the smooth flow.

Take the rotation axis as the polar axis. Denote the trace of rotation through $\theta$ on spherical harmonics of degree $l$ by $\chi_l(\theta)$. The angular frequencies range from $-l$ to $l$, giving
\[
 \chi_l(\theta)=1+2\sum_{k=1}^l\cos(k\theta).
\]
The angular distribution of the icosahedral group is
\[
\begin{array}{c|ccccc}
 \theta &0&\pi&2\pi/3&2\pi/5&4\pi/5\\ \hline
 \text{multiplicity}&1&15&20&12&12
\end{array}
\]
Let $\mathcal H_l$ be the space of spherical harmonics of degree $l$. The average of the rotations is the projection onto the fixed subspace $\mathcal H_l^\Gamma$. Taking traces gives
\[
 \dim\mathcal H_l^\Gamma
   =\frac{\chi_l(0)+15\chi_l(\pi)+20\chi_l(2\pi/3)
                +12\chi_l(2\pi/5)+12\chi_l(4\pi/5)}{60}.
\]
This is zero for $1\le l\le5$ and one for $l=6$. Hence $\Lambda_\Gamma=6\cdot7$ and $\beta=40$.
\end{proof}

\begin{remark}
The packings of Section~\ref{roundconstruction} may be chosen with icosahedral symmetry. By uniqueness up to M\"obius transformations, the rotations of the triangulation act by a finite M\"obius group. Regarding this group as a group of isometries of $\HH^3$, take a finite orbit and denote its sum in $\R^{3,1}$ by $v$. The vector $v$ is future timelike and the group fixes
\[
                         v/\sqrt{-\langle v,v\rangle}.
\]
Moving this point to $o$ realizes the action by rotations. The twelve original centers are now the endpoints of the fivefold axes and have fixed positive separation.

The transformations from the three-point normalization to this one stay in a compact set. Otherwise, by the rotation-dilation-rotation decomposition, a subsequence would converge to a constant uniformly on compact subsets of the complement of one point of $S^2$. At least two of the three marked disks would then have the same limiting center, since their diameters tend to zero in the three-point normalization. This contradicts the separation just proved. Proposition~\ref{mob} now gives \eqref{family}.
\end{remark}

\begin{example}
Fix a sufficiently fine reference packing with icosahedral symmetry. We now allow initial radii without this symmetry and show why the exponent in Theorem~\ref{local} can be strictly less than $4$. Regard $p_i$ as a column vector and set $Y_i=p_ip_i^T-I/3$, where $I$ is the identity matrix of order three. The entries of $Y$ are orthogonal with respect to $M_0$ to constants and to the coordinate functions. Indeed the second moment is scalar, and the first and third moments vanish by the preceding computation. Writing $c_{ij}=p_i\cdot p_j$, we have in the Frobenius norm
\begin{align*}
 |Y_i|^2&=2/3,\\
 |Y_i-Y_j|^2&=2(1-c_{ij}^2).
\end{align*}
Summing the Rayleigh inequalities for the entries of $Y$, we obtain
\[
 \frac23\lambda_{4,h}(0)\sum_i\mu_i(0)
                 \le 2\sum_{ij} B_{ij}(0)(1-c_{ij}^2).
\]
Taking the scalar product of $L_0p=2M_0p$ with $p$ gives $\sum_{ij}B_{ij}(0)(1-c_{ij})=\sum_i\mu_i(0)$. Consequently,
\[
 \lambda_{4,h}(0)\le
 6-3\frac{\sum_{ij} B_{ij}(0)(1-c_{ij})^2}{\sum_i\mu_i(0)}<6 .
\]
To see the consequence for the flow, let $y$ be a unit eigenvector with respect to $M_0$ for $\lambda_{4,h}(0)$. Take $z(0)=\eps y+s(\eps)\one$ with $A(z(0))=4\pi$. Since $M_0(y,\one)=0$, the implicit function theorem gives $s(\eps)=O(\eps^2)$. The limiting parameter has distance $O(\eps)$ from $o$ by Theorem~\ref{local}. By orthogonality of $y$ to the tangent vectors of $q$ at $o$, $M_0(q(a_h),y)=O(\eps^2)$. Differentiating the flow at $\eps=0$ now gives, for fixed $t$,
\[
 \lim_{\eps\to0}\frac{M_0(z(t)-q(a_h),y)}{\eps}
                 =e^{-(\lambda_{4,h}(0)-2)t}.
\]
An estimate as in Theorem~\ref{local} with exponent $4$ and a constant independent of the perturbation would bound the right-hand side by $Ce^{-4t}$ for every $t\ge0$, contradicting $\lambda_{4,h}(0)<6$.
\end{example}

\subsection{Equilateral flat tori with a common intersection angle}

Let $M$ be a flat torus with a regular family as in Theorem~\ref{A}. Suppose all reference triangles are equilateral of side $h$ in $g_h$ and all weights are equal to $\Phi\in[0,\pi/2]$. We take $\rho_i=\rho=h/(2\cos(\Phi/2))$ at every vertex. The angle may depend on $h$. Each vertex belongs to six triangles of area $\sqrt3\,h^2/4$, so the reference mass is the same at all vertices, $m_\triangle=6(\sqrt3\,h^2/4)/3=\sqrt3\,h^2/2$. To record the second-order mesh error put $b_{2,h}=h^2+\delta_h+\eps_h$.

\begin{proposition}\label{second}
Let $w$ range over a bounded set in $C^4(M)$ and let $c$ be a bounded real constant. Take $z=P_hw$, so $r_i=\rho e^{w(p_i)}$. Uniformly in the common angle we have
\begin{equation}\label{secondorder}
 |K_i(P_hw)+m_\triangle\Delta_*w(p_i)|
          \le Cm_\triangle(h^2+\delta_h)\|w-c\|_{C^4}.
\end{equation}
In particular $K_i(P_hw)/(m_\triangle e^{2w(p_i)})$ approximates $K_{e^{2w}g_*}(p_i)$ with error $O(h^2+\delta_h)$.
\end{proposition}
\begin{proof}
Write $\theta(b_1,b_2)$ for the angle at the first vertex for radii $1,e^{b_1},e^{b_2}$. By \eqref{weights} at equal radii $D\theta(0,0)=(\sqrt3/6)(1,1)$ for every common weight. By symmetry the Hessian has equal diagonal entries $a$ and off-diagonal entries $d$. The angle sum and scaling invariance give $2\theta(t,0)+\theta(-t,-t)=\pi$. Differentiating twice yields $4a+2d=0$.

First use an isometric flat chart for $g_h$ centered at $p=p_i$. In this chart $\Delta$ is the Euclidean Laplacian. For real $s$ near zero, take the six unit edge directions $e_1,\ldots,e_6$ in cyclic order and put $b_j(s)=w(p+se_j)-w(p)$. Use cyclic indices, so $e_7=e_1$ and $b_7=b_1$. Denote the defect for this variable spacing by
\[
                 D(s)=2\pi-\sum_{j=1}^6\theta(b_j(s),b_{j+1}(s)).
\]
Since $e_{j+3}=-e_j$, replacing $s$ by $-s$ permutes the six terms. Thus $D$ is even. Put $d_j=\nabla w(p)\cdot e_j$. Multiplying $d_{j-1}+d_{j+1}=d_j$ by $d_j$ and summing gives $2\sum_jd_jd_{j+1}=\sum_j d_j^2$. Hence the terms in $D''(0)$ involving second derivatives of $\theta$ cancel,
\[
 \sum_{j=1}^6\left\{a(d_j^2+d_{j+1}^2)+2d\,d_jd_{j+1}\right\}
              =(2a+d)\sum_{j=1}^6d_j^2=0 .
\]
Since $\sum_j e_j\otimes e_j=3I$, where $I$ is the identity matrix of order two, the remaining terms give
\[
 D''(0)=-\frac{\sqrt3}{3}\sum_jD^2 w(p)[e_j,e_j]=-\sqrt3\,\Delta w(p).
\]
Since $D(0)=0$ and the odd derivatives vanish at zero, Taylor's formula gives $D(h)=-m_\triangle\Delta w(p)+O(h^4)\|w-c\|_{C^4(g_h)}$. The constant is uniform since the angle function has uniformly bounded derivatives near the origin for all common weights. Each term in the fourth derivative contains a derivative of $w$.

For a general marking we need the $C^4$ norm of $w$ in the fixed metric $g_*$. We therefore repeat the calculation in affine coordinates of $g_*$ at $p$, using the constant inner product $g_h(p)$ for the six directions. The six unit tangent vectors $e_j$ are equally spaced with respect to $g_h(p)$. The Christoffel symbols of $g_h$ are $O(\delta_h)$, so the neighbors have coordinates $p+he_j+O(\delta_h h^2)$. Replacing them by $p+he_j$ changes the defect by at most $C\delta_h h^2\|\nabla w\|_\infty$. The trace of $D^2w$ with respect to $g_h(p)$ differs from $\Delta_* w(p)$ by at most $C\delta_h\|w-c\|_{C^2}$. This proves \eqref{secondorder}.
\end{proof}

\begin{theorem}\label{flatsecond}
Let the regular family of equilateral flat tori with a common weight be as above. Under the hypotheses of Theorem~\ref{A} with $\eps_h\to0$, the CPRF satisfies
\[
 \sup_{t\ge0}\|z(t)-P_h\varphi(t)\|_{X_h}
         +\|\dot z-P_h\varphi_t\|_{L^2_m(0,\infty)}\le C b_{2,h}.
\]
After interpolation, the error $I_hz(t)-\varphi(t)$ is $O(b_{2,h})$ in the maximum norm and $O(h+\delta_h+\eps_h)$ in $H^1$, uniformly for $t\ge0$.
\end{theorem}
\begin{proof}
Recall that $U=P_h\varphi$, $e=z-U$, $\RR=M_U\dot U+K(U)$ and $c_*$ is the constant smooth limit on the torus. By \eqref{upgrade} and \eqref{secondorder} with $c=c_*$, $|\RR_i|\le Cm_\triangle(h^2+\delta_h)d(t)$ for an exponentially decaying $d(t)$. At a vertex of maximum absolute error the edge part of \eqref{difference} has favorable sign. The mass is $m_\triangle e^{2z_i}$, so
\[
 D^+\|e\|_\infty\le Cd(t)\big(\|e\|_\infty+h^2+\delta_h\big).
\]
Integration gives $\|e\|_\infty+\|e\|_m\le Cb_{2,h}$. In the flat case the integral formula for $B$ and \eqref{coerc} give $B\asymp|e|_{1,h}^2$. In \eqref{relative} cancel $\dot\RR\cdot e$ from both sides and estimate $|\RR\cdot\dot e|$ directly by $C(h^2+\delta_h)d\|\dot e\|_m$. By \eqref{coeff}, \eqref{nonlinearerror}, \eqref{upgrade} and Young's inequality,
\[
              B'+c\|\dot e\|_m^2\le Cd(t)(B+b_{2,h}^2).
\]
Since $B(0)\le C\eps_h^2$ and $d$ is integrable, Gronwall's inequality gives $\sup_{t\ge0}B(t)\le Cb_{2,h}^2$. Integrating the differential inequality once more gives the velocity estimate. The interpolation errors follow from \eqref{ip}.
\end{proof}

\subsection{The Chow-Luo flow on flat tori}\label{flatCL}

On the same triangulations, take $r_i(0)=\rho e^{\varphi_0(p_i)}$ and evolve the radii by the Chow-Luo flow \eqref{CLz}. To distinguish the two solutions, write $s$ for its time variable and $v_i(s)=u_i(s)-\bar u_i$ for its discrete conformal factors. Since $\chi(M)=0$, this is also the flow in \cite[equation~(21)]{GXalpha} for any choice of the vertex areas $A_i$.

\begin{corollary}\label{heat}
For $\varphi_0\in C^\infty(M)$ let $v$ solve $\partial_s v_i=-K_i(v)$, $v(0)=P_h\varphi_0$, and let $w$ solve the heat equation $w_t=\Delta_*w$, $w(0)=\varphi_0$. Then
\[
 \sup_{t\ge0}\|v(t/m_\triangle)-P_hw(t)\|_\infty\le C(h^2+\delta_h).
\]
In particular, for every fixed $S<\infty$, without acceleration of the time variable,
\[
 \sup_{0\le s\le S}\|v(s)-P_h\varphi_0\|_\infty\le C_S(h^2+\delta_h).
\]
For nonconstant $\varphi_0$, there is no family of spatially uniform time changes $s=s_h(t)$ for which $I_hv(s_h(t))$ converges uniformly to the solution of \eqref{smooth} on $M\times[0,T]$ for any $T>0$.
\end{corollary}
\begin{proof}
The maximum principle keeps $v$ in its initial range. The heat equation gives $\|w(t)-\bar\varphi_0\|_{C^4}\le Ce^{-\nu t}$ for some $\nu>0$, where $\bar\varphi_0$ is the mean of $\varphi_0$. By \eqref{secondorder},
\[
 \left|\partial_t w(t,p_i)+\frac{K_i(P_hw(t))}{m_\triangle}\right|
           \le C(h^2+\delta_h)e^{-\nu t}.
\]
Set $e(t)=v(t/m_\triangle)-P_hw(t)$. The difference of the curvatures is obtained by integrating the discrete Laplace operator along the segment between the two vectors. At a vertex where $|e_i|$ is maximal this gives
\[
               D^+\|e(t)\|_\infty\le C(h^2+\delta_h)e^{-\nu t}.
\]
Since $e(0)=0$, integration proves the first assertion. For the second, take $t=m_\triangle s$ and observe that for $0\le s\le S$,
\[
 \|w(m_\triangle s)-\varphi_0\|_\infty
 \le m_\triangle S\,\sup_{0\le t\le m_\triangle S}\|\Delta_*w(t)\|_\infty
 \le C_S h^2 .
\]
Here the bound on $\Delta_*w$ follows, for instance, by applying the heat maximum principle to $\Delta_*w$.

By Gauss-Bonnet, $\sum_i v_i(s)$ is independent of $s$. The reference triangles are equilateral, so affine interpolation gives
\[
       \int_M I_hv(s)\dd A_{g_h}=m_\triangle\sum_i v_i(0).
\]
Since $\|I_hv(s)\|_\infty\le\|\varphi_0\|_\infty$, replacing $\dd A_{g_h}$ by $\dd A_*$ changes this integral by at most $C\delta_h$, uniformly in $s$. Hence any uniform limit after a change of time must have constant integral with respect to $\dd A_*$. But \eqref{smooth} on a flat torus gives
\[
 \frac{d}{dt}\int_M \varphi\dd A_*=\int_M e^{-2\varphi}\Delta_*\varphi\dd A_*
                  =2\int_M e^{-2\varphi}|\nabla_*\varphi|^2\dd A_* .
\]
For nonconstant initial data the last integral is positive at $t=0$, contradicting constancy of the integral.
\end{proof}

We apply Corollary~\ref{heat} to the question of Gromov-Hausdorff convergence in \cite[Conjecture~1]{GXalpha}. Let $M$ be a quotient of the plane by an equilateral triangular lattice. Use successive equilateral subdivisions with $g_h=g_*$ and take tangency packings. For a nonconstant smooth function $\varphi_0$ prescribe $r_i(0)=\rho e^{\varphi_0(p_i)}$. Let $d_h^{\rm CL}(s)$ be the intrinsic distance of the evolving piecewise flat metric under the original Chow-Luo flow.

Fix $S>0$. If $i,j,k$ are the vertices of a face, Corollary~\ref{heat} and smoothness of $\varphi_0$ give
\[
    \ell_{jk}(r(s))=r_j(s)+r_k(s)=h e^{\varphi_0(p_i)}(1+O_S(h))
                 \quad(0\le s\le S).
\]
As in Corollary~\ref{geometric}, the ratio of distances for $d_h^{\rm CL}(s)$ and the initial smooth metric $G_0=e^{2\varphi_0}g_*$ is $1+O_S(h)$, uniformly in $s$. The identity map on $M$ therefore has distance distortion $O_S(h)$. In particular,
\[
   \sup_{0\le s\le S}d_{\rm GH}\big((M,d_h^{\rm CL}(s)),(M,d_{G_0})\big)
                \le C_S h .
\]
Here $d_{\rm GH}$ denotes Gromov-Hausdorff distance.

Since $\varphi_0$ is nonconstant, $K_{G_0}$ does not vanish identically. By Gauss-Bonnet, $k_0=\min_M K_{G_0}<0$. Along the smooth flow $\partial_tK_G=\Delta_GK_G+2K_G^2$. The maximum principle gives
\[
 \min_M K_{G(t)}\ge\frac{k_0}{1-2k_0t}>k_0\qquad(t>0)
\]
Thus $(M,G(t))$ is not isometric to $(M,G_0)$ for any $t>0$. At every fixed positive time the discrete spaces converge in Gromov-Hausdorff distance to $(M,G_0)$. This gives a counterexample to \cite[Conjecture~1]{GXalpha} for equation~(21) in its original time variable. The last assertion of Corollary~\ref{heat} concerns convergence of conformal factors in the given marking and allows arbitrary spatially uniform changes of time.

\subsection{Two spherical flows from the same initial radii}\label{compareflows}

We return to the two area laws in \eqref{twosphere}. Even for tangency packings the two flows can have different limits from the same initial radii. We use the time variable of the spherical Chow-Luo flow \eqref{CLflow} as in \cite[equation~(1.6)]{CL}.

\begin{proposition}\label{sameinitial}
Let $\Phi\equiv0$ for a family of round reference packings on $S^2$ satisfying \eqref{family}. For each sufficiently fine triangulation and every $\eta>0$, there are initial radii with $A(z^0)=4\pi$ and $\|z^0\|_{X_h}<\eta$, where $z^0=z(0)$, such that the following conclusions hold.
\begin{enumerate}
\item The CPRF \eqref{cp} exists for all $t\ge0$ and converges to a round packing.
\item The spherical Chow-Luo flow $\dot r_i=-K_i\sin r_i$ from the same radii exists for all $t\ge0$ and satisfies $r_i(t)\to0$ at every vertex as $t\to\infty$.
\end{enumerate}
\end{proposition}

At a round packing, the normal to the hypersurface $A=4\pi$ need not lie in the unstable eigenspace of the linearized Chow-Luo equation. We first prove a lemma which allows us to choose such a packing arbitrarily close to the reference one.

\begin{lemma}\label{nonaffine}
Let $\mathcal V_a$ be the space of vertex vectors obtained by restricting affine functions on $\R^3$ to the image centers $p_i(a)$. On every sufficiently fine mesh in Proposition~\ref{sameinitial}, there are parameters $a$ arbitrarily close to $o$ such that the vector $\mu(q(a))=(\mu_i(q(a)))_i$ does not belong to
\[
 \mathcal V_a=\{(c+\xi\cdot p_i(a))_i:c\in\R,\ \xi\in\R^3\}.
\]
\end{lemma}
\begin{proof}
Use the one-parameter family $a_s=(\cosh s,0,0,\sinh s)$, $|s|\le1$. Write $q_s=q(a_s)$ and $p_i(s)=p_i(a_s)$. For $p=(p_1,p_2,p_3)\in S^2$ set $D_s(p)=\cosh s-p_3\sinh s$. Write $F_s$ for the boundary map of the Lorentz representative of $a_s$, chosen so that
\[
 F_s(p)=\frac{(p_1,p_2,p_3\cosh s-\sinh s)}{D_s(p)} .
\]
We claim that uniformly for these parameters
\begin{equation}\label{masstransform}
       \mu_i(q_s)=D_s(p_i)^{-2}\mu_i(0)(1+O(h)).
\end{equation}
Indeed, on each face at $i$ the entries of $q_s$ differ from $c=-\log D_s(p_i)$ by $O(h_f)$ by \eqref{center}. Replacing them by $c$ changes the contribution of this face to $\mu_i$ by $O(h_f^3)$ by \eqref{coeff}. For the constant vector the normalized mass $\mu_{i,f}/h_f^2$ is smooth in $h_f^2$, with Euclidean limit homogeneous of degree two in the radii, by \eqref{muf} and the proof of Lemma~\ref{uniform}. Thus
$\mu_{i,f}(c\one)=e^{2c}\mu_{i,f}(0)+O(h_f^4)$.
Sum over the star and use $\mu_{i,f}(0)\asymp h_f^2$ to obtain \eqref{masstransform}.

Suppose, to the contrary, that along a sequence $h\to0$ we have $\mu(q_s)\in\mathcal V_{a_s}$ for all $s=0,1,-1$. Then there are affine functions $\ell_{s,h}$ on $\R^3$ satisfying
\[
           \ell_{s,h}(p_i(s))=\frac{\mu_i(q_s)}{\max_j\mu_j(0)} .
\]
The right-hand side is uniformly bounded by \eqref{masstransform}. Choose four image centers near the four vertices of a fixed regular tetrahedron inscribed in $S^2$. This is possible since the image triangulations have maximal edge length $O(h)$. Evaluation at these centers gives an invertible linear system with uniformly bounded inverse. Thus the coefficients of $\ell_{s,h}$ are bounded. Passing to a subsequence, we may assume that the three affine functions converge to $\ell_s$.

The reference centers become dense, $p_i(s)=F_s(p_i)+O(h^2)$, and the normalized reference vector has maximum one. Thus $\ell_0$ is nonnegative on $S^2$ with maximum one. Passing to the limit in \eqref{masstransform} gives
\[
            \ell_0(p)=D_s(p)^2 \ell_s(F_s(p)),\qquad s=1,-1 .
\]
The expression $D_s(p)\ell_s(F_s(p))$ is affine in $p$. Average the last identity about the third axis at height $x=p_3$. For some real coefficients we obtain
\[
 c+d x=(\cosh s-x\sinh s)(b_s+e_s x),\qquad -1\le x\le1,
\]
where $c>0$ is the spherical mean of $\ell_0$. The quadratic term forces $e_s=0$, so $d/c=-\tanh s$. This is impossible for both signs of $s$.

Consequently, on each sufficiently fine mesh at least one of these three parameters satisfies $\mu(q_s)\notin\mathcal V_{a_s}$. On a fixed such mesh the four columns formed by $\one$ and the three coordinates of $p_i(s)$ have rank four throughout $[-1,1]$ by the same tetrahedron argument. Append the mass column. At the chosen parameter the resulting matrix has a nonzero $5\times5$ minor. It is real analytic in $s$, by the Lorentz formulas and the nondegeneracy of all faces along this path. It therefore takes nonzero values arbitrarily close to zero. This proves the lemma.
\end{proof}

\begin{proof}[Proof of Proposition~\ref{sameinitial}]
Fix a sufficiently fine triangulation. Choose $q=q(a)$ as in Lemma~\ref{nonaffine}, as close to zero in $X_h$ as necessary. Put $\mu=M_q\one$ and $H=DK(q)=L_q-2M_q$. By Proposition~\ref{mob}, $M_q^{-1/2} H M_q^{-1/2}$ has precisely one negative eigenvalue and a three-dimensional kernel. The same holds for $H$ by the law of inertia. Write
\[
                  Hw=-\lambda w,\quad \lambda>0,
\]
where $w$ has Euclidean norm one. For sufficiently large $c$, $cI-H$ is nonnegative and irreducible since the edges with positive coefficients form a connected graph. By the Perron-Frobenius theorem we may choose $w_i>0$ at every vertex.

The linearization of \eqref{CLz} is $-H$ in the ordinary Euclidean inner product. Its unstable direction $w$ cannot be parallel to the area normal $\mu$. Otherwise $H\mu=-\lambda\mu$ and $H\one=-2\mu$ would give
\[
                 \mu-\tfrac{\lambda}{2}\one\in\ker H.
\]
By Proposition~\ref{mob} this would imply $\mu\in\mathcal V_a$, contrary to Lemma~\ref{nonaffine}. Hence we can choose $v$ with $\mu\cdot v=0$ and $w\cdot v<0$, for instance the negative of the orthogonal projection of $w$ onto $\mu^\perp$.

Since $DA(q)=2\mu^T$ and $\mu\cdot\one>0$, the implicit function theorem gives a smooth curve
\[
             z^0(\eps)=q+\eps v+c(\eps)\one
\]
in $A=4\pi$ with $c(0)=0$. Differentiating the area condition gives $c'(0)=-\mu\cdot v/(\mu\cdot\one)=0$. In particular $c(\eps)=O(\eps^2)$.
Consider the solution $Z(t,\eps)$ of the Chow-Luo equation $\dot Z=-K(Z)$ starting at $z^0(\eps)$. At $\eps=0$ this is the constant solution $q$. On each fixed interval $[0,T]$, set $Y(t)=\partial_\eps Z(t,\eps)|_{\eps=0}$. Differentiating the evolution gives $\dot Y=-HY$, $Y(0)=v$. Resolve $v$ into $(w\cdot v)w$ and its orthogonal component $v_\perp=v-(w\cdot v)w$. Consequently
\[
 \left.\partial_\eps K(Z(T,\eps))\right|_{\eps=0}
    =H e^{-TH}v
    =-\lambda e^{\lambda T}(w\cdot v)w+H e^{-TH}v_\perp,
\]
and the last term stays bounded as $T\to\infty$ by the spectral theorem. Since $w\cdot v<0$ and $w_i>0$, the first term tends to $+\infty$ in every coordinate. Choose $T$ large on this fixed triangulation and only then choose $\eps>0$ small. The solution exists up to $T$, remains close to $q$ there, and every defect at $T$ is strictly positive.

For subsequent times, differentiating $K(Z)$ and using \eqref{linear} and $\dot Z=-K(Z)$ gives
\[
 \dot K_i=\sum_{j\sim i}B_{ij}(Z)(K_j-K_i)+2\mu_i(Z)K_i .
\]
Let $k_{\min}=\min_j K_j(T)>0$. At a vertex where $K$ attains a positive minimum, the right-hand side is nonnegative. Hence $K_i(t)\ge k_{\min}$ for every $i$ and all $t\ge T$ in the existence interval. All radii decrease. They were small at $T$, so the tangency inequalities $r_i+r_j+r_k<\pi$ persist on every face. Since $K_i\le2\pi$,
\[
 Z_i(T)-2\pi(t-T)\le Z_i(t)\le Z_i(T)-k_{\min}(t-T).
\]
The lower bound excludes a zero radius at finite time, proving continuation. The upper bound gives $r_i(t)\to0$ at every vertex. In particular the first area law in \eqref{twosphere} cannot preserve the initial area along this trajectory.

The choices can be made in the following order. Take $\eps_0$ from Theorem~\ref{local} at the identity. First choose $q$ with $\|q\|_{X_h}<\tfrac12\min(\eta,\eps_0)$, then choose $T$ as above. Finally take $\eps$ small enough to ensure both positivity at $T$ and $\|z^0(\eps)-q\|_{X_h}<\tfrac12\min(\eta,\eps_0)$. These choices may depend on the mesh. Now Theorem~\ref{local} applies to \eqref{cp} at the identity, proving the first assertion.
\end{proof}

Taking $\eta=h$ gives a sequence with $\eps_h\to0$ for $\varphi_0=0$, by \eqref{equiv}. Theorem~\ref{B} applies to these initial radii, whereas the radii of the corresponding spherical Chow-Luo solutions all tend to zero on each fixed triangulation.

\bigskip
\noindent\textbf{Acknowledgements.} The authors are deeply grateful to Professor Tian for his guidance and generous support over the years. The first author is particularly indebted to Professor Tian for suggesting to him, around 2007, the two problems that motivated this work.

The first author was supported by the National Natural Science
Foundation of China (NSFC) under Grant Nos.~12341102, 12122119, and 12525103.

The authors developed the main ideas of this paper and prepared the initial draft. They used AI to assist with the proofs, to check the mathematical arguments throughout the manuscript, and to review and refine the English writing. The authors checked AI's contributions for accuracy and take full responsibility for the contents of the paper.

\par\nopagebreak[2]
\bigskip
\noindent\begin{minipage}{\linewidth}
\begingroup
\hypersetup{urlcolor=black}
\small
\noindent\textsc{Huabin Ge}\\
School of Mathematics, Renmin University of China, Beijing 100872, China\\
\textit{Email}\quad\href{mailto:hbge@ruc.edu.cn}{\nolinkurl{hbge@ruc.edu.cn}}\par
\medskip
\noindent\textsc{Chang Li}\\
School of Mathematics, Renmin University of China, Beijing 100872, China\\
\textit{Email}\quad\href{mailto:chang_li@ruc.edu.cn}{\nolinkurl{chang_li@ruc.edu.cn}}\par
\medskip
\noindent\textsc{Longsong Jia}\\
School of Mathematical Sciences, Peking University, Beijing 100871, China\\
\textit{Email}\quad\href{mailto:jialongsong@stu.pku.edu.cn}{\nolinkurl{jialongsong@stu.pku.edu.cn}}\par
\endgroup
\end{minipage}

\end{document}